\documentclass[reqno,a4paper]{amsart}  
\usepackage{preamble}

\makeatletter \let\@wraptoccontribs\wraptoccontribs
\def\@setauthors{%
  \begingroup
  \def\thanks{\protect\thanks@warning}%
  \trivlist
  \centering\footnotesize \@topsep30\p@\relax
  \advance\@topsep by -\baselineskip
  \item\relax
  \author@andify\authors
  \def\\{\protect\linebreak}%
  \MakeUppercase{\authors}%
  \ifx\@empty\contribs
  \else
    \linebreak \@setcontribs
    \@closetoccontribs
  \fi
  \endtrivlist
  \endgroup
}
\makeatother
\title[Betti abelianization]{Betti abelianization for closed surfaces}

\date{\today}

\author{Johannes Horn}
\thanks{Research of J.H. is supported by DFG through the CRC TRR 326 \textit{Geometry and Arithmetic of Uniformized Structures},  and through DFG grant HO 7894/1-1 \textit{Spektrale Netze in der Donaldson-Thomas-Theorie}, project number 577902339. 
}
\address{
Institut f\"ur Mathematik, Goethe--Universit\"at Frankfurt,
Robert-Mayer-Str. 6--8,
60325 Frankfurt am Main, Germany
}
\email{horn@math.uni-frankfurt.de}

\author{Martin M\"oller}
\thanks{Research of M.M. is supported by DFG through the CRC TRR 326 \textit{Geometry and Arithmetic of Uniformized Structures}, and through DFG grant MO 1884/3-1.
}
\address{
Institut f\"ur Mathematik, Goethe--Universit\"at Frankfurt,
Robert-Mayer-Str. 6--8,
60325 Frankfurt am Main, Germany
}
\email{moeller@math.uni-frankfurt.de}

\contrib[with an appendix joint with]{Eugen Rogozinnikov}
\thanks{Research of E.R. is supported by the KIAS Individual Grant (MG100901) at Korea Institute for Advanced Study.}
\address{
School of Mathematics,
Korea Institute for Advanced Study (KIAS),
85 Hoegi-ro, Dongdaemun-gu,
Seoul 02455, Republic of Korea
}
\email{erogozinnikov@gmail.com}

\begin{document}

\begin{abstract} Betti abelianization for local systems is an analogue of the spectral correspondence for Higgs bundles. It depends on the choice of a spectral network and  provides $\CC^\times$-coordinates for moduli spaces of local systems.
  \par
  In the case of discrete spectral networks (non-)abelianization was introduced by Gaiotto--Moore--Neitzke. For closed Riemann surfaces the spectral network is generically dense and abelianization requires dynamical-systems techniques. Our main result establishes a biholomorphic abelianization map on the open subset of uniformly hyperbolic $\SL(2,\CC)$-local systems. We moreover show that upon varying the spectral network the abelianization maps are transformed by wall-crossing automorphisms.
\end{abstract}

\maketitle

\tableofcontents

\section{Introduction}
\subsection{Prologue} 
Non-abelian Hodge theory relates Higgs bundles to local systems by a highly transcendental correspondence that involves solving a PDE. Indeed, from an algebro-geometric point of view the Dolbeault moduli space parameterizing Higgs bundles and the Betti moduli space parameterizing local systems are quite different. The Betti moduli space is an affine GIT quotient, hence contains no positive-dimensional proper subvarieties, whereas a dense subset of the Dolbeault moduli space is fibered by abelian varieties. Nevertheless, the non-abelian Hodge correspondence yields certain non-trivial symmetries between these varieties, a prominent example being the P=W phenomenon.
\par
In this paper, we are concerned with another non-trivial comparison between Dolbeault and Betti moduli spaces: Abelianization. The spectral correspondence identifies a rank $n$ Higgs bundle on the base curve with a rank-one sheaf on an $n$-sheeted covering -- the so-called spectral curve $\Sigma$ -- thereby reducing the structure group from $\GL(n,\CC)$ to $\CC^\times$.  The choices of spectral curves are parameterized by the Hitchin base expressed in terms of tuples of $k$-differentials. Generically the spectral curve is smooth and the moduli spaces of rank-one sheaves on $\Sigma$ are abelian varieties. This identifies the Hitchin fibers as complex Lagrangian tori, thereby describing the symplectic geometry of Higgs bundle moduli spaces.
\par
An analogous abelianization procedure on the Betti side became visible only in the light of mathematical physics. Gaiotto, Moore and Neitzke \cite{GMN_spectral} introduced a so-called spectral network associated to a generic point in the Hitchin base. Given a quadratic differential, that is, a point of the $\SL(2,\CC)$-Hitchin base, the spectral network is the set of critical trajectories of the vertical flow on the associated flat surface. If the spectral network is discrete it can equivalently be defined as a certain type of graph embedded into the Riemann surface. The basic procedure is to cut the local system along the spectral network and then re-glue to a pushforward of a $\CC^\times$-local system on the spectral cover associated to $q$. It is the geometry of the spectral network that allows for a unique solution of this seemingly arbitrary re-gluing procedure. The resulting moduli spaces of $\CC^\times$-local systems are algebraic tori parameterizing open subsets of the Betti moduli spaces.
\par
However, for a generic quadratic differential on a closed Riemann surface the spectral network is far from discrete. Instead it winds around the surface spacing out a dense subset according to the Poincaré recurrence principle. So the spectral network cuts the Riemann surface into infinitesimal strips similar to a microtome preparing a sample for microscopy.
\par
In this paper we realize Betti abelianization on closed Riemann surfaces in different settings. The cutting and gluing along the spectral network works more generally for quadratic differentials and abelian differentials with higher order zeros as long as there are no vertical saddle connections. Furthermore, for generic quadratic differentials we show that it realizes the original recipe of Gaiotto, Moore and Neitzke using path lifting rules. Finally, building on the previous work of the authors \cite{HornMoeller_GMN}, we will show that for varying $q$, non-abelianization maps are related by wall-crossing automorphisms.
\par

\subsection{Results}
Our first main theorem,  which we refer to as \emph{microtome abelianization}, provides an abelianization map for $\SL(2,\CC)$-local systems on a closed Riemann surface. Let $(X,q)$ be a half-translation surface of genus $g\geq2$ together with its vertical straight line flow $V_t$. We assume that there are no vertical saddle connections, in particular, the vertical flow $V_t$ is minimal. 
\par Let $\chi_{\SL(2,\CC)}(X\setminus Z(q))$ be the $\SL(2,\CC)$-character variety of the complement of the zero set $Z(q)$. We have to ask our local systems to be compatible with the flow $V_t$, which is the condition of uniform hyperbolicity. Denote by $\chi_{\SL(2,\CC)}^{\mathrm{UH}}(X\setminus Z(q))$ the open subset of local systems that are uniformly hyperbolic with respect to $V_t$. Note that for a primitive quadratic differential with minimal vertical flow, a uniformly hyperbolic $\SL(2,\CC)$-local system is automatically irreducible (see Remark~\ref{rem:autom_irred}).
\par
\begin{theorem}[{Theorem \ref{thm:NonAbX}}] \label{intro:thm:abel}
  Let $(X,q)$ be a primitive quadratic differential without vertical saddle connections. Then there is a space of sliced local systems $\calM=\calM(X,q)$ parameterizing equivalence classes of pairs $(\LL,s)$ of
  \begin{itemize}
  \item[i)] ramified Prym local systems $\LL$ of uniform exponential decay (UED) on the canonical cover $\Sigma$, and
  \item[ii)] infinitesimal gluing data $s$ as defined in Definition~\ref{def:infGD_quad}
  \end{itemize}
  together with a \emph{microtome abelianization} map
  \[ \Micro: \chi_{\SL(2,\CC)}^{\mathrm{UH}}(X\setminus Z(q)) \longrightarrow \calM
  \] that is a biholomorphism.
\end{theorem}
\par
Indeed, the gluing along the spectral network is not quite unique in this generality. The infinitesimal gluing data allow for the choice of a one-dimensional parameter along each ray of the spectral network. 
\par
\medskip
\paragraph{\textbf{The case of simple zeros}}
 This extra gluing data can be dispensed with after requiring the $\SL(2,\CC)$-local systems to extend over $Z(q)$. Then, for generic quadratic differentials, namely $(X,q)$ with simple zeros only, we obtain the desired correspondence to $\CC^\times$-local systems on the spectral cover.
\par
\begin{corollary}[{Theorem \ref{thm:abelX_simple_zeros}}]\label{intro:coro:simple_zeros}
  Let $(X,q)$ be a quadratic differential with simple zeros only and no vertical saddle connections. Then there is a biholomorphism 
  \[ \chi_{\SL(2,\CC)}^{\mathrm{UH}}(X) \longleftrightarrow \chi_{\CC^\times}^{\Prym,\mathrm{UED}}(\Sigma). 
  \] Here  $\chi_{\CC^\times}^{\Prym,\mathrm{UED}}(\Sigma)$, the space of ramified Prym local systems of uniform exponential decay, is an open subset of the torus $\chi_{\CC^\times}^{\Prym}(\Sigma)\cong (\CC^\times)^{6g-6}$.
\end{corollary}

\paragraph{\textbf{Relation to path lifting rules}}
The original recipe for a non-abelianization map from \cite[§10]{GMN_spectral} is to use a path lifting rule. Given a branched cover $\pi:\Sigma \to X$, a path lifting rule~$\bfF$ associates to each path $\gamma$ on $X$ a collection of paths $\bfF(\gamma)$ on $\Sigma$ in a homotopy-invariant way. Given $\bfF$, one associates to a $\CC^\times$-local system $\LL$ on $\Sigma$ the local system $\NAb(\LL)=\EE$ on $X$ with the parallel-transport operator given by
\[ \calP_\EE(\gamma) \=\pi_*\calP_\LL(\bfF(\gamma))\,. 
\]
Let $(X,q)$ be a quadratic differential with simple zeros and $\pi: (\Sigma,\lambda) \to (X,q)$ its canonical cover. For infinite area quadratic differentials, Gaiotto, Moore and Neitzke constructed a homotopy invariant path lifting rule $\bfF$ by adding detours along the spectral network. In the previous work by the authors \cite{HornMoeller_GMN}, we extended the path lifting rule to spectral networks with dense trajectories, in particular, to the case of holomorphic quadratic differentials. Thanks to this extension we can now compare the different approaches to (non-)abelianization:
\par
\begin{theorem}[{Theorem \ref{thm:Nonabviadetours}}]\label{intro:thm:nabel}
  Let $(X,q)$ be a quadratic differential with simple zeros only and no vertical saddle connections.
  The path lifting rule of \cite{HornMoeller_GMN} gives rise to a non-abelianization map
  \[ \NAb: \chi_{\CC^\times}^{\Prym,\mathrm{UED}}(\Sigma) \longrightarrow \chi_{\SL(2,\CC)}^{\mathrm{UH}}(X)
  \]
  that is identical to the inverse of microtome abelianization, i.e.\ $\NAb=\Micro^{-1}$.
\end{theorem}
\par
\paragraph{\textbf{Wall-crossing }}
The authors showed in \cite{HornMoeller_GMN} that the path lifting rule transforms  by the Kontsevich--Soibelman wall-crossing automorphisms when varying the spectral network. Hence, abelianization is expected to obey the same transformation law. To show this we will fix a quadratic differential $(X,q)$ and vary the direction of the straight line flow~$\theta$. For generic directions $\theta$, there are no saddle connections, but the set of directions where saddle connections appear is also dense. These complementary directions are referred to as \emph{BPS directions}. For each BPS direction, there is an associated wall-crossing automorphism $\calK_\theta$. For generic BPS directions, the sublattice of the homology of the cover $\Sigma$ generated by saddle connections is of rank one. We call these BPS directions \emph{rank one.}
\par
We introduce the notion of a \emph{well-approximable} BPS direction $\theta$, that guarantees the existence of sequences of directions $\eta^l_n,\eta^r_n$ approximating $\theta$ from the two sides and a compatible set $U_\theta \subset \chi_{\CC^\times}(\Sigma)$ of Prym local systems that are of uniform exponential decay for all these directions $\eta^l_n,\eta^r_n$.
\begin{theorem}[{Theorem \ref{thm:wc_well-approx}}]\label{intro:thm:wallcross}
  Let $(X,q)$ be a quadratic differential with simple zeros and $\theta$ be a well-approximable BPS direction of rank one. Then for all $\LL \in U_\theta$ the non-abelianizations $\NAb(\LL,\eta^l_n)$ and $\NAb(\calK_\theta\LL,\eta^r_n)$ converge to the same $\SL(2,\CC)$-local system for $n \to \infty$. 
\end{theorem}

More generally, we expect the non-abelianization maps $\NAb(\cdot,\eta_1)$ and $\NAb(\cdot,\eta_2)$ for saddle-free directions $\eta_1,\eta_2$ to be related by precomposing with the infinite product of wall-crossing automorphisms over all BPS directions in the sector $\Delta$ spanned by $\eta_1$ and $\eta_2$. To formulate such a statement, one has to overcome several convergence issues. We expect that this can be achieved by adapting the methods of~\cite[Appendix B]{Bridgeland_RHDT}.

\subsection{Strategy of proof}

The strategy of the proof of Theorem~\ref{intro:thm:abel} is a refinement of cutting and re-gluing along the spectral network using techniques introduced by Fenyes \cite{Fenyes}. First one modifies the dynamical system to obtain a flow on a compact space. This is achieved by working with the fractured surface $\Xfra$, where one replaces each trajectory of the spectral network with a left and right lane. Then the condition of uniform hyperbolicity provides a splitting of the $\mathrm{SL}(2,\mathbb{C})$-local system for each $x \in \Xfra$. The splittings on the left and right lane of a critical trajectory agree up to a unipotent matrix. The collections of unipotent matrices form the infinitesimal gluing datum. Using uniform hyperbolicity we can adapt an argument of Fenyes to show that the infinite product of unipotent matrices along a horizontal segment converges. This is the microtome product. Hence, modifying the $\mathrm{SL}(2,\mathbb{C})$-local system by undoing the microtome product, we obtain a local system with a local splitting into line bundles. This can be shown to correspond to a $\CC^\times$-local system on $\Sigma$. 
\par
We first prove a version of Theorem~\ref{intro:thm:abel} for abelian differentials in Theorem~\ref{thm:NonAbSigma} and then adapt the strategy to the quadratic case. As a last step we identify conditions on the infinitesimal gluing data such that the resulting local system is extendable over $Z(q)$ resp. $Z(\lambda)$. For quadratic differentials with simple zeros this leads to Corollary~\ref{intro:coro:simple_zeros}.
\par
In Section~\ref{sec:non-abel}, we compare microtome abelianization to non-abelianization via path lifting as envisioned in \cite{GMN_spectral}. Note that for a closed Riemann surface the path lifting rule leads to an infinite number of paths. Hence, as a first step in this approach, we show that for $\CC^\times$-local systems of uniform exponential decay the infinite sum of monodromies converges (Proposition~\ref{prop:convcrit}). Consequently, this defines a non-abelianization map
\[ \NAb : \chi^{\Prym,\mathrm{UED}}_{\CC^\times}(\Sigma) \longrightarrow \chi_{\SL(2,\CC)}(X)
\]
independently of Corollary~\ref{intro:coro:simple_zeros}. In a second step we identify $\NAb$ with the inverse of $\mathrm{Micro}$ by comparing the parallel transports, only taking into account detours and infinitesimal gluing data along the spectral network truncated at a certain length $L$. 
\par
Heuristically, the wall-crossing behavior of the abelianization map is a direct consequence of the corresponding statement about path lifting rules in \cite{HornMoeller_GMN}. However, there appears the problem of controlling uniform hyperbolicity for varying straight line flow. It is not clear to us how to find an open set of local systems that is uniformly hyperbolic with respect to all straight line flows in a small cone. Obtaining a result that is valid for a non-empty open subset of local systems complicates the statement.
\par
Note that we use a slight adaptation of our results in \cite{HornMoeller_GMN}. The path lifting rule of \cite{KKRTT_survey} is better suited for working with ramified $\mathbb{C}^\times$-local systems on $\Sigma$ than the original path lifting rule of \cite{GMN_spectral} that lifts paths to the unit tangent bundle of $\Sigma$. In Appendix~\ref{sec:app}, joint with the third author, we explain how to adapt the results of \cite{HornMoeller_GMN} accordingly.

\subsection{Previous results and outlook}

The work of Fenyes~\cite{Fenyes} has singled out the condition of uniform hyperbolicity to obtain convergence of the microtome product. However, the main result of his work defines an abelianization map with unclear properties. In particular, Fenyes misses the infinitesimal gluing datum in order to obtain a one-to-one correspondence. Furthermore, the main text of \cite{Fenyes} only works for abelian differentials, hence the relation to the proposal by Gaiotto, Moore and Neitzke remains unclear.
\par
Previously, Betti abelianization for discrete spectral networks was proven for $\SL(2,\CC)$ in \cite{HollandsNeitzke,Nikolaev_Abelianisation} and was studied for reductive $G$ in \cite{IonitaMorrissey} (see also the survey~\cite{KKRTT_survey}). In particular, the condition of uniform hyperbolicity appearing in our work should be compared to the framings at the punctures in loc. cit. 
\par
The non-abelianization map in the present paper crucially uses the hypothesis that there are no vertical saddle connections. In particular, it does not give an alternative proof in the case of discrete spectral networks \cite{GMN_spectral,HornMoeller_GMN}, nor does it complete the case of rank-one quadratic differentials. For this case, as well as for quadratic differentials with several minimal components, one should glue the partial abelianizations of the components using additional gluing data along the saddle connections that separate the components. Hollands and Neitzke \cite{HollandsNeitzke} explained how to glue along saddle connections in their study of Fenchel--Nielsen spectral networks.  Combining these results one should be able to treat the general case.  
\par
Betti abelianization fits naturally into the framework of the Joyce structure on the stratum of quadratic differentials introduced in the recent work of Bridgeland~\cite{Bridgeland_Joyce_quadratic}. More precisely, together with the construction in loc.cit.\, it should provide a solution to the Riemann--Hilbert problem associated with the BPS structure. Theorem~\ref{intro:thm:wallcross} is a first step towards establishing this relation. We hope to return to this question in future work.
\par
It is indicated in the work of Fenyes~\cite{Fenyes} that one should be able to recover Bonahon's shear-bend coordinates~\cite{Bonahon_shearbend} via the non-abelianization presented here. 
A similar type of microtome product in higher rank has appeared in the work of Bonahon--Dreyer~\cite{BonahonDreyer} in their parameterization of the Hitchin component. We plan to clarify the relations to (higher) Teichmüller theory in a follow-up work. 

\par
\subsection*{Acknowledgments}
The authors would like to thank Tom Bridgeland, Jon Chaika, Aaron Fenyes and Menelaos Zikidis for useful discussions and suggestions.
\par
During the preparation of the manuscript, AI was used for background research and to create TikZ images. All mathematical arguments and proofs were found by the authors.

\section{Preliminaries}

This section first recalls basic notions on quadratic differentials and then introduces the divided and fractured surfaces, following and complementing work of Fenyes \cite{Fenyes}. These are auxiliary topological spaces on which one can distinguish points on the left and right side of any ray in the spectral network.
\par
Next, we recall the basic definitions for interval exchange transformations and for local systems, in particular Prym local systems, which are the natural target for $\SL(2,\CC)$-abelianization. 
We end with an auxiliary convergence result for infinite products in Banach algebras.

\subsection{Spectral network and the fractured surface}\label{sec:fractured}

Let $(\Sigma,\lambda)$ be a translation surface and $(X,q)$ be a half-translation surface. Later~$\Sigma$ will often arise as the canonical double cover $\pi: \Sigma \to X$, such that $\lambda^2=\pi^*q$, but we do not assume this here. Let $\mu=(m_1,\dots,m_k) \in \ZZ^k$, such that $\sum_{i=1}^k m_i=4g-4$. Then a (possibly) meromorphic quadratic differential $(X,q)$ is \emph{of type $\mu$}, if its divisor is of the form $\div(q)=\sum_{i=1}^k m_ix_i$ for some $x_i \in X$. The $x_i$ are called the \emph{singularities~$Z = Z(q)$} of~$X$ and we let $\calQ_g(\mu)$ be the \emph{moduli space} or \emph{stratum of quadratic differentials} of type~$\mu$. Similarly, for $\sum_{i=1}^k m_i=2g-2$ we let $\omoduli(\mu)$ be the stratum of abelian differentials of type~$\mu$. We will denote by $X^\circ=X\setminus Z(q)$ and $\Sigma^\circ=\Sigma\setminus Z(\lambda)$ the Riemann surfaces punctured at the zeros of the differentials.
\par
For a translation surface there is a well-defined notion of oriented lines in a fixed direction $\theta \in \RR/2\pi\RR$. 
We refer to such lines on~$\Sigma$ as \textit{trajectories in direction} $\theta$.  For a half-translation surface there is a well-defined notion of (unoriented) lines in fixed direction $\theta \in \RR/\pi\RR$. If $\theta$ is not specified, we tacitly assume that~$\theta$ is the vertical direction.
\par
A trajectory is called \emph{critical} if one of its ends is a singularity of~$X$ resp.~$\Sigma$. The union of all critical trajectories is called the \emph{spectral network~$W$} (or~$W_X$ or~$W_\Sigma$, if we want to emphasize the context).
A critical leaf $l \in \calW_\Sigma$ is called \emph{forward/backward critical}, if the critical point is hit by the forward/backward flow. A saddle connection is a leaf that is both forward and backward critical leaf. We denote the union of forward critical leaves by $W^-_\Sigma$ and the union of backward critical leaves by~$W^+_\Sigma$. Note that the critical leaves in $W^\pm_\Sigma$ correspond to the positive/negative imaginary axis with respect to flat coordinates. This explains the slightly unintuitive convention.   
\par
In the sequel, we fix the following running assumption on $(X,q)$ resp. $(\Sigma,\lambda)$:
\par
\begin{assumption} 
The quadratic differential $(X,q)$ is \emph{holomorphic and without fake zeros}, i.e., all $m_i \geq 1$, and there are \emph{no vertical saddle connections}.  In particular, the (non-oriented) vertical flow is minimal. Similarly, the abelian differential  $(\Sigma,\lambda)$ is \emph{holomorphic and without fake zeros}, i.e. , all $m_i \geq 1$ and there are no vertical saddle connections. In particular, the vertical flow is minimal. 
\end{assumption}
\par
\medskip
\paragraph{\textbf{The divided surface.}} Starting with a translation surface~$(\Sigma,\lambda)$ or a half-trans\-la\-tion surface~$(X,q)$ and a flow in our preferred (vertical) direction we aim to construct a compact metric space that reflects the dynamics of the vertical flow, i.e.\ that the vertical distance is just flow distance while horizontally points are close if they fellow-travel for a long time. This will be realized by the fractured surface below (see Proposition~\ref{prop:fractured_via_division_metric} for the metric perspective). We moreover want the fractured surface to be embedded into a path-connected surface, the divided surface, which we use to work with local systems. The main properties are summarized in Proposition~\ref{prop:divprop} and Proposition~\ref{prop:fracprop}. This paragraph completes a construction of Fenyes \cite[Section~3]{Fenyes}, where the neighborhoods of the zeros of~$\lambda$ or~$q$ are not discussed.
\par
We spell out  the construction in detail for the translation surface case~$(\Sigma,\lambda)$. As preparation consider a horizontal interval~$I$ inside~$\Sigma$, whose boundary points are non-critical, and let $W_I \subset I$ be the dense (countable) set of intersection points with the spectral network. We define~$I^\div$ to be a set with a map $\rho: I^\div \to I$, which is bijective outside~$W$ and such that any~$y \in W$ has three preimages, which we order as $y_l < \wt{y} < y_r$.\footnote{The labels left and right depend on the embedding of the interval. The labels will mainly be crucial when crossing critical trajectories. We will then specify orientation conventions.} Requesting that $\rho$ is order-preserving now specifies a total order on~$I^\div$. We provide~$I^\div$ with the (non-Hausdorff) topology generated by all intervals~$(a,b)$ where $a \neq y_l$ is never a left limit point and $b \neq y_r$ is never a right limit point for any $y \in W$.
\par
The construction can be extended to any embedded rectangle inside the open surface~$\Sigma ^\circ = \Sigma \setminus Z(\lambda)$ bounded by horizontal intervals and non-critical vertical flow lines, leaving the vertical directions untouched. We cover~$\Sigma^\circ$ by such rectangles, applying the construction to each of them. This gives the open divided surface~$\Sodiv$ (and analogously~$\Xodiv$).
\par
For the next step observe that this construction could have been obtained iteratively in any rectangular box, by first dividing at a subset of the vertical rays and then at the complementary set.
\par
\medskip
\paragraph{\textbf{Neighborhoods of critical points}} Let $z \in \Sigma$ be a zero of~$\lambda$ of order~$k$. There is a neighborhood~$z \in U \subset \Sigma$ such that $\varphi: U \to \DD$ is a $k+1$-fold cover of a disc  $\DD \subset \CC$ centered at the origin $o$ and such that $\lambda = \phi^* dz$ on~$U$. Let $\DD^\div$ be the disc divided at the imaginary axis. We construct $U^\div$ by first constructing $U_1^\div \to \DD^\div$ so that it becomes an unramified $k+1$-fold covering after puncturing at the origin and then construct $U^\div$ from $U_1^\div$ by dividing at the segments of $W \cap U$ which do not meet~$z$.
\par
Concretely, to construct $U_1^\div$ take $k+1$ copies of $\DD^\div$, removing the negative resp.\ positive imaginary axis, and label them as $\DD_{i,\pm}^\div$ with $i=0,\dots,k$. As a set, $U_1^\div$ is obtained from the union of the $\DD_{i,\pm}^\div$, identifying the right half plane in $\DD^\div_{i,-}$ and $\DD_{i,+}^\div$ and the left half plane in $\DD_{i,+}^\div$ and $\DD_{i+1,-}^\div$, indices taken mod~$k+1$. There is an obvious map $\varphi^\div: U_1^\div \to \DD^\div$ and we provide $U_1^\div$ with the coarsest topology so that $\varphi^\div$ is a local diffeomorphism away from zero and such that $\varphi^\div$-preimages of open neighborhoods of zero are open.
\begin{definition} The \emph{divided surface} $\Sdiv$ is obtained from the translation surface $(\Sigma,\lambda)$ by first replacing each standard neighborhood of a critical point of order $k$ with $\DD^{\div}_k$ and second replacing each flat rectangle by a rectangle divided at the spectral network.
\end{definition}
\par
The divided surface comes with surjective forgetful maps
\be
\rho_X^\div: \Xdiv \to X, \qquad 
\rho_\Sigma^\div: \Sdiv \to \Sigma,  
\ee
for which we usually just write~$\rho$. Moreover, there are continuous embeddings
\be
\iota_X: W  \to \Xdiv, \qquad 
\iota_\Sigma: W  \to \Sdiv, \qquad 
\ee
sending $w \mapsto \wh{w}$, for which we usually just write~$\iota$. 
\par
\begin{proposition}\label{prop:divprop}
The divided surfaces $\Xdiv$ resp.\ $\Sdiv$ are locally connected. Pullback via~$\rho$ induces an isomorphism between local systems on the initial and the divided surface.
\end{proposition}
\par
\begin{proof} Local connectedness can be checked on basis intervals, for which it is clear \cite[Proposition~3.3B]{Fenyes}. The isomorphism between spaces of local systems is given in \cite[Theorem~3.3C]{Fenyes} by reducing the statement to the map~$\rho$ on divided intervals.
\end{proof}
\medskip
\paragraph{\textbf{The fractured surface.}} The \emph{fractured surface}~$\Xfra$ resp.\ $\Sfra$ is the complement of $\iota(W)$ in~$\Xdiv$ resp.\ $\Sdiv$. Its main properties are summarized in the following proposition.
\par
\begin{proposition} \label{prop:fracprop}
  The fractured surfaces $\Xfra$ resp.~$\Sfra$ are compact Hausdorff spaces containing $X \setminus W$ resp.~$\Sigma \setminus W$ densely. The vertical flow on~$\Sigma \setminus W$ extends to a vertical flow
\be
V: \RR \times \Sfra \to \Sfra, \qquad (t,x) \mapsto V_{t}(x)
\ee
on $\Sfra$. The analogous statement holds locally on~$\Xfra$ after choosing a direction, i.e.\ for any open $U \subset X$ such that $q|_U$ admits a square root
and for any of the two choices of the vertical flow on $U \setminus W$ extends to
\be
V: \RR \times U \to \Xfra, \qquad (t,x) \mapsto V_{t}(x)\,.
\ee
\end{proposition}
\par
The extension of the flow is a straightforward check, the only non-trivial step is the verification that near the critical points the gluing is appropriate. The topological properties of the fractured surface will be proven below using a metric reinterpretation of the construction.
\par
Thanks to this proposition we may call in the oriented abelian case $(\Sigma,\lambda)$ for each $w \in W$ the $V$-orbit through~$w_l$ the \emph{left lane} and the $V$-orbit through~$w_r$ the \emph{right lane} along the ray containing~$w$. In the quadratic case we usually just say the \emph{lane through $w_l$ or $w_r$}, keeping in mind that due to the lack of orientation the subscripts of~$w$ are not canonical.
\par
\medskip
\paragraph{\textbf{The division metric}}
The division metric is motivated by the metric on sequence of letters in a finite alphabet, on which the shift acts as a dynamical system. For $x,y \in \Sigma$, their distance in the division metric is the time the vertical flow~$V_t$ keeps the leaves through $x$ and $y$ at the same distance, i.e.\ before they drift apart passing on different sides of a singularity.
\par
\begin{definition}
  Let $\steep>1$. The \emph{division metric}~$\ddiv = \ddiv_\steep$ of steepness~$\steep$ on a horizontal interval $I \setminus (I \cap W) \subset \Sigma\setminus W$ is defined by
  \[ \ddiv(x,y) = \steep^{-L^{\div}(x,y)}, \quad \text{for } x,y \in I 
  \] where $L^{\div}(x,y)$ is the maximal $L$, such that
  \[ V: (-L,L) \times (x,y) \to \Sigma^\circ, \quad (t,w) \mapsto V_{t}(w)
  \]
is defined with target in the complement of the zeros of~$\lambda$.
\par
The division metric $\ddiv_\steep(x,y)$ on $\Sigma \setminus W$ is defined as the infimum over all paths in~$\Sigma^\circ$ joining~$x$ to~$y$ that are compositions of horizontal and vertical segments (with break points in $\Sigma \setminus W$), where the vertical segments are measured in the flat metric and on horizontal segments we use~$\ddiv_\steep$.
\end{definition}
\par
From the definition it is obvious that $\ddiv_\steep$ is a pseudo-metric on $\Sigma \setminus W$. To show that it is indeed a metric, we can use that around any point in $\Sigma \setminus W$ we form a rectangle (in $\Sigma^\circ$) and $\ddiv_\steep$ is the $\ell^1$-product metric there and the lower bound follows from Lemma~\ref{le:IETest} below. The metric~$\ddiv_\steep$ is designed so that the following holds:
\par
\begin{proposition}\label{prop:fractured_via_division_metric}
The fractured surface is the completion of $\Sigma\setminus W$ with respect to
the metric~$\ddiv_\steep$ for any~$\steep > 1$. 
\end{proposition}
\par
\begin{proof} Every point~$x$ in $\Sfra$ is the limit of a Cauchy sequence in $\Sigma\setminus W$; in fact that sequence can be taken on a horizontal interval through~$x$. It remains to show that every Cauchy sequence has a limit and the two limits agree if and only if the Cauchy sequences are equivalent. Each Cauchy sequence eventually lies within a rectangle around a regular point or a rectangular neighborhood around a critical point. For rectangular neighborhoods and since we are using an $\ell^1$-product metric we may suppose that the Cauchy sequences lie on a horizontal interval~$I$. Now everything follows from the observation that points around $x \in I$ that fellow-travel under~$V_t$ with~$x$ for $t \in (-L,L)$ form a neighborhood $U_L(x)$, that $U_{L_2}(x) \subset U_{L_1}(x)$ for $L_1 \leq L_2$, and that
\bes
\bigcap_{L >0} U_L(x) \= \{x\}\,.
\ees
The last statement is a consequence of the finiteness of the $\lambda$-area of~$\Sigma$, which prevents infinitely long flat strips.
\par
For neighborhoods of critical points the argument is similar, using first the projection under the local $k+1$-fold cover.
\end{proof}
\par
\begin{proof}[Proof of Proposition~\ref{prop:fracprop}]
Separation of points is obvious unless they have the same $\rho$-image. To separate two $\rho$-preimages $w_\ell$ and $w_r$ of~$w$ use rectangles around the open intervals $(x,w_\ell)$ and $(w_r,y)$ for $x,y$ on the horizontal segment through~$w$. This shows the Hausdorff property.
\par
  A complete metric space is compact if it is totally bounded, i.e.\ for each $\epsilon>0$ it can be covered by finitely many $\epsilon$-balls. An $\epsilon$-ball in $\ddiv$ around a point in $\Sigma^\circ$ contains a rectangle of the form $I\times V$ of a vertical $\epsilon/2$-interval $V$ with a horizontal interval $I=(x,y)$, such that $L^{\div(x,y)}>-\frac{\log \epsilon/2}{\log \steep}$.  Here $x$ may be a left-limit point $x=a_r$ and $y$ may be a right-limit point $y=b_l$. Equivalently, a horizontal interval has diameter~$\epsilon/2$ if it does not intersect a trajectory of the spectral network $W_{\leq L}$ truncated at length $L=-\frac{\log \epsilon/2}{\log \steep}$. An $\epsilon$-neighborhood of a zero of order~$k$ similarly contains $k+1$-fold branched cover of such a rectangle. 
  \par
  We will now give a construction of a finite $\epsilon$-cover. Choose a non-critical horizontal trajectory $h$. Take a closed subset $H$ of $h$ in the usual topology, such that the boundary points lie on the truncated spectral network  $W_{\leq L}$ and the vertical distances between points of $H$ are bounded by~$\epsilon/2$. (This can always be achieved if the horizontal direction is minimal. If it is not, we can slightly shear the translation surfaces to obtain this property.) The spectral network truncated at length $L+\epsilon$ cuts $H$ into finitely many open horizontal intervals with respect to the usual topology $H=\bigcup_{i=1}^N H_i$. For each interval $H_i=(x,y)$ with boundary points on the spectral network denote by $H_i^{\mathrm{frac}}= \rho^{-1}H_i \setminus W=(x_r,y_l)$. Then the rectangles $H_i^{\mathrm{frac}}\times (-\epsilon/2,\epsilon/2)$ or, if $H_i$ has flat distance~$<\epsilon/2$ to a zero, the corresponding rectangles in the $k+1$-fold cover are contained in $\epsilon$-balls with respect to the division metric and cover $\Sfra$.   
\end{proof}
\par

\subsection{Zippered rectangles and suspension polygons}\label{sec:zipper}

There are many ways to present a translation surface or half-translation surface as a polygon. We briefly recall the construction of zippered rectangles going back to Veech  as a technical tool for the proofs below. Note that the standard use of IETs as discretization of the Teichmüller geodesic flow (i.e.\ \cite{Yoccoz_lecture} or \cite{BoissyLanneau} for the quadratic case) will not be relevant here.
\par
The input datum for the \emph{zippered rectangle construction} is a base interval~$I$, partitioned into a finite number~$d$ of intervals~$I_\alpha$, indexed by an alphabet~$\calA$, 
\begin{itemize}
\item of lengths $\ell_\alpha = |I_\alpha|$,
\item two maps $\pi_t, \pi_b: \calA \to \{1,\ldots,d\}$
\item and height data $\tau_\alpha$.
\end{itemize}
To construct a translation surface out of these data, build rectangles~$R_\alpha$ of height~$\tau_\alpha$ and width~$\ell_\alpha$, glue the lower ends to the top side of~$I$ in the order given by~$\pi_t$ and glue the upper ends to the lower side of~$I$ in the order given by~$\pi_b$. In order to build a translation surface, one has to glue ('zipper') the sides of the rectangles so that the result is a translation surface. As shown in detail e.g. in \cite{Yoccoz_lecture}, if the pair of permutations~$(\pi_t,\pi_b)$ is \emph{irreducible} and the~$\tau_\alpha$ satisfy some inequalities (the collection of them forms a \emph{suspension vector}), then there are unique positive $h_\alpha< \tau_\alpha$ such that
\begin{itemize}
\item gluing the interval $[0,h_{\pi_t^{-1}(i)}]$ on the right side of $R_{\pi_t^{-1}(i)}$ to the left of $R_{\pi_t^{-1}(i+1)}$ for all $i=1,\ldots,d-1$ and
\item gluing the interval $[h_{\pi_b^{-1}(i)},\tau_{\pi_b^{-1}(i)}]$ on the right side of $R_{\pi_b^{-1}(i)}$ to the left of $R_{\pi_b^{-1}(i+1)}$ for all $i=1,\ldots,d-1$
\end{itemize}
gives a (closed) translation surface~$(\Sigma,\lambda)$. In this presentation the singularities are located at the endpoints of the zippers, at height~$h_\alpha$ on the right side of each $R_\alpha$. \cite[Corollary~5.5]{Yoccoz_lecture} shows:
\par
\begin{lemma} \label{le:justIET}
Suppose that $(\Sigma,\lambda)$ is a translation surface whose vertical flow is minimal. For every interval~$I$ embedded in~$\Sigma$ whose left end is a singularity and whose right end is on the vertical spectral network, the surface can be reconstructed as a zippered rectangle over~$I$. 
\end{lemma}
\par
As the location of zeros is not immediate from knowing $(\pi_t,\pi_b,(\ell_\alpha), \tau_\alpha)$, it is also convenient to record instead the data $(\pi_t,\pi_b,(\ell_\alpha), h_\alpha)$. Geometrically, cut each rectangle $R_\alpha$ into two trapezoids along the unique saddle connection~$\zeta_\alpha$ connecting the zeros on the sides of $R_\alpha$, keep the lower (trapezoid) halves on top of the interval and glue the upper halves onto the bottom of the interval~$I$. The result is a \emph{suspension polygon}, bounded by non-vertical saddle connections.
\par
Instead of working with just one interval~$I$ as the base of a zippered rectangle, it is also possible to use two (or finitely many) and suppose for convenience that one end point is a singularity while the other is on the vertical spectral network. In particular this construction works for a pair of intervals~$I_1,I_2$ exchanged by the covering involution of a spectral cover. While it gets complicated to express exactly for which combinatorics and parameters this gives a legitimate translation surface (see \cite{BoissyLanneau}, who work on the quotient half translation surface), the same argument that every surface is presented in this way (see e.g.\ \cite[Item~5.2]{Yoccoz_lecture}) is unchanged compared to Lemma~\ref{le:justIET}. Using the viewpoint of suspension polygons we deduce from this:
\par
\begin{lemma} \label{le:quadIET}
Every double cover $(\Sigma,\lambda)$ of a half-translation surface~$(X,q)$ can be presented as the union of two polygons~$P_1$ and $P_2$, exchanged by the covering involution~$\sigma$, each of them bounded by a finite number of non-vertical saddle connections~$\gamma_i$.
\end{lemma}
\par
\medskip
We need some estimates on the homological decomposition of flow cycles. We define for any $x \in I$ and $n \in \NN$ the closed cycle $c_{x}([n])$ to be the flow starting from~$x$ in the vertical direction until we hit $I$ again for the $n$-th time, then return to~$x$ along a path in~$I$. Similarly, we let $c_x(t)$ be the  cycle flowing for distance~$t$ and then closing up in the (simply connected!) suspension polygon presentation.
\par
For each $\alpha \in \calA$ let $\theta_\alpha$ be the path following vertically the center of $R_\alpha$ and then closing up along~$I$. These paths form a basis of $H_1(\Sigma\setminus Z(\lambda),\ZZ)$, in fact the $\zeta_\alpha$ are the dual basis in $H_1(\Sigma, Z(\lambda),\ZZ)$, compare \cite[Section~4.5]{Yoccoz_lecture}. If we denote by $\lambda^\vee$ the dual of the class~$\lambda$ we may write each of the basis elements uniquely as
\be
\theta_\alpha \= \alpha_x  + \alpha_y + \theta_\alpha^\perp
\ee
with $\alpha_x, \alpha_y$ proportional to $\Re(\lambda^\vee)$ resp.\ to $\Im(\lambda^\vee)$ and with $\theta_\alpha^\perp$ in the symplectic orthogonal complement of their span.
\par
\begin{lemma} \label{le:IETest}
There exist constants $B_1,B_2 >0$ such that
\be \label{eq:ntbound}
c_{x}([n]) = c_{x}(t)  \qquad \text{for some $t \in [nB_1,nB_2]$}\,.
\ee
Moreover, we can write
\be
c_{x}(t) \= \frac{a(t)}{\area(\Sigma)^2} \Im (\lambda^\vee) + \frac{b(t)}{\area(\Sigma)^2} \Re (\lambda^\vee) +  \sum_{\alpha \in \calA}
c_\alpha(t) \theta_\alpha^\perp 
\ee
with $a(t)-t,b(t) \in \calO(1)$ and $0 \leq c_\alpha(t)$, such that $\sum_{\alpha} c_\alpha(t) \leq t/B_1$. 
\end{lemma}
\par
\begin{proof} The first statement is immediate from the zippered rectangle construction, in fact $B_1 = \min_\alpha \tau_\alpha$ and $B_2 = \max_\alpha \tau_\alpha$ work.
\par
For the second, observe that $c_x(t)$ follows a concatenation of paths $\theta_\alpha$ for a finite number~$n$ of times before we close up. The bound for~$n$ follows from the first statement.
\end{proof}

\subsection{Local systems and moduli spaces}
Here we recall some basic definitions for local systems and moduli spaces thereof. Abelianization will manipulate local systems by modifying their parallel transport operators. Therefore, we will start by recalling the correspondence between local systems and parallel transport operators.
\par
\medskip
\paragraph{\textbf{Local systems and parallel transport operators}}
Let $E$ be a smooth $G$-bundle. A parallel transport operator $\calP$ on $E$ associates to a smooth path $\gamma: [a,b] \to X$ from $x=\gamma(a)$ to $y=\gamma(b)$ an isomorphism in $\Iso(E_x,E_y)$, such that
\begin{itemize}
  \item[i)] $\calP(\epsilon_x)=\Id_{E_x}$, where $\epsilon_x$ is the constant path at $x$,
  \item[ii)] $\calP$ is invariant under reparametrization of the path, i.e. $\calP(\gamma)=\calP(\gamma \circ f)$ for each diffeomorphism $f: [a,b] \to [c,d]$,
  \item[iii)] $\calP$ is compatible with concatenation of paths, i.e. $\calP(\gamma_1)\calP(\gamma_2)=\calP(\gamma_1\circ \gamma_2)$ for concatenable paths $\gamma_1,\gamma_2$.
\end{itemize}  
\par    
A \emph{$G$-local system} is a locally constant sheaf over $\underline{G}$. 
\par
\begin{theorem}\label{theo:loc_sys_vs_trans} Let $E$ be a smooth $G$-principal bundle. There are one-to-one correspondences between categories of
  \begin{itemize}   
    \item[i)] flat connections $\nabla$ on $E$,
    \item[ii)] homotopy-invariant parallel transport operators on $E$,
    \item[iii)] local systems $\VV$ with $\VV \otimes_\CC C^\infty(X)=E$.  
  \end{itemize}
\end{theorem}
\begin{proof}
  This is a classical result. See \cite{flat_vs_parallel} for a modern approach. 
\end{proof}

\paragraph{\textbf{Moduli space of local systems}}
\begin{definition}
  Let $(S,P)$ be a topological surface with a set $P$ of marked points with $2g(S)-2+\vert P \vert>0$ and $S^\circ=S\setminus P$. Let $G$ be a complex reductive group. The \emph{moduli space of $G$-local systems / $G$-character variety} on $S^\circ$ is the categorical quotient
  \[ \chi_G(S^\circ)= \{ \rho: \pi_1(S^\circ) \to G \mid \rho \text{ homomorphism}  \}// G,  
  \] where $G$ acts on $\rho$ by conjugation. 
\end{definition}
For $G=\SL(2,\CC)$ the quotient is a geometric quotient on the subset of irreducible representations. The corresponding smooth locus of the quotient is of dimension $3(2g-2+\vert P \vert)$ (see \cite{Goldman}). For $G=\CC^\times$ conjugation acts trivially and hence the smooth locus has dimension $2g-1+\vert P \vert$ for $ P \neq \varnothing$ and $2g$ for $P=\varnothing$.
\par
\medskip
\paragraph{\textbf{Prym local systems}}
Let $\pi: \Sigma \to X$ be a two-to-one branched covering of Riemann surfaces. Denote by $\sigma: \Sigma \to \Sigma$ the involution exchanging the sheets. Let $R$ be the set of branch points of $\pi$ and further $N\subset X$ a set of punctures disjoint from $R$. Let $X^\circ=X\setminus N \cup R$, $\Sigma^\circ= \Sigma \setminus \pi^{-1}(N \cup R)$ be the punctured Riemann surfaces. In analogy with the Prym variety as a subvariety of the Jacobian of $\Sigma$ we formulate a Prym condition for $\CC^\times$-local systems on $\Sigma^\circ$. Note that for $\CC^\times$-local systems the monodromy along a closed loop is well-defined independent of the basepoint (as conjugation acts trivially).
\par
\begin{definition}\label{def:Prym}
  A $\CC^\times$-local system $\LL$ on $\Sigma^\circ$ is called a \emph{Prym local system} if for all closed paths $\gamma$ on $\Sigma^\circ$
  \[ \calP_{\LL}(\gamma)  \=\calP_{\LL}(\sigma \circ \gamma)^{-1}.   
  \]  
  Furthermore, it is called \emph{ramified} if for all paths $\epsilon$ freely contractible to a ramification point
  \[ \calP_{\LL}(\epsilon) \=-1. 
  \]
  We denote by $\chi_{\CC^\times}^{\Prym}(\Sigma^\circ)$ the subvariety of Prym local systems on $\Sigma^\circ$.
\end{definition}
The set of Prym local systems $\chi_{\CC^\times}^{\Prym}(\Sigma^\circ)$ is a subvariety of $\chi_{\CC^\times}(\Sigma^\circ)$ of dimension $2(g(\Sigma)-g(X))+\vert N \vert$. The Prym condition restricts the monodromy for paths $\epsilon$ contractible to the branch points to $\calP_{\LL}(\epsilon)~=~\pm 1$. The connected components are torsors for the subtorus of Prym local systems with $\calP_{\LL}(\epsilon)=1$ for all~ $\epsilon$. The set of ramified Prym local systems is therefore isomorphic to an algebraic torus of dimension $2(g(\Sigma)-g(X))+\vert N \vert$.    
\begin{lemma}\label{lemm:Prym}
  A $\CC^\times$-local system $\LL$ is ramified Prym if and only if $\pi_*\LL$ is an $\SL(2,\CC)$-local system on $X^\circ$.
\end{lemma}
\begin{proof}
  Let $\gamma$ be a loop at $x \in X$. Fix a preimage $y \in \pi^{-1}x$ and let $\wt{\gamma}$ be the lift of $\gamma$ starting at $y$. Then the second lift is given by $\sigma \circ \wt{\gamma}$. We separate the two cases of whether $\wt{\gamma}$ is a closed path on $\Sigma$ or not. First, if it is closed, then the monodromy of the pushforward along $\gamma$ is given by
  \be \label{eq:monod_closed}
  \calP_{\pi_*\LL}(\gamma) \= \begin{pmatrix} \calP_{\LL}(\wt{\gamma}) & 0 \\ 0 & \calP_{\LL}(\sigma \circ \wt{\gamma}) \end{pmatrix}\,.
  \ee
  Second, if $\wt{\gamma}$ is not closed, take any loop $\delta$ at $x$ freely contractible to a ramification point $z \in R$. Then $\wt{\delta^{-1} \ast \gamma}$ is a loop at $y \in \Sigma$ and its monodromy is treated by the previous formula. We are left with computing the monodromy of the pushforward along $\delta$. This can be done explicitly. Choose a vector $v \in \pi_*\LL_{x}=\LL_{y}\oplus \LL_{\sigma y}$, such that $\langle v \rangle = \LL_{y}$. Then $w=\calP_{\LL}(\wt{\delta})v \in \LL_{\sigma y}$ is linearly independent of $v$. Further, $\wt{\delta}^2=\epsilon$ for a loop $\epsilon$ on $\Sigma$ freely contractible to the branch point $\pi^{-1}z$ and hence $\calP_{\LL}(\wt{\delta})w=\calP_{\LL}(\wt{\delta}^2)v=\calP_{\LL}(\epsilon)v$. Therefore, the monodromy of the pushforward is represented with respect to $v,w$ by the matrix
  \be \label{eq:monod_at_branch_pt}
    \calP_{\pi_*\LL}(\delta) \= \begin{pmatrix} 0 & \calP_{\LL}(\wt{\epsilon}) \\ 1 & 0 \end{pmatrix}\,.
  \ee
  We conclude from formulas~\eqref{eq:monod_closed} and~\eqref{eq:monod_at_branch_pt}, that $\pi_*\LL$ is an $\SL(2,\CC)$-local system, in other words, $\det(\calP_{\pi_*\LL}(\gamma))=1$ for all closed loops $\gamma$, if and only if $\LL$ satisfies the ramified Prym condition.
\end{proof}
\par
\medskip
\paragraph{\textbf{Detecting pushforward local systems}} Here we aim for a useful criterion to detect whether a local system on $(X,q)$ is a pushforward from the spectral cover~$\Sigma$.
\par
The starting point is a presentation of $(\Sigma,\lambda)$ as in Lemma~\ref{le:quadIET}. Let $U \subset X$ be the ($\pi$-image of) the interior of one of the polygons~$P_i$ in that lemma. This open polygon~$U$ is simply connected and the complement in~$X$ of a finite number of saddle connections $\beta_j$ (for $j=1,\ldots,d$) that are disjoint except possibly for their endpoints. 
\par
The preimage $\pi^{-1}U=U_1 \sqcup U_2$ decomposes disjointly into two open subsets~$U_i$, the interiors of~$P_i$, exchanged by the covering involution. The saddle connections~$\beta_j$ on the boundary of~$U$ are of two kinds: those whose preimages join each $U_i$ to itself and those $\beta_j$ that connect~$U_i$ to the other piece~$U_{3-i}$. We call the latter \emph{branch cuts} and denote their index set by $B \subset \{1,\dots,d\}$. 
\par
\begin{lemma}\label{lem:char_push}
  A rank-two local system~$\EE$ on $X\setminus Z(q)$ is the pushforward of a rank-one local system~$\LL$  on $\Sigma\setminus \pi^{-1}Z(q)$, if and only if there exists a splitting $\EE|_{U}= \FF_1\oplus \FF_2$ into rank-one local systems on~$U$, such that for each $s \in \beta_j$ on a saddle connection in $\overline{U}\setminus U$ the transition function $\psi_{s}$ comparing the two sides of~$\beta_j$ is of the following form:
  \begin{itemize}
    \item[i)] If~$\beta_j$ is not a branch cut, it respects the splitting, i.e.\ 
      \bes \psi_{s}(\FF_1) \subset \FF_1, \quad \psi_s(\FF_2) \subset \FF_2, \qquad \text{if $j \not\in B$}
      \ees
    \item[ii)]
      If~$\beta_j$ is a branch cut, it permutes the splitting, i.e.\ 
      \[ \psi_s(\FF_1) \subset \FF_2, \quad \psi_s(\FF_2) \subset \FF_1, \qquad \text{if $j \in B$.} 
      \]
  \end{itemize}
\end{lemma}
\begin{proof} For the forward implication, if  $\EE= \pi_*\FF$, let $\FF_1=\FF|_{U_1}$ and $\FF_2=\FF|_{U_2}$. Then the statement is clear. For the converse, define~$\LL$ by~$\FF_1$ on $U_1$ and $\FF_2$ on $U_2$. With this definition and the conditions of the lemma, the functions~$\psi_s$ are indeed well-defined transitions of the patches of~$\LL$. It is obvious that the two constructions are indeed inverse to each other.
\end{proof}
Note that there is a choice in labeling the two factors $\FF_1$ and $\FF_2$ of the splitting. The two choices are related by $\FF'=\sigma^*\FF$. Note that $\pi_*\FF \cong \pi_*\sigma^*\FF$.

\subsection{Products in Banach algebras}

The microtome map in Theorem~\ref{thm:microtome_map} will be defined in terms of an infinite product over points in the spectral network. In this preliminary section we briefly introduce the notion of convergence for these products and prove a convergence criterion. 
\par
Let $B$ be a totally ordered set and $A: B \to \calA$ a function into a Banach algebra~$\calA$. A \emph{net in $\calA$} is a function $\calN: \Lambda \to \calA$ from a directed set $\Lambda$ into $\calA$. The set $\Lambda_B$ of all finite subsets of $B$ is a directed set ordered by inclusion and we can define a net in~$\calA$ by
\[ \prod A: \, \Lambda_B \to \calA, \quad S \to \prod_{b \in S} A_b, 
\] where the product is ordered by the induced total order on $S$. A net $\calN: \Lambda_B \to \calA$ \emph{converges} to $X \in \calA$ if for all open sets $U \subset \calA$ with $X \in U$, there exists a finite subset $S \in \Lambda_B$, such that $\calN(R) \subset U$ for all finite subsets $R \in \Lambda_B$ with $S \subset R$.
\par
\begin{lemma}\label{lem:approx_by_sequ}
  Let $\calN: \Lambda_B \to \calA$ be a net that converges to $X \in \calA$. Let $(B_n)_{n \in \NN}$ be a filtration by finite subsets $B_n \subset B$, such that $B_n \subset B_m$ for $n<m$ and $\bigcup_{n} B_n=B$. Then the sequence $\calN(B_n)$ converges to $X$.  
\end{lemma}
\begin{proof}
  For each finite set $R$ there exists an $N \in \NN$ such that $R \subset B_n$ for all $n>N$. Hence, the convergence follows from convergence of the net.
\end{proof}
\par
Let now $V$ be a finite-dimensional complex vector space and consider the algebra $\calA=\End(V)$ with the operator norm. A net of functions $\calN: \Lambda_B \to \mathsf{Fct}(\CC^n,\End(V))$ is said to converge uniformly to $F \in \mathsf{Fct}(\CC^n,\End(V))$, if for all compact sets $K \subset \CC^n$ and all $\epsilon > 0$, there exists a finite subset $S \in \Lambda_B$, such that $\Vert (\calN(R) - F)(\bfz) \Vert < \epsilon $ for all $\bfz \in K$ and for all finite subsets $R \in \Lambda_B$ with $S \subset R$ (or equivalently if it converges in the compact-open topology). In particular, if we assume $\calN$ to have holomorphic functions $\calN(R) \in \Hol(\CC^n,\End(V))$ as target, the uniform limit $F$ will be holomorphic as well. 
\par
We will now provide a convergence criterion for the product net $\prod A$. This is a streamlined and upgraded version of \cite[Appendix~C.6]{Fenyes} providing the uniform convergence of infinite ordered products of holomorphically varying factors.
\par
\begin{proposition}\label{prop:conv_crit}
  Let $B$ be a totally ordered set and $V$ a $\CC$-vector space. Fix a collection of functions $A: B \to \End(V)$. If the net
  \[ \sum \Vert A - \Id \Vert :\, \Lambda_B \to \RR, \quad S \mapsto \sum_{b \in S} \Vert A_b-\Id \Vert
  \] is convergent, then $\prod A$ converges as well. We denote the limit by $\prod_{b \in B} A_b$.
  \par
  Let $A: B \times \CC^{n} \to \End(V)$ be a function, such that $A_b(\bfz)$ is holomorphic for each $b \in B$. If $\sum \Vert A(\bfz)- 1 \Vert$ converges uniformly on compact sets in $\CC^n$, then $(\prod_{b \in B} A_b)(\bfz)$ is holomorphic in $\bfz$. 
\end{proposition}
\begin{proof}
  We need to show that $\prod A$ is a Cauchy net. That is, for all compact subsets $K \subset \CC^n$ and $\epsilon>0$ there exists a finite set $S \subset B$, such that
  \[ \Vert \prod_{b \in R} A_b(\bfz) - \prod_{b \in S} A_b(\bfz) \Vert < \epsilon
  \] for all $\bfz \in K$ and for all finite sets $R$ with $S \subset R$. We first claim that for each compact set $K \subset \CC^{n}$ there exists a $C_K >0$, such that $\prod_{b \in R} \Vert A_b(\bfz) \Vert < C_K$ for all finite sets $R$ and $\bfz \in K$.  By assumption there exists a $C_K>0$, such that $\sum_{b \in B}\Vert A_b(\bfz)- \Id \Vert < \log C_K$ for each $\bfz \in K$. Then for any finite set $R$ and $\bfz \in K$, such that $A_b(\bfz) \neq 0$ for all $b \in R$, 
  \[ \sum_{b \in R}\log \Vert A_b(\bfz) \Vert \leq \sum_{b \in R} \vert \Vert A_b(\bfz) \Vert-1 \vert \leq \sum_{b \in R} \Vert A_b(\bfz) -\Id \Vert < \log C_K\,.
  \] Exponentiating this equation yields the claim. For those $\bfz \in K$ where there exists some $b \in R$ with $A_b(\bfz)=0$ the claim is trivially true. 
  \par
  By the uniform convergence of $\sum \Vert A(\bfz)- 1 \Vert$ there exists a finite set $S_K \subset B$, such that $\sum_{b \in R\setminus S_K} \Vert A_b(\bfz) -\Id \Vert \leq \frac{\epsilon}{C_K}$ for all $\bfz \in K$ and for all finite sets $R$ containing $S_K$. Let now $R$ be a finite set with $S_K \subset R$. We label the elements of $R\setminus S_K$ by $r_1,\dots,r_N$ and denote by $R_i=S_K \cup\{r_1,\dots, r_i\}$ and $R_0=S_K$. Then
  \bas
  &\Big\Vert \prod_{b \in R} A_b(\bfz) - \prod_{b \in S_K} A_b(\bfz) \Big\Vert \\
  = \ &\Big\Vert \sum_{i=1}^N \Big(\big(\prod_{b \in R_{i-1}, b<r_i } A_b(\bfz)\big)(A_{r_i}(\bfz) - \Id) \big(\prod_{b \in R_{i-1},b >r_i} A_b(\bfz)\big)\Big) \Big\Vert \\
  \leq \ &\sum_{i=1}^N \prod_{b \in R_{i-1}} \Vert A_b(\bfz) \Vert \Vert (A_{r_i}(\bfz) - \Id) \Vert \leq  C_K \cdot \sum_{i=1}^N  \Vert (A_{r_i}(\bfz) - \Id) \Vert \\
  \leq \ &\epsilon 
  \eas
  The first equality is the telescoping sum, the third uses the claim proven above and the last inequality uses the assumption on $S_K$. Therefore, we showed that the product converges uniformly on compact sets $K \subset \CC^n$. Hence, the limit is a holomorphic function of $\bfz \in \CC^n$.
\end{proof}

\section{The microtome map} \label{sec:micro}

In this section we prove abelianization and non-abelianization via the microtome approach. The basic strategy is to first pullback the local system to the fractured surface. Here the condition of uniform hyperbolicity provides a pointswise splitting into stable and unstable line. Then the local system on the fractured surface can be reglued along the spectral network using a so-called infinitesimal gluing datum. The reglued local system can be shown to be the pushforward $\pi_*\LL$ of a $\CC^\times$-local system $\LL$ on the canonical cover. We run the procedure twice: first in Section~\ref{sec:microAbCase}, for abelian differentials, i.e., for the surface~$(\Sigma, \lambda)$. In a second round in Section~\ref{sec:microQuadCase}, we list the necessary modifications for the quadratic differential $(X,q)$. Finally, in both cases, we determine conditions on the infinitesimal gluing datum that guarantee extendability over the zeros. We start by introducing uniformly hyperbolic local systems in Section~\ref{sec:UHL} and infinitesimal gluing data in Section~\ref{sec:IGD}.
\subsection{Uniform hyperbolicity} \label{sec:UHL}

We recall basic properties of uniform hyperbolicity in the following setup: Let $\EE$ be an $\SL(2,\CC)$-local system on a punctured \emph{translation surface} $(\Sigma \setminus Z(\lambda),\lambda)$ with \emph{minimal vertical flow $V_t$}. In the following, denote by $\nu_{t,y}$ the path along that flow line starting at $y$ and ending at $V_t(y)$.  We abuse the same letter~$\EE$ for the pullback local system on the divided surface~$\Sdiv \setminus Z(\lambda)$ along~$\rho$ as in Proposition~\ref{prop:divprop}. Parallel transport on~$\EE$ along the vertical flow~$V_t$ is thus well-defined for the restriction of~$\EE$ to the fractured surface.  Thanks to Proposition~\ref{prop:fracprop} we are thus in the context of a cocycle over a flow on a compact metric space. In this context we recall the following standard definition, see \cite[Section~2]{Avila}, extended from $\SL_2(\RR)$-cocycles to the subgroup of $\GL_2(\CC)$ of matrices whose determinants have absolute value one in \cite{DFLY}, see also \cite[Section~5]{Fenyes}.
\par
In the following definition we use a continuous inner product with corresponding norm~$\Vert \cdot \Vert$ on $\EE|_{\Sfra}$. As the fractured surface $\Sfra$ is compact it does not matter, which one we take.
\par
\begin{definition}\label{def:hyperbolic}
 An $\SL(2,\CC)$-local system $\EE$ on the fractured surface is \emph{uniformly hyperbolic}, if there exist sections $s,u \in \Map(\Sfra, \PP\EE)$ generating a splitting $\EE_y=F_{s,y} \oplus F_{u,y}$ and constants $c>0, \dec >1$ (independent of $y \in \Sfra$), such that
  \begin{itemize}
  \item[i)] flow-invariance: $\calP_{\EE}(\nu_{t,y})F_{s,y} \subset F_{s,V_t(y)},\ \  \calP_{\EE}(\nu_{t,y})F_{u,y} \subset F_{u, V_t(y)}$, and 
    \item[ii)] exponential decay: $\Vert \calP_{\EE}(\nu_{\pm t,y})v_{\pm}(y) \Vert \leq c \dec^{-t}\Vert v_{\pm,y}\Vert $ for all $t >0$ and for all $v_+ \in F_{s,y}$ and  $v_- \in F_{u,y}$.   
  \end{itemize}
  hold. We say that $\EE$ is a \emph{uniformly hyperbolic local system} (UHL) in this case and refer to the above condition as an \emph{exponential splitting}.
\end{definition}
\par
The main result \cite[Theorem~1.1]{DFLY} (essentially dating back to \cite[Proposition~2]{Yoccoz_SomeQuestions}) gives the following equivalent criterion for uniform hyperbolicity:
\par
\begin{proposition} \label{prop:UEG}
The $\SL_2(\CC)$-local system~$\EE$ is UHL if and only if~$\EE$ has \emph{uniform exponential growth}, i.e., there exist constants $c>0$ and $\dec>1$, such that $\Vert \calP_{\EE}(\nu_{t,y})\Vert \geq c \dec^{|t|}$ for all $t \in \RR$ and for all $y \in \Sfra$.
\end{proposition}
\par  
\medskip
\paragraph{\textbf{Uniform hyperbolicity is an open condition}}
Uniform hyperbolicity is a equivalent to the \emph{conefield criterion}, as shown on \cite[page~6]{Avila} (for the case  $\SL_2(\CC)$, despite the paper's title). Here a \emph{conefield} is an open subset $U \subset \PP\EE$ such that all fibers are non-empty and have closure strictly contained in $\PP\EE$. The conefield criterion for a flow asks that there is $t_0>0$ such that $\calP_\EE(\nu_{t,y})v \in U$ for all $t>t_0$ and all $v \in \overline{U}$. For small enough variation of a uniformly hyperbolic local system the same conefield does the job. In particular the conefield criterion implies:
\par
\begin{proposition} \label{prop:UHLopen}
The set of uniformly hyperbolic~$\SL_2(\CC)$-local systems is open.
\end{proposition}
\par
The following refined property of the sections $s,u$ of an UHL is needed for the convergence statement in Lemma~\ref{lemm:isabelian}. The proof is given in \cite[Proposition~E.A and~5.5.A]{Fenyes}.
\par
\begin{proposition} \label{prop:suLipschitz}
  If $\EE$ is UHL and~$A$ is as in Definition~\ref{def:hyperbolic}, then the sections $s,u \in \Map(\Sfra, \PP\EE)$ are Lipschitz continuous if $\PP\EE$ is provided with the sine metric and $\Sfra$ has the division metric of steepness~$A^2$.
  \end{proposition}
\par
\medskip
We apply the UHL definition also to $\CC^\times$-local systems in the following  way:
\par
\begin{definition}\label{def:UH_LLvee}
  A $\CC^\times$-local system $\LL$ is called \emph{uniformly hyperbolic} with respect to the vertical flow, if $\LL \oplus \LL^{\vee}$ is a uniformly hyperbolic local system and the splittings agree, i.e. 
  \[ \LL_y \=F_{s,y}  \quad \text{ and } \quad \LL^{-1}_y\=F_{u,y}\,.
    \] for all $y \in \Sigma$. 
\end{definition}
\par

\subsection{Infinitesimal gluing data} \label{sec:IGD}

Uniform hyperbolicity allows us to describe the transition across the spectral network by a collection of parabolic endomorphisms, the infinitesimal gluing data that we now introduce.

\par
\begin{lemma}\label{lem:extend_stable_direction}
  Let $\EE$ be a uniformly hyperbolic $\SL(2,\CC)$-local system. Consider
$w \in W \setminus Z(\lambda)$ that lies on a forward critical leaf~$l$. Then 
the unstable directions agree $u(w_l) =  u(w_r)$ on the left and right limit points above~$w$. For $w$ on a backward critical leaf the same statement holds for the stable direction $s$ instead of $u$.
\end{lemma}
\par
\begin{proof}
  For $w \in W^-$ on a forward critical leaf the backward flow $V_{-t}(w)$ is defined for all times $t\geq 0$. Recall  from Proposition~\ref{prop:divprop} the identification of local systems on $\Sigma$ and $\Sfra$. Using the continuous dependence of the parallel transport on the path we can compare the parallel transport of $w_l,w_r$ along the backward flow
  \ba \calP_{\EE}(\nu_{-t,w_l})&\=\lim\limits_{y \to w_l} \calP_{\EE}(\nu_{-t,y}) \= \lim\limits_{y \to w} \calP_{\EE}(\nu_{-t,y}) \\
    &\= \lim\limits_{ w \leftarrow y} \calP_{\EE}(\nu_{-t,y}) \=  \lim\limits_{w_r \leftarrow y} \calP_{\EE}(\nu_{-t,y}) = \calP_{\EE}(\nu_{-t,w_r}) \,.
  \ea 
  Here we distinguish the left-sided limit $y \to w$ from the right-sided limit $w \leftarrow y$. Note that the unstable direction only depends on the backward flow \footnote{see \cite[Proof of Prop. 2]{Yoccoz_SomeQuestions} or \cite[Proof of $(a) \Rightarrow (b)$, page 5]{DFLY}}. Therefore, the unstable directions of the left limit point $w_l \in \Sfra$ and the right limit point $w_r \in \Sfra$ agree.    
\end{proof}
\par
The previous Lemma~\ref{lem:extend_stable_direction} induces a natural filtration on the critical leaves $F_{u,w}\subset \EE_w$ for $w \in W^-$ and $F_{s,w} \subset \EE_w$ for $w \in W^+$ that is flow-invariant in the sense of Definition~\ref{def:hyperbolic} (i). For a vector space $V$ of dimension~$2$ with a complete filtration $0 \subsetneq F \subsetneq V$ we denote by $\U(V,F)$ or simply~$U(V)$ the group of unipotent automorphisms of $V$ with respect to the filtration.
\par
\begin{definition} \label{def:infGD}
An \emph{infinitesimal gluing datum} is a map $s: W \setminus Z(\lambda) \to \U(\EE|_{W})$ associating  to each point on the spectral network a unipotent automorphism with respect to the filtration given by Lemma~\ref{lem:extend_stable_direction} that is flow invariant, i.e.
  \[ s_{V_t(w)} \=  \calP_{\EE}(\nu_{t,w})s_w\calP_{\EE}(\nu_{t,w})^{-1}\,.
  \]
In particular, $s$ is continuous along flow lines.  
\end{definition}
\par
In view of the abelianization, the notion of infinitesimal gluing datum extends to a hyperbolic local system $\LL \oplus \LL^\vee$, where in accordance with Definition~\ref{def:UH_LLvee} we consider the filtration  $\LL_w^{-1} \subset (\LL \oplus \LL^{-1})_w$ for $w \in W^-$ and $\LL_w \subset (\LL \oplus \LL^{-1})_w$ for $w \in W^+$.
\par
Recall that the definition of the local system on the divided surface as pullback provides an identification of the fibers over $w_l$, $\wh{w}$, and $w_r$ for any $w \in W$. This makes the following lemma obvious: 
\par
\begin{lemma} \label{le:assUnip}
Let $\EE$ be a uniformly hyperbolic $\SL(2,\CC)$-local system and $w \in W^-$. Then there is a unique unipotent area-preserving automorphism $s_w \in U(\EE_{\wh{w}}, F_{u,w})$ that maps $F_{s,{w_l}}$ to $F_{s,{w_r}}$. The same statement holds for $w \in W^+$ with the role of stable and unstable directions swapped. The assignment $w \mapsto s_w$ is continuous and flow-invariant.
\end{lemma}
\par
We call the collection of unipotents given by Lemma~\ref{le:assUnip}
the \emph{infinitesimal gluing datum associated with $\EE$}.
\par
\medskip
\paragraph{\textbf{Framed uniformly hyperbolic local systems}} To write the infinitesimal gluing datum in matrices, we introduce a suitable basis, which leads to the following notion.
\par
\begin{definition}  \label{def:framedLS}
  Let $\EE$ be an $\SL(2,\CC)$-local system on a translation surface $(\Sigma,\lambda)$. A \emph{framing} $\bfb=(b_u,b_s)$ is a choice of sections $b_u$ of $\EE$ on $W^-$ and $b_s$ of $\EE$ on $W^+$ that is flow-invariant
\[ \calP_{\EE}(\nu_t(w))b_u(w)\=b_u(V_t(w)), \quad
\calP_{\EE}(\nu_t(w))b_s(w)\=b_s(V_t(w)) \]
and determines the unstable (resp.\ stable) direction
\[ \langle b_u(w) \rangle \= u(w), \quad \left(\text{resp.} \quad
\langle b_s(w) \rangle \= s(w)\right)
  \] for all $w \in W^-$ (resp. $w \in W^+$). The tuple $(\EE,\bfb)$ is called \emph{framed uniformly hyperbolic $\SL(2,\CC)$-local system}.  
\end{definition}
\par
We observe that a framing~$\bfb$ of~$\EE$ induces a framing at each point $w_l$  (and similarly at~$w_r$) on a lane of~$\Sfra$ in the classical sense, i.e.\  a basis of $\EE_{w_l}$. Namely, suppose that~$\rho(w_l)$ lies on a backward critical leaf. Then we take as first basis element~$b_1 = b_s(w_l)$ the one determined by the framing. As second basis element~$b_2$ we take the generator of the unstable direction at~$w_l$, such that $\langle b_1,b_2 \rangle = +1$. In case of~$\rho(w_l)$ on a forward critical leaf, we take as second basis element $b_2 = b_u(w_l)$ and proceed the same way.
\par
\begin{remark} 
\textrm{In the sequel we often choose a base point~$y_0 \in \Sfra$ in the fractured surface (and use the same letter for its image in~$\Sigma$). For convenience we will always choose~$y_0$ to lie on a (left or right) lane. By the preceding paragraph, we get a framed local system, i.e., we may associate with $(\EE,\bfb,y_0)$ a representation $\pi_1(\Sigma^\circ,y_0) \to \SL_2(\EE_{y_0})$. 
}\end{remark}
\par
Let $R$ be the set of all critical leaves, i.e. positive and negative imaginary axes at all the zeros of~$\Sigma$. The cardinality of $R$ is $\sum 2(m_i+1)$. Obviously $R = R^+ \cup R^-$ can be split into backward critical leaves and forward critical leaves. Aiming for dimension counts we observe:
\par
\begin{lemma} \label{le:TonFraming}
Let $R$ be the set of critical leaves in $W$. Then the torus $\TT^{\frame}=(\CC^\times)^R$ acts simply transitively on the set of framings of a fixed uniformly hyperbolic $\SL(2,\CC)$-local system by acting  diagonally with respect to the basis $b_1,b_2$ with weights $1,-1$. 
\end{lemma}
\begin{proof}
  Let $(\EE, \bfb)$ be a framed UHL.  For $w \in W^-$ any other framing at~$w$ is given by $s b_u(w)$ with $s \in \CC^\times$. By the flow-invariance this determines the new framing on the whole forward critical leaf. The same argument applies to the backward critical leaf.  Conversely, any framing is of this form.
\end{proof}
\par
\medskip
\paragraph{\textbf{Parametrization of infinitesimal gluing data}} A framing $(\EE,\bfb)$ allows us to coordinatize the infinitesimal gluing data, as the name suggests. Suppose that $w \in W^-$ belongs to a forward critical ray. Then the framing gives us a basis $b_s(w_l), b_u(w_l)$ and $b_s(w_r), b_u(w_r)$ on both the left and the right lane above this point.
\par
In this basis the unipotent endomorphism $s_w$ of Lemma~\ref{le:assUnip} is given by 
\be \label{eq:defglue}
s_w \=\begin{pmatrix} 1 & 0 \\ \beta^-_{w} & 1  \end{pmatrix} \quad \text{resp.} \quad s_w \=\begin{pmatrix} 1 & \beta_{w}^+ \\ 0 & 1  \end{pmatrix} \quad
\text{for $w \in W^-$ and $w \in W^+$}
\ee
for constants $\beta_w^{\pm} = \beta^{\pm}_r$ that only depend on the critical leaf~$r \in R$ of the spectral network. We denote the tuple of all these \emph{gluing parameters} by~$\bfbeta = (\beta_r^\pm) \in \CC^R$.
\par
\begin{definition}  \label{def:framedSLS}
  The space of \emph{framed sliced local systems} is the Cartesian product
\bes \wt{\calM} \= \{ \text{framed uniformly hyperbolic } \CC^\times\text{ -local systems on } \Sigma^\circ \} \times \CC^R \,.
\ees
A typical point in $\wt{\calM}$ is denoted by $(\LL,\bfb,\bfbeta)$.
A framed sliced local system $(\LL,\bfb,\bfbeta)$ is called \emph{irreducible}, if there are rays $r,r'$ (possibly equal) the gluing parameters  $\beta_r^+$ and $\beta_{r'}^-$ are non-zero. Denote by $\wt{\calM}^\times\subset \wt{\calM}$ the subset of irreducible framed sliced local systems. 
\end{definition}
\par
The action of the torus ~$\TT^{\frame}=(\CC^\times)^R$ from Lemma~\ref{le:TonFraming} changing the framing induces an action on $\wt{\calM}$ acting simultaneously on the framing and the gluing parameters by
\be \label{eq:Tframeaction}
\TT^{\frame} \times \CC^R \to \CC^R, \quad (\bft,\bfbeta) \mapsto (\wt{\bfbeta})\,, 
\ee
where $\wt\beta_{r}^- = t_{r}^2\beta_{r}^-$ for $r^- \in R^-$ and $\wt\beta_{r}^+ =t_{r}^{-2} \beta_{r}^+$ for $r \in R^+$.
\par
We also need to consider the~$\CC^\times$-action that acts on the set of gluing parameters by overall scaling. We will later see that this corresponds to conjugation by some diagonal matrices in $\SL_2(\CC)$. For $\mu \in \CC^\times$ we define
\be  \label{eq:conjrescaling}
(\mu \ast \bfbeta)_r \= \begin{cases}
\mu^2 \,\,\beta^+_r, & \text{if $r \in R^+$} \\
\mu^{-2} \beta^-_r, & \text{if $r \in R^-$.}
\end{cases}
\ee
\par
\begin{definition} \label{def:SLS}
  The space of \emph{irreducible sliced local systems} is the analytic categorical quotient
  \[ \calM \= \wt{\calM}^\times/(\TT^\frame \times \CC^\times)
  \]
  of the framed space $\wt{\calM}^\times$ by the actions~\eqref{eq:Tframeaction} and~\eqref{eq:conjrescaling}.
\par
\end{definition}
\par
As a sanity check in view of the main theorem in this section we note:
\par
\begin{lemma}
  Let $\mu=(m_1,\dots,m_n)$ be a partition of $2g-2$ and $(\Sigma,\lambda) \in \omoduli(\mu)$ be an abelian differential with no vertical saddle connections. Then the space of irreducible sliced local systems $\calM$ is a smooth complex manifold of dimension $6g(\Sigma)-6+3n$. The dimension agrees with the dimension of the moduli space of $\SL(2,\CC)$-local systems on $\Sigma \setminus Z(\lambda)$. 
\end{lemma}
\begin{proof}
  The complex dimension of the moduli space of $\CC^\times$-local systems on $\Sigma \setminus Z(\lambda)$ is $2g(\Sigma)-1+n$, where $n$ is the number of zeros. There is one framing and one gluing parameter for each critical leaf. Hence, the space of framed sliced local systems is of dimension
  \[ 2g(\Sigma)-1+n +2\sum\limits_{i=1}^n 2(m_i+1) \= 10g(\Sigma)-9+5n. 
  \]
  The action by the torus $\TT^\frame$ is free and the quotient is smooth of dimension $6g-5+3n$. The action of $\CC^\times$ has a smooth quotient of dimension $6g-6+3n$ on its stable locus, which is the set of irreducible framed sliced local systems $\wt{\calM}^\times$. 
\end{proof}

\subsection{The microtome map and abelianization in the abelian case} \label{sec:microAbCase}

Consider a point~$y$ in a translation surface $(\Sigma,\lambda)$ where the horizontal trajectory emanating from a base point~$y_0 \in \Sigma$ and the vertical trajectory emanating from~$y_0$ meet. Start with a basis $B = \{b_1,b_2\}$ of $\EE_{y_0}$ with $b_1 \in F_{s,y_0}$ and $b_2 \in F_{u,y_0}$ in the stable and unstable direction. There are two natural ways to obtain a basis $C = \{c_1,c_2\}$ of $\EE_{y}$ with $c_1 \in F_{s,y}$ and $c_2 \in F_{u,y}$ in the stable and unstable direction. The first way is by parallel transport along the flow in the vertical direction, relying on Definition~\ref{def:hyperbolic}~i). The second way is by composing the (upper and lower) unipotent maps $s_b$ for the (infinitely many) break points~$b$, where the spectral network meets the horizontal interval $J=[y_0,y]$. This composition is called the \emph{microtome map}~$\sigma_J$. By construction, the two bases of~$\EE_y$ obtained in this way differ by a rescaling of the basis vectors, i.e.\ a diagonal matrix in $\SL_2(\CC)$. This will be the monodromy of the non-abelianized local system~$\LL \oplus \LL^\vee$ along the path composed of the vertical segment and the return along~$J$.
\par
From this description it would be natural to consider the microtome map associated to any horizontal interval $J=[x,y] \subset \Sdiv$ as an element of $\SHom(\EE_x,\EE_y)$.  Technically it is more convenient to use the parallel transport of~$\EE$ along $J$ to transport everything back to the base point~$x$ and consider the microtome map as an area-preserving automorphism $\sigma_J \in \SL(\EE_x)$. Then $\sigma_J$ will be fully determined by the infinitesimal gluing datum, without further reference to~$\EE$.
\par
In the following, for $p_1,p_2 \in J$ denote by $\delta^{p_1,p_2}$ the path along $J$ from~$p_1$ to~$p_2$. Furthermore, we call an interval $J=[x,y]$ positively (negatively) oriented if the orientation aligns with (is opposite to) the orientation of the horizontal foliation and set $\sgn(J)= 1$ ($\sgn(J)=- 1$). Moreover, note tha,t since $\EE$ is a $\rho$-pullback from $\Sigma$, the fibers $\EE_{b^l}=\EE_b= \EE_{b^r}$ are naturally identified.
\par
\begin{theorem}\label{thm:microtome_map}
  The infinite ordered product 
\be  \label{equ:sigma_J_1}
\sigma_J \= \prod\limits_{b \in \brk(J)} \calP_{\EE}(\delta^{x,b})^{-1} \circ s_b^{\sgn(J)} \circ \calP_{\EE}(\delta^{x,b})    
\ee
converges with respect to the operator norm to an element $\sigma_J \in \SL(\EE_x)$.  We refer to $\sigma_J$ as the \emph{microtome map}.
\par
Furthermore, for each $L>0$ consider the set of break points $\{b_1,\dots,b_{N(L)}\}$, where~$J$ intersects the truncated spectral network $W_{\leq L}$ of length $\leq L$, ordered in~$J$ increasingly with respect to its orientation. Set $b_0=x$. Then $\sigma_J$ is the limit of the finite products
\be \label{equ:sigma_J_2}
\sigma_J \= \lim\limits_{L \to \infty}\calP_{\EE}(\delta^{b_{N(L)},x
}) \circ \prod_{i=1}^{N(L)} s_{b_i}^{\sgn(J)} \circ \calP_{\EE}(\delta^{b_{i-1},b_{i}})\,.
\ee
\end{theorem}
The first formula~\eqref{equ:sigma_J_1} is a coordinate-free version of the formula in \cite[Section~7.3]{Fenyes}. The second formula~\eqref{equ:sigma_J_2} gives a computable approximation of the microtome map.
\par
\begin{proof} The first formulation
converges by the same argument given in \cite[Section~7.3]{Fenyes}.  By Lemma~\ref{lem:approx_by_sequ} we conclude that for each filtration $(A_n)_{n \in \NN}$ by finite subsets $A_n \subset \brk(J)$ with $A_n \subset A_m$ for $n\leq m$ and $\bigcup_{n \in \NN} A_n=\brk(J)$ the associated sequence converges
  \[  \prod_{b \in A_n} \calP_{\EE}(\delta^{x,b})^{-1} \circ s_b^{\sgn(J)} \circ \calP_{\EE}(\delta^{x,b}) \rightarrow \sigma_J \qquad (n \to \infty)
  \]
  Note that the set of break points $\brk(J)$ is countable and hence $N(L)$ jumps at countably many places $(L_n) \in \RR_{\geq 0}^\NN$. Therefore, the subsets $A_n=\{b_1,\dots,b_{N(L_n)}\}$ define a filtration of the break points. Now, formula~\eqref{equ:sigma_J_2} is equal to formula~\eqref{equ:sigma_J_1} restricted to the finite index set $\{b_1,\dots,b_{N(L_n)}\}$ using the homomorphism property of the parallel transport.
\end{proof}
\par
Now, we are ready to define the non-abelianization map for every path so that we indeed get a local system~$\LL \oplus \LL^\vee$ and formulate in Theorem~\ref{thm:NonAbSigma} a bijective correspondence, once we also record the infinitesimal gluing data. The following terminology suggests how we proceed:
\par
\begin{definition}
A \emph{flow-and-hop} path is a path that is a concatenation of paths along vertical intervals~$V_i$ and horizontal intervals $J_i$.
\end{definition}
\par
Up to homotopy relative to the endpoints, every path~$\gamma$ in $\Sigma \setminus Z(\lambda)$ can be written as a flow-and-hop path (also avoiding $Z(\lambda)$), i.e.
\be \label{eq:flowhop}
\gamma \= \gamma_{J_n} \circ \gamma_{V_n} \circ \cdots \circ \gamma_{J_1} \circ \gamma_{V_1}\,,
\ee
where the intervals $J_j$ and $V_j$ may also degenerate to a point. 
\par
We use this to state the main result of this section.
\par
\begin{theorem}[Abelianization for flat surfaces] \label{thm:NonAbSigma}
Fix a translation surface $(\Sigma,\lambda)$ such that there are no vertical saddle connections. There is a one-to-one correspondence between 
  \begin{itemize}
  \item[a)] irreducible uniformly hyperbolic $\SL(2,\CC)$-local systems~$\EE$, and
\item[b)] irreducible sliced local systems $(\LL,s) \in \calM$.
\end{itemize}
This map is a biholomorphism with respect to the natural analytic structures on the space of local systems and on $\CC^R$ for the gluing datum.
\end{theorem}
\par
The composition map $\chi_{\SL(2,\CC)}(\Sigma^\circ) \to \chi_{\CC^\times}(\Sigma^\circ)$ of the map in the theorem with the forgetful map retaining just the local system~$\LL$  is called \emph{abelianization}.
\par
The map from a) to b) is essentially constructive. For any path~$\gamma$ based at~$y_0$ we write it as a flow-and-hop path as in~\eqref{eq:flowhop}. The parallel transport of $\LL \oplus \LL^\vee$ along~$\gamma$ is
then given by
\be \label{eq:PLLvee}
\calP_{\LL \oplus \LL^\vee}(\gamma) \= \calP_\EE(\gamma_{J_n}) \circ \sigma_{J_n}^{-1} \circ \calP_\EE(\gamma_{V_n}) \circ \cdots \circ  \calP_\EE(\gamma_{J_1}) \circ \sigma_{J_1}^{-1} \circ \calP_\EE(\gamma_{V_1})\,.
\ee
\par
We need to check the following:
\par
\begin{lemma}\label{lemm:isabelian} The parallel transport in~\eqref{eq:PLLvee} is well-defined, a homomorphism, and produces diagonal matrices in $\SL_2(\CC)$ with respect to the basis~$B$ at the base point~$y_0$.
\end{lemma}
\par
\begin{proof} As temporary notation, denote by $\EE'$ the local system defined by~\eqref{eq:PLLvee}. Homomorphy is obvious by definition once we have well-definedness. For the well-definedness we only need to check that the parallel transport along a rectangle with vertical and horizontal sides is trivial as any homotopy can be written as the composition of homotopies around rectangles. This follows easily from~\eqref{equ:sigma_J_2} and the flow-invariance of the infinitesimal gluing datum in Definition~\ref{def:infGD}.
\par
To see that the resulting local system $\EE'$ is diagonal with respect to the basis~$B$ observe that parallel transport along the vertical flow obviously preserves the stable and unstable direction. So we need to show that this is also true for the microtome maps~$\sigma_{J_i}$. This is equivalent to the unstable/stable direction considered as a section $u,s: J_i \to \PP(\EE')$ being flat with respect to the induced flat structure on $\PP(\EE')$. Note that by definition the restrictions to the fractured surface $\Sfra$ of $\EE$ and $\EE'$ are identified. Hence, by Proposition~\ref{prop:suLipschitz} the functions $u,s$ are Lipschitz with respect to the division metric on $J^{\mathrm{frac}}$ and the sine metric on $\PP(\EE')$. Furthermore, by definition of $s_b$ the stable/unstable direction of $\EE'$ agree at each break $b$, i.e.\
\[ u(b^l)\=u(b^r), \quad  s(b^l)\=s(b^r).
\] Therefore by \cite[Theorem~3.3K]{Fenyes}, the sections $u,s$ are flat . 
\end{proof}
\par
\begin{proof}[Proof of Theorem~\ref{thm:NonAbSigma}] \quad We first show a bijective correspondence between the framed versions of the two spaces in the theorem and then show that the correspondence descends. We start with a framed UHL $(\EE,\bfb$). Formula~\eqref{eq:PLLvee} defines another local system, which by Lemma~\ref{lemm:isabelian} has a reduction of structure group to the diagonal torus hence is isomorphic to $\LL \oplus \LL^{-1}$, where we use the convention that $\LL$ corresponds to the stable direction. As we did not change the parallel transport along vertical leaves, the $\CC^\times$-local system $\LL$ is uniformly hyperbolic. Moreover, Lemma~\ref{le:assUnip} and the choice of framing define the gluing parameters, as defined in~\eqref{eq:defglue}.
\par
The converse implication from~(b) to~(a) of Theorem~\ref{thm:NonAbSigma} is given by reversing the construction. Start with a framed sliced local system $(\LL,\bfb,\bfbeta)$ that is uniformly hyperbolic. Extending the maps in~\eqref{eq:defglue} by flow-invariance defines an infinitesimal  gluing datum $s: W\setminus Z(\lambda) \to \U(\LL \oplus \LL^\vee|_W)$. We can associate to the infinitesimal gluing datum a microtome map essentially by formula~\eqref{equ:sigma_J_1}, more precisely, we set
\be  \label{equ:sigma_J_1_bis}
\sigma_J \= \prod\limits_{b \in \brk(J)}  \calP_{\LL \oplus \LL^\vee}(\delta^{x,b})^{-1} \circ s_b^{\sgn(J)} \circ \calP_{\LL \oplus \LL^\vee}(\delta^{x,b}) \qquad \in \SL((\LL \oplus \LL^\vee)_x) 
\ee  
\par 
\paragraph{\textbf{Claim:}} \textit{For a horizontal interval $J \subset \Sigma$ and an infinitesimal gluing datum $s$ the associated microtome map $\sigma_J$ defined by~\eqref{equ:sigma_J_1_bis} is convergent and defines an element $\sigma_J \in \SL(\LL \oplus \LL^{-1}_x)$.} In fact, the arguments of \cite[Section~7.2]{Fenyes} show that the hypothesis of Proposition~\ref{prop:conv_crit} are met.
\par
We define a local system $\EE$ via its monodromy along flow-and-hop paths $\gamma$ as in~\eqref{eq:flowhop} by 
\ba \label{eq:PLLvee_converse} \calP_{\EE}(\gamma)=\calP_{\LL \oplus \LL^{-1}}(\gamma_{J_n}) \circ \sigma_{J_n} \circ \calP_{\LL \oplus \LL^{-1}}(\gamma_{V_n}) \circ \cdots \circ  \calP_{\LL \oplus \LL^{-1}}(\gamma_{J_1}) \circ \sigma_{J_1} \circ \calP_{\LL \oplus \LL^{-1}}(\gamma_{V_1})\,. 
\ea
Again, we did not change the parallel transport along vertical leaves and hence $\EE$ is uniformly hyperbolic. The constructions are clearly inverse to each other.
\par
Next, we have to show that this map descends to a bijection between the unframed spaces. On the side of the $\SL_2(\CC$)-local system, forgetting the framing corresponds to the action of rescaling the elements of~$\bfb$ as these are required to generate the stable resp.\ unstable subspaces. On the side of the framed sliced local system this is precisely the action of~$\TT^{\frame}$ by~\eqref{eq:Tframeaction} . Note that we viewed the framed local system as a representation $\pi_1(\Sigma^\circ,y_0) \to \SL_2(\EE_{y_0})$ in our bijection. The quotient by~$\TT^{\frame}$ is still partially framed at~$y_0$ in the sense that we have a distinguished basis $(b_1,b_2)$ at~$y_0$ up to rescaling while preserving the determinant, i.e.\ by a diagonal matrix in $\SL(2,\CC)$. Such a diagonal matrix changes the gluing parameters as in~\eqref{eq:conjrescaling}, which shows that we get well-defined quotient maps.
\par To see that irreducible $\SL(2,\CC)$-local systems correspond to irreducible sliced local systems, assume that $\FF \subset \EE$ is a rank 1 sub-local system. Then as the parallel transport along the vertical flow preserves $\LL_s$ and $\LL_u$, the sub-local system $\FF$ must restrict to $\LL_s$ or $\LL_u$ on $\calW$. So $\EE$ being reducible is equivalent to the unipotent automorphisms in the infinitesimal gluing datum being all upper or all lower triangular. That is exactly equivalent to the condition that either $\beta_r^+=0$  for all rays $r$ or $\beta_{r}^-=0$  for all rays $r$. This proves the claim.
\par
Lastly, we prove that the correspondence is a biholomorphism.  By \cite[Lemma~2.1]{Avila} the stable and unstable direction vary holomorphically. Hence, the infinitesimal gluing datum~$s$ depends holomorphically on~$\EE$. We will prove that the microtome map depends holomorphically on the infinitesimal gluing datum. To do so, we will use the criterion for uniform convergence established in Proposition~\ref{prop:conv_crit}. Therefore we have to show that
 \[ \sum\limits_{b \in \brk(J)} \Vert \calP_{\EE}(\delta^{x,b})^{-1} \circ s_b^{\sgn(J)} \circ \calP_{\EE}(\delta^{x,b})-\Id \Vert 
 \]
 converges uniformly. This is achieved by checking that the estimate in \cite[Section~7.2]{Fenyes} works uniformly on compact sets of hyperbolic local systems. Again by \cite[Lemma~2.1]{Avila}, we can bound the distance in the sine metric between the stable and unstable direction away from zero on each compact set of uniformly hyperbolic local systems. To find uniform constants for hyperbolicity in a neighborhood of a fixed UHL~$\EE$, we use large step discretization: For ${0<A_0< 1}$ we can find a $T$ big enough, such that $\calP_{\EE}(\nu_{T,y})$ contracts the stable direction by~$A_0$ and $\calP_{\EE}(\nu_{-T,y})$ contracts the unstable direction by~$A_0$ for all starting points~$y$. The parallel transport $\calP_{\EE}(\nu_{T,y})$ as well as the stable and unstable direction vary continuously with $\EE$. Therefore, there exists an $A_0<A_1<1$, such that for all local systems $\EE'$ in a small neighborhood of $\EE$ the parallel transport $\calP_{\EE'}(\nu_{\pm T,y})$ contracts the stable respectively unstable direction by $A_1$. Hence, all these local systems $\EE'$ are uniformly hyperbolic with decay rate $A=A_1^{-{1}/{T}}$. The contributions of the parallel transport for the finite time $T$ can be absorbed in the constant $c$.  
 \par
 We conclude that the microtome map depends holomorphically on $\EE$. In particular, the monodromies in~\eqref{eq:PLLvee} depend holomorphically on $\EE$, and therefore so does the local system $\LL$. The inverse is holomorphic by the same argument using~\eqref{eq:PLLvee_converse}.  
\end{proof} 
\par
\medskip
\paragraph{\textbf{Extendability}} Our last goal in the abelian case is to identify the image of $\SL(2,\CC)$-local systems on~$\Sigma$ under the correspondence in Theorem~\ref{thm:NonAbSigma}. Clearly the condition is that the monodromy around the zeros must be trivial, so these extendable local system form a subspace of codimension $n = 3 \cdot \#\text{zeros}$ in $\chi(\Sigma^\circ, \SL(2,\CC))$.
\par
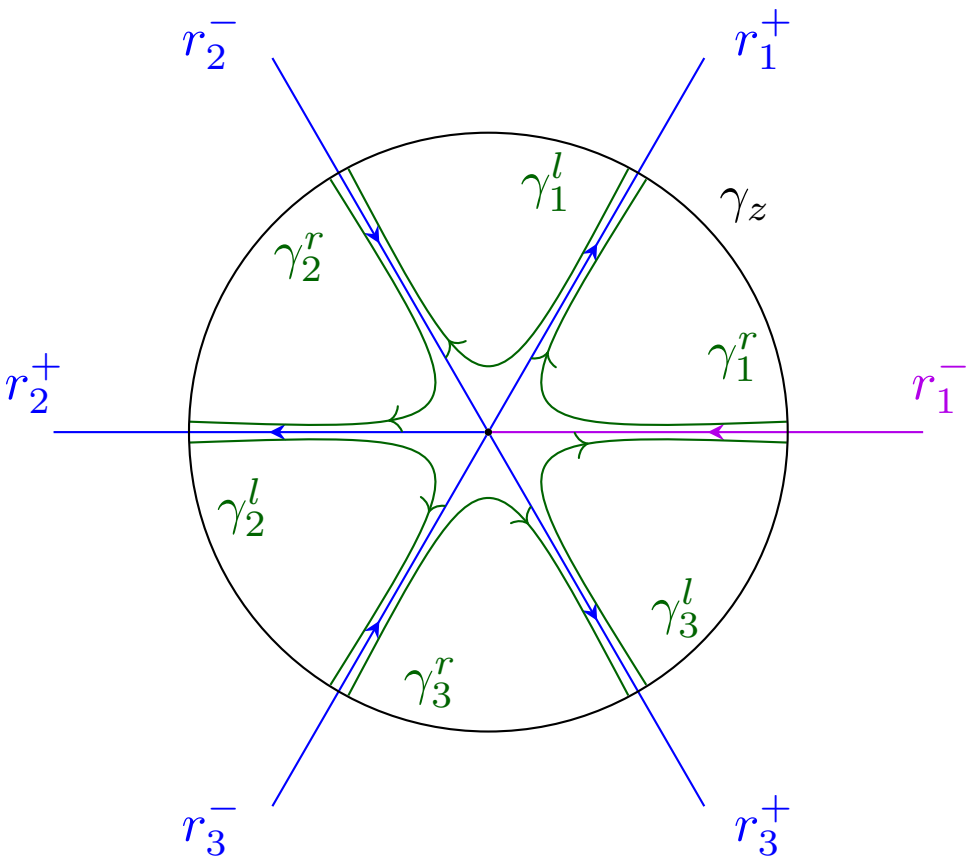
\begin{figure} 
  \begin{tikzpicture}
\tikzset{
  on each segment/.style={
    decorate,
    decoration={
      show path construction,
      moveto code={},
      lineto code={
        \path [#1]
        (\tikzinputsegmentfirst) -- (\tikzinputsegmentlast);
      },
      curveto code={
        \path [#1] (\tikzinputsegmentfirst)
        .. controls
        (\tikzinputsegmentsupporta) and (\tikzinputsegmentsupportb)
        ..
        (\tikzinputsegmentlast);
      },
      closepath code={
        \path [#1]
        (\tikzinputsegmentfirst) -- (\tikzinputsegmentlast);
      },
    },
  },
  mid arrow/.style={postaction={decorate,decoration={
        markings,
        mark=at position .5 with {\arrow[#1]{stealth}}
}}},
    ->-/.style={decoration={markings, mark=at position 0.6 with {\arrow{>}}}, postaction={decorate}},
}
  

\node (A) at (0, 0) {};
\node[draw, circle, fill=black, inner sep=0.0pt] (B) at (2, 0) {};
\node (C) at (4, 0) {};

\foreach \k in {0,...,5} {
  \node (D\k) at ({2+3*cos(60*\k)},{3*sin(60*\k)}) {};
  }

\foreach \k in {0,...,5} {
  \node[inner sep=0.0pt] (Pl\k) at ({2+2*cos(60*\k+2)},{2*sin(60*\k+2)}) {};
  }

\foreach \k in {0,...,5} {
  \node[inner sep=0.0pt] (Pr\k) at ({2+2*cos(60*\k-2)},{2*sin(60*\k-2)}) {};
  }

\draw[color=dpurple, postaction={on each segment={mid arrow=dpurple}}]  (D0) node[above] {$r_1^-$} -- (B) ;
\draw[color=blue, postaction={on each segment={mid arrow=blue}}] (B)-- (D1)  node[right] {$r_1^+$};
\draw[color=blue, postaction={on each segment={mid arrow=blue}}] (D2) node[left] {$r_2^-$}-- (B)  {};
\draw[color=blue, postaction={on each segment={mid arrow=blue}}] (B) -- (D3)  node[above] {$r_2^+$};
\draw[color=blue, postaction={on each segment={mid arrow=blue}}] (D4) node[left] {$r_3^-$} -- (B)  {};
\draw[color=blue, postaction={on each segment={mid arrow=blue}}] (B) -- (D5)  node[right] {$r_3^+$};

\foreach \k [evaluate=\k as \n using int(\k+1)] in {0,...,4} {
  \draw[dgreen, ->-] (Pl\k).. controls (2,0) ..  (Pr\n);
  }
  \draw[dgreen, ->-] (Pl5).. controls (2,0) ..  (Pr0);

  \draw (B) circle (1.98cm);


\foreach \k in {1,2,3} {
  \node[color=dgreen] at ({2+1.7*cos(60*2*(\k-1)+17)},{1.7*sin(60*2*(\k-1)+17)}) {$\gamma^r_\k$};
  }
\foreach \k in {1,2,3} {
  \node[color=dgreen] at ({2+1.7*cos(60*(2*(\k-1)+1)+17)},{1.7*sin(60*(2*(\k-1)+1)+17)}) {$\gamma^l_\k$};
  }

\node at (3.7,1.5) {$\gamma_z$};

\end{tikzpicture}
  \caption{Computing monodromy at a double zero of $\lambda$ in the adapted framing  \label{fig:better_framing}}
 
\end{figure}

Let $\gamma_z$ be a loop freely contractible to a zero~$z \in \Sigma$. Let $r_1^-, r_1^+, \ldots, r_{m+1}^-, r_{m+1}^+$ be the critical rays at $z$ in cyclic order and $w_i^\pm$ be the intersection points of $\gamma_z$ with these rays. We can replace $\gamma_z$ by a homotopic path by following the left and right lanes at $w_i$ as shown in Figure~\ref{fig:better_framing}. The parallel transport of~$\EE$ along $\gamma_z$ can now be computed via~\eqref{eq:PLLvee_converse} as
\ba
\calP_\EE(\gamma_z) \= \calP_{\LL \oplus \LL^\vee}({\gamma_{m+1}^l}) \circ s_{w_{m+1}^+}^{-1} &\circ  \calP_{\LL \oplus \LL^{\vee}}(\gamma_{m+1}^r) \circ s_{w_{m+1}^-} \circ \cdots \\
\cdots &\circ \calP_{\LL \oplus \LL^\vee}(\gamma_1^l) \circ s_{w_1^+}^{-1} \circ \calP_{\LL \oplus \LL^\vee}(\gamma_1^r) \circ s_{w_1^-}\,,
\ea
where $\gamma_i^r$ is the path from $w^-_{i,r}$ to $w^+_{i,r}$ along the lane to the right of~$r_i^-$ and where $\gamma_i^l$ is the path from $w^+_{i,l}$ to $w^-_{i+1,l}$ along the lane to the left of~$r_i^+$ as in Figure~\ref{fig:better_framing}.
\par
We can explicitly compute the extendability condition in coordinates for a framed sliced local system $(\LL,\bfb,\bfbeta)$. The computation simplifies by using an adapted framing defined as follows. Choose a frame $b_{u,w_1}$ as defined in Definition~\ref{def:framedLS} at the incoming trajectory $r_1^-$ (purple in Fig.~\ref{fig:better_framing}). This choice uniquely determines a frame $b_1,b_2=b_u$, such that $\langle b_1\rangle=\LL_{w_1^-}=F_{s,w_1^-}$ as explained after Definition~\ref{def:framedLS}. Therefore, $\calP_{\LL \oplus \LL^\vee}(\gamma_1^r)b_1$ is a generator of $F_{s,w^+_{1,r}}$ and hence induces a framing along the critical ray $r^+_1$. Now, we can iterate the procedure to obtain a framing on $r_2^-$, etc, until we have defined framings along all critical rays $r_1^-,\dots,r_{m+1}^+$. The advantage of such an adapted framing is that for $i<m+1$ the parallel transports $\calP_{\LL \oplus \LL^\vee}(\gamma_i^r), \calP_{\LL \oplus \LL^\vee}(\gamma_i^l)$ and  $\calP_{\LL \oplus \LL^{\vee}}(\gamma_{m+1}^r)$ are given by identity matrices. The remaining factors of~$\calP_\EE(\gamma_z)$ are the $s_{w_i^\pm}$, being alternately upper and lower triangular matrices given in~\eqref{eq:defglue}, and $\calP_{\LL \oplus \LL^\vee}({\gamma_{m+1}^l})$, which is given with respect to the basis along $r_{m+1}^+$ and $r_1^-$ by a diagonal matrix
\[ \calP_{\LL \oplus \LL^\vee}({\gamma_{m+1}^l})= \begin{pmatrix} a & 0 \\ 0 & a^{-1} \end{pmatrix}.
\] This is the monodromy of $\LL \oplus \LL^{\vee}$ with respect to the basis $b_1,b_2$. We conclude the following proposition.
\begin{proposition}
  Let $(\LL,s)$ be a sliced local system and $\bfb$ a choice of adapted framing at each zero $z \in Z(\lambda)$.  Let $\bfbeta$ be the corresponding gluing parameters and $a_z \in \CC^\times$ the monodromy of $\LL$ around $z$. Then the corresponding UHL $\EE$ extends to a local system on $\Sigma$ if and only if for all zeros $z \in Z(\lambda)$
  \[
    \begin{pmatrix}  a_z & 0 \\ 0 & a_z^{-1}    \end{pmatrix}
    \prod_{i=1}^{m+1} \begin{pmatrix} 1 & -\beta_{r_i^+} \\ 0  &1 \end{pmatrix}
    \begin{pmatrix} 1 & 0 \\ \beta_{r_i^-} &1 \end{pmatrix}
    = \begin{pmatrix} 1 & 0 \\0 &1 \end{pmatrix}\,.
  \]
\end{proposition}
\par

\subsection{Reprise: the microtome map and abelianization in the quadratic case}
\label{sec:microQuadCase}

We now analyze the situation of a half-translation surface $(X,q)$, where we assume $q$ to be primitive, i.e. there exists no abelian differential $\lambda$ with $q=\lambda^2$. By Proposition~\ref{prop:fracprop} we obtain a (local) directional flow on~$\Xfra$ after choosing an orientation at any given point. We call an $\SL(2,\CC)$-local system uniformly hyperbolic if it satisfies the condition of Proposition~\ref{prop:UEG}, which is independent of the orientation. Note that this implies the uniform hyperbolicity of the pullback local system $\pi^*\EE$ in the sense of Definition~\ref{def:hyperbolic}. However, the stable and unstable direction are interchanged by the deck transformations and hence there is no well-defined splitting of~$\EE$ on~$X$. Therefore, we need to make our definitions independent of orientation.
\par
\begin{remark}\label{rem:autom_irred}
Note that for a quadratic differential that is primitive and has minimal vertical flow, a uniformly hyperbolic local system is automatically irreducible. In this case, the vertical flow does not preserve any rank 1 sub-local system. 
\end{remark}
For each critical trajectory we choose an \emph{orientation such that we flow away from the singularity}. In particular, by Lemma~\ref{lem:extend_stable_direction} on each critical trajectory we have a filtered structure $F_{s,w} \subset \EE_w$ recording the stable direction with respect to this orientation. The infinitesimal gluing data~$(s_b)$ will now depend on the direction in which we pass over the critical trajectory.  
\par
\begin{definition}\label{def:germ_hori_path}
  A \emph{germ of a horizontal path~$[\gamma]_x$} at $x$ is an equivalence class of a horizontal pointed path $\gamma: (I,i) \to (X,x)$, where two such paths $\gamma_1,\gamma_2$ are equivalent, if there exist subintervals $I_1' \subset I_1$ with $i_1 \in I_1'$ and $I_2' \subset I_2$ with $i_2 \in I_2'$, such that $\gamma_1|_{I_1'},\gamma_2|_{I_2'}$ agree up to orientation-preserving reparametrization. 
\end{definition}
\begin{lemma}
  The set of germs of horizontal paths at $x \in X$ is given by the two elements $[\gamma]_x$ and $[\gamma \circ \iota]_x$, where $\gamma:  (I,i) \to (X,x)$ is any horizontal pointed path and $\iota$ interchanges the orientation of $I$.
  \par
  The parallel transport~$V_t$ along the flow line through $x$ maps germs at $x$ to germs at $V_{t}(x)$. We denote the resulting germ by $V_t[\gamma]_x$.
\end{lemma}
\par
\begin{proof}
  The first statement is obvious. For the second, given a horizontal path $\gamma: (I,i) \to (X,x)$ we can restrict to a subinterval $I'=[a,b]$ with $i \in I'$, such that $V_{t'}(a)$ and $V_{t'}(b)$ flow in parallel for $t' \leq t$. Then $V_{t} \circ \gamma|_{I'}$ defines a horizontal path at $V_{t}(x)$.   
\end{proof}
\par
\begin{definition} \label{def:infGD_quad}
  An \emph{infinitesimal gluing datum} $s$ associates to each germ~$[\gamma]_w$ of a horizontal path at $w \in W\setminus Z(q)$ on the spectral network a unipotent automorphism $s_{[\gamma]_w} \in \U(\EE|_{w})$ with respect to the filtration defined above, such that
  \begin{itemize}
    \item[i)] it is flow-invariant, i.e.
      \[ s_{[V_{t} \circ \gamma]_{V(t)w}} \=  \calP_{\EE}(\nu_{t,w})s_{[\gamma]_w}\calP_{\EE}(\nu_{t,w})^{-1}\,,
      \]
    \item[ii)] and it satisfies $s_{[\gamma]_w}=s_{[\gamma \circ \iota]_w}^{-1}$.
  \end{itemize}
\end{definition}
\par    
Once we choose an orientation of a horizontal path at~$w$, the above datum is equivalent to the infinitesimal gluing datum of Definition~\ref{def:infGD}. In particular, after a choice of framing~ $\bfb=(b_{s,r})_{r \in R}$ of~$\EE$ for each of the critical (outgoing by convention) rays,  the unipotent endomorphism can be parameterized by a complex parameter $\beta_r \in \CC$ associated to each critical ray as explained in Section~\ref{sec:IGD}. 
\par
Observe that the orientation conventions in this section ('away from the zeros of~$q$') imply that all unipotent matrices~$s_w$ are~\emph{upper triangular}. 
\par
We are now ready to define the microtome map in the quadratic case.
\par
\begin{theorem}\label{thm:microtome_map_quad}
  Let $J=[x,y] \subset X$ be a horizontal interval. For each $p_1,p_2 \in J$, let $\delta^{p_1,p_2}$ be the path along $J$ from $p_1$ to $p_2$. Let $\EE$ be a UHL on $X$. The infinite ordered product 
\be  
\sigma_J \= \prod\limits_{b \in \brk(J)} \calP_{\EE}(\delta^{x,b})^{-1} \circ s_{[\gamma_J]_b} \circ \calP_{\EE}(\delta^{x,b})    
\ee
converges with respect to the operator norm to an element $\sigma_J \in \SL(\EE_x)$.  We refer to $\sigma_J$ as the \emph{microtome map}. \\
Furthermore, for each $L$ consider the set of break points $\{b_1,\dots,b_{N(L)}\}$ intersecting with the truncated spectral network $W_{\leq L}$ of length $\leq L$, ordered as they are passed through by $\gamma_J$. Set $b_0=x$. Then $\sigma_J$ is the limit of the finite products
\be \label{equ:sigma_J_2_quad}
\sigma_J \= \lim\limits_{L \to \infty}\calP_{\EE}(\delta^{b_{N(L)},x
}) \circ \prod_{i=1}^{N(L)}  s_{[\gamma_J]_{b_i}}\circ \calP_{\EE}(\delta^{b_{i-1},b_{i}}) \,.
  \ee
\end{theorem}
\par
\begin{proof} Identical to the proof of  Theorem~\ref{thm:microtome_map}, since for the norm $\Vert s_{[\gamma_J]}-\Id \Vert$ the sign for orientation is irrelevant. Hence, the criterion for absolute convergence is met by the same argument.
\end{proof}
\par
We now proceed exactly as in Definitions~\ref{def:framedSLS} and~\ref{def:SLS}, replacing everywhere $\LL \oplus \LL^\vee$ by a pushforward local system via the canonical double cover
\[\pi: \Sigma^\circ=\Sigma\setminus Z(\lambda) \to X^\circ=X\setminus Z(q)\,.
\]
We call both $(\EE,\bfb)$ and $(\pi_* \LL,\bfb)$ \emph{framed (pushforward) local systems}, using the exact analogue of Definition~\ref{def:framedLS}, tacitly assuming that~$\LL$ has rank one whenever speaking of pushforwards. To define the space of sliced local systems we reformulate the condition of uniform hyperbolicity and framing of $\pi_*\LL$ on $\Sigma$.
\par
\begin{definition}\label{def:Prym_fram_EUM}  Let $\LL$ be a $\CC^\times$-local system on $\Sigma^\circ$.
  \begin{enumerate}
\item[i)] The local system $\LL$ is of \emph{uniform exponential decay (UED)} if there exist constants $c>0$ and $\dec>1$, such that
    \ba \label{eq:UED}
    \vert \calP_{\LL}(\nu_{t,y})\vert  \leq c \dec^{- t }\,, 
    \ea
    for all $t > 0$ and $y \in \Sigma^\circ$.  
\item[ii)] A \emph{framing} $\bfb$ of the local system $\LL$ is a flow-invariant non-zero section $b$ of $\LL|_{\frakr}$ for each ray $\frakr \in W^+$.  
    We call the tuple $(\LL,\bfb)$ a \emph{framed $\CC^\times$-local system}. 
  \end{enumerate}
\end{definition}
\par
We give a monodromy criterion for UED in Proposition~\ref{prop:UEDcrit} below. 
\par
The following lemma clarifies the relation to uniform hyperbolicity and framing of $\pi_* \LL$. Recall the notion of ramified Prym local system from Definition~\ref{def:Prym}, which guarantees that $\pi_*\LL$ is an $\SL(2,\CC)$-local system on~$X^\circ$.   
\begin{lemma}\label{lem:prym_fram_EUM} Let $\LL$ be a ramified Prym local system on $\Sigma^\circ$.
  \begin{enumerate}
    \item[i)] One of the local systems $\LL$ or $\sigma^*\LL$ is of UED if and only if $\pi_*\LL$ is a UHL.
  \item[ii)] A framing $\bfb$ of a ramified Prym local system $\LL$ of UED induces a framing of $\pi_*\LL$ as in Definition~\ref{def:framedLS}.
  \end{enumerate}
\end{lemma}
\begin{proof}
  i) is a direct reformulation of the condition of uniform exponential decay from Proposition~\ref{prop:UEG} for the pushforward $\pi_*\LL$. Whether $\LL$ or $\sigma^*\LL$ is of UED corresponds to the choice of isomorphism $\pi_*\LL|_U=\LL|_{U_1}\oplus \LL|_{U_2}$ in Lemma~\ref{lem:char_push}. For ii) note that a flow-invariant non-zero section of $\LL|_{W^^+}$ corresponds to a framing of the uniformly hyperbolic local system $\pi_*\LL$ by our convention of orienting the flow on the critical trajectories away from the zero.
\end{proof}

As before, there is a torus $\TT^{\frame}\cong (\CC^\times)^{R}$ acting on the framings $\bfb$ of the local system $\LL$, where $R$ is the set of (unoriented) rays of the spectral network $\calW \subset X$. With respect to the induced framing of $\pi_*\LL$ an infinitesimal gluing datum is given in terms of gluing parameters $\bfbeta \in \CC^{R}$. By the convention of outgoing rays the torus $\TT^{\frame}$ acts on the gluing parameters $\bfbeta$ with weights $(2,\dots,2)$, i.e. rescales by $t_r^{2}$.
\par
\begin{definition}  \label{def:quadSLS}
  The space of \emph{framed sliced local systems (on a half-translation surface $X$)} is the Cartesian product
\bes \wt{\calM}_X \= \{ \text{framed ramified Prym local systems on $\Sigma^\circ$ of UED} \} \times \CC^R \,.
\ees
A typical point in $\wt{\calM}_X$ is denoted by $([\LL,\bfb],\bfbeta)$ with~$\LL$ a rank one local system on the cover~$\Sigma^\circ$.
\par
The space of \emph{sliced local systems (on a half-translation surface $X$)} is the quotient
\[ \calM_X \= \wt{\calM}_X / \TT^{\frame} \]
of the framed space $\wt{\calM}_X$ by the action of the torus $\TT^{\frame}$. 
\end{definition}
\par
 We will see in the proof of Theorem~\ref{thm:NonAbX} that there is no analogue of the one-parameter torus~\eqref{eq:conjrescaling} here, since the automorphism group of a pushforward local system is the center $\{\pm 1\} \subset  \SL(2,\CC)$, in contrast to $\LL \oplus \LL^\vee$.
\par
\begin{lemma}\label{lem:dim_count_quad}
  Let $(X,q)$ be a quadratic differential with $n$ zeros and no vertical saddle connections. Then the space of sliced local systems is smooth of dimension $6g-6+3n$. The space of $\SL(2,\CC)$-local systems on $X^\circ$ has the same dimension.
\end{lemma}
\par
\begin{proof} The canonical cover $\pi: \Sigma \to X$ is ramified at the zeros of $q$ of odd order. Hence, the number of punctures of $\Sigma^\circ$ is $2n_{\even}+n_{\odd}$, where $n_{\even}$ ($n_{\odd}$) is the number of zeros of~$q$ of even (of odd) order. The space of $\CC^\times$-local systems on $\Sigma^\circ$ thus has dimension $2g(\Sigma)-1+2n_{\even}+n_{\odd}=4g-3+2n$ using Riemann--Hurwitz. Taking into account the Prym condition the dimension drops to $2g-2+n$. The number of gluing parameters is the number of critical rays of $q$, that is $\sum_i(m_i+2)=4g-4+2n$. Hence, the space of sliced local systems is of dimension $6g-6+3n$.
\end{proof}
\par
The following theorem is proven as in the abelian case, with a few twists taking the pushforward local systems and the local orientations into account.
\par
\begin{theorem}[Abelianization for half-translation surfaces] \label{thm:NonAbX}
Fix a half-translation surface $(X,q)$, such that there are no vertical saddle connections. There is a one-to-one correspondence between 
  \begin{itemize}
  \item[a)] uniformly hyperbolic $\SL(2,\CC)$-local systems, and 
  \item[b)] sliced local systems $([\LL],s) \in \calM_X$. 
\end{itemize}
This map is a biholomorphism with respect to the natural analytic structures on the space of irreducible $\SL(2,\CC)$-local systems and on $\CC^R$ for the gluing datum.
\end{theorem}
\par

\paragraph{\textbf{Construction of  abelianization in the quadratic case}}
Start with a uniformly hyperbolic local system $\EE$ on $X$. As before we can represent each path up to homotopy as a flow-and-hop path as in~\eqref{eq:flowhop}. Then we define a new monodromy along~$\gamma$ by
\be \label{eq:PEprime_quad}
\calP_{\EE'}(\gamma) \= \calP_\EE(\gamma_{J_n}) \circ \sigma_{J_n}^{-1}  \circ \calP_\EE(\gamma_{V_n}) \circ \cdots \circ  \calP_\EE(\gamma_{J_1}) \circ \sigma_{J_1}^{-1}  \circ \calP_\EE(\gamma_{V_1})\,,
\ee
keeping in mind that the~$\sigma_{J}$'s take the orientation of the germ into account.
\par
\begin{lemma}\label{lemm:isabelian_quad}
The map~$\calP_{\EE'}$ defines a parallel transport of a pushforward local system $\EE'=\pi_*\LL$. 
\end{lemma}
\par
\begin{proof}
  That the parallel transport is well-defined and a homomorphism for concatenation of paths follows as in Lemma~\ref{lemm:isabelian}.
\par
We are left with showing that the local system defined in this way is a pushforward. We represent $(X,q)$ and the spectral cover with a polygon as in Lemma~\ref{le:quadIET} and verify the hypothesis of the criterion in Lemma~\ref{lem:char_push}.
\par
We let $\FF_1$ resp.\ $\FF_2$ be the subbundles of the restriction of $\EE'$ to the interior of the polygon such that the flow in the positive vertical direction resp.\ the negative vertical direction is contracting.
By the argument of Lemma~\ref{lemm:isabelian}, the parallel transport $\calP_{\EE'}$ of a path inside~$U$ preserves these subbundles. We are left with showing that parallel transports along paths crossing the saddle connections $\beta_j$ at the boundary of the polygon satisfy the criterion in Lemma~\ref{lem:char_push}. We may homotope such a path to a flow-and-hop path $\gamma$ so that only vertical segments cross the saddle connections~$\beta_j$ on the boundary of~$U$.
\par
If $\beta_j$ is a branch cut, i.e., $j \in B$, then the two adjacent neighborhoods in~$U$ are identified by~$(-1)$ composed with a translation. Consequently, the vertical flow changes its orientation along $\beta_j$ and therefore $\calP_{\EE'}(\gamma)$ swaps the two $\FF_i$'s. On the other hand, if $\beta_j$ is not a branch cut, then some side of~$U$ is identified with another side of~$U$ by a pure translation. In this case $\calP_{\EE'}(\gamma)$ preserves the $\FF_i$'s, as required for the pushforward criterion. 
\end{proof}
\par
\begin{proof}[Proof of Theorem~\ref{thm:NonAbX}]
  As before, we first show a bijective correspondence between the framed versions of the two spaces in the theorem. Starting from a framed UHL $(\EE,\bfb$), formula~\eqref{eq:PEprime_quad} defines another local system, which by Lemma~\ref{lemm:isabelian_quad} is the pushforward $\pi_*\LL$ of a $\CC^\times$-local system $\LL$ on $\Sigma$ and the UED condition picks precisely one among~$\LL$ and $\sigma^*\LL$. As the microtome maps~$\sigma_J$ are area-preserving, $\det(\pi_*\LL)\cong \CC_X$ and hence $\LL$ satisfies the Prym condition by Lemma~\ref{lemm:Prym}. Furthermore, the framing $\bfb$ induces a framing of $\pi_*\LL$, which in turn induces a framing on $\LL$ by Lemma~\ref{lem:prym_fram_EUM}.ii). As we did not change the parallel transport along vertical leaves, $\pi_*\LL$ is uniformly hyperbolic and hence $\LL$ has uniform exponential decay by Lemma~\ref{lem:prym_fram_EUM}.i).
  Moreover, as explained after Definition~\ref{def:infGD_quad} the choice of framing defines the gluing parameters $\bfbeta=(\beta_r)$.
\par
The converse implication from~(b) to~(a) of Theorem~\ref{thm:NonAbX} is given by reversing the construction. As in the abelian case, starting with a framed sliced local system $([\LL,\bfb],\bfbeta)$ we can define an infinitesimal gluing datum $s$ that associates to each germ of a horizontal path $[\gamma]_w$ a unipotent automorphism $s_{[\gamma]_w} \in \U(\pi_*\LL_w )$. The associated microtome map is
\be  
\sigma_J \= \prod\limits_{b \in \brk(J)} \calP_{\pi_*\LL}(\delta^{x,b})^{-1} \circ s_{[\gamma_J]_b} \circ \calP_{\pi_*\LL}(\delta^{x,b}) \in \SL((\pi_*\LL)_x)   
\ee
and converges by the same argument. We define a local system $\EE$ via its monodromy along flow-and-hop paths $\gamma$ as in~\eqref{eq:flowhop} by 
\ba \label{eq:PLLvee_converseX}
\calP_{\EE}(\gamma)=\calP_{\pi_*\LL}(\gamma_{J_n}) \circ \sigma_{J_n}  \circ \calP_{\pi_*\LL}(\gamma_{V_n}) \circ \cdots \circ  \calP_{\pi_*\LL}(\gamma_{J_1}) \circ \sigma_{J_1} \circ \calP_{\pi_*\LL}(\gamma_{V_1})\,. 
\ea
Again, we did not change the parallel transport along vertical leaves and hence $\EE$ is uniformly hyperbolic. Furthermore, the framing $\bfb$ induces a framing of $\EE$ as before. The constructions are clearly inverse to each other.
\par
The correspondence is equivariant for the action of $\TT^\frame$ on uniformly hyperbolic local systems on one side and on framed sliced local systems on the other. Therefore, the bijection descends to a bijection of the unframed moduli spaces. Note that in contrast to the case of an abelian differential the abelianized local system $\pi_*\LL$ is irreducible. Hence, this time there are no extra automorphisms to be considered. In particular, all UHLs are automatically irreducible. 
\par
The correspondence is a biholomorphism by the same arguments as in the proof of Theorem~\ref{thm:NonAbSigma}. 
\end{proof} 
\par
\medskip
\paragraph{\textbf{Extendability in the quadratic case}}
Lastly, we would like to understand the $\SL(2,\CC)$-local systems on~$X$ under the correspondence in Theorem~\ref{thm:NonAbX}. Again the condition is that the monodromy around the zeros is trivial imposing a condition of codimension 3 for each zero.
\par
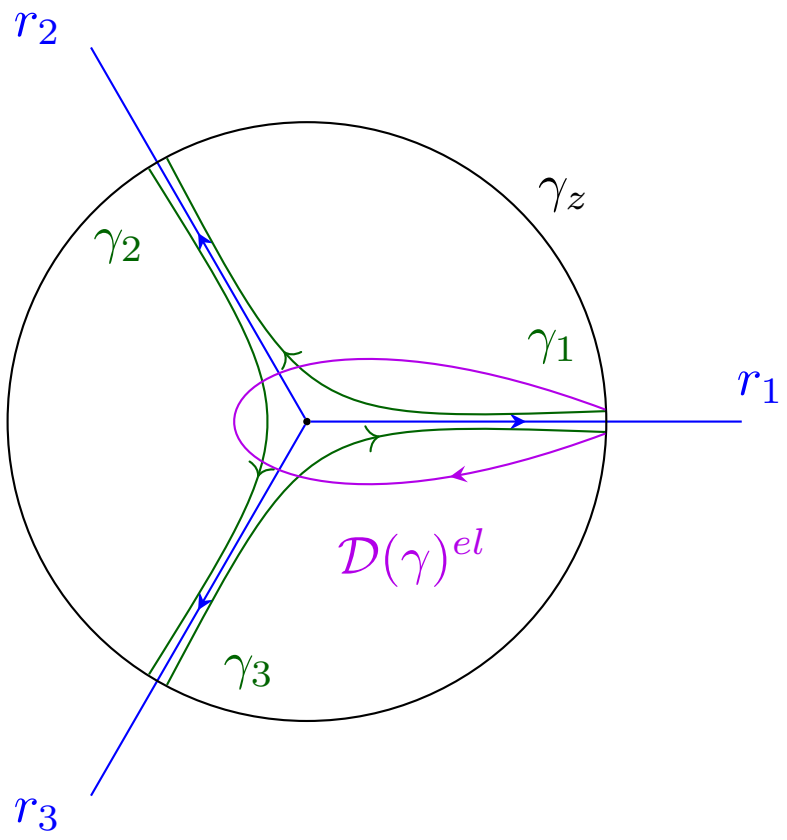
\begin{figure} 
  \begin{tikzpicture}
\tikzset{
  on each segment/.style={
    decorate,
    decoration={
      show path construction,
      moveto code={},
      lineto code={
        \path [#1]
        (\tikzinputsegmentfirst) -- (\tikzinputsegmentlast);
      },
      curveto code={
        \path [#1] (\tikzinputsegmentfirst)
        .. controls
        (\tikzinputsegmentsupporta) and (\tikzinputsegmentsupportb)
        ..
        (\tikzinputsegmentlast);
      },
      closepath code={
        \path [#1]
        (\tikzinputsegmentfirst) -- (\tikzinputsegmentlast);
      },
    },
  },
  mid arrow/.style={postaction={decorate,decoration={
        markings,
        mark=at position .5 with {\arrow[#1]{stealth}}
}}},
    ->-/.style={decoration={markings, mark=at position 0.6 with {\arrow{>}}}, postaction={decorate}},
  quarter arrow/.style={postaction={decorate,decoration={
        markings,
        mark=at position .2 with {\arrow[#1]{stealth}}
}}},
}


\node (A) at (0, 0) {};
\node[draw, circle, fill=black, inner sep=0.0pt] (B) at (2, 0) {};
\node (C) at (4, 0) {};

\foreach \k in {0,...,2} {
  \node (D\k) at ({2+3*cos(120*\k)},{3*sin(120*\k)}) {};
  }

\foreach \k in {0,...,2} {
  \node[inner sep=0.0pt] (Pl\k) at ({2+2*cos(120*\k+2)},{2*sin(120*\k+2)}) {};
  }

\foreach \k in {0,...,2} {
  \node[inner sep=0.0pt] (Pr\k) at ({2+2*cos(120*\k-2)},{2*sin(120*\k-2)}) {};
  }

\draw[color=blue, postaction={on each segment={mid arrow=blue}}] (B)-- (D0)  node[above] {$r_1$};
\draw[color=blue, postaction={on each segment={mid arrow=blue}}] (B) -- (D1)  node[left] {$r_2$};
\draw[color=blue, postaction={on each segment={mid arrow=blue}}] (B) -- (D2)  node[left] {$r_3$};

\foreach \k [evaluate=\k as \n using int(\k+1)] in {0,1} {
  \draw[dgreen, ->-] (Pl\k).. controls (2,0) ..  (Pr\n);
  }
  \draw[dgreen, ->-] (Pl2).. controls (2,0) ..  (Pr0);

  \draw (B) circle (1.98cm);


\foreach \k [evaluate=\k as \n using int(\k+1)] in {0,1,2} {
  \node[color=dgreen] at ({2+1.7*cos(120*\k+17)},{1.7*sin(120*\k+17)}) {$\gamma_{\n}$};
  }

\node at (3.7,1.5) {$\gamma_z$};

\draw[dpurple,postaction={on each segment={quarter arrow=dpurple}}] (Pr0).. controls (0.7,-1.3) and (0.7,1.3) ..  (Pl0);
\node[color=dpurple] at (2.7,-0.9) {$\calD(\gamma)^{el}$};

\end{tikzpicture}
  \caption{Computing monodromy at a simple zero of $q$ in the adapted framing}
  \label{fig:better_framingX}
\end{figure}

We compute the monodromy along a loop $\gamma_z$ freely contractible to a zero~${z \in X}$ using formula~\eqref{eq:PLLvee_converseX}. Let $r_1, \ldots, r_{m+2}$ be the outgoing rays in cyclic order and $w_i$ be the intersection points of $\gamma_z$ with these rays. We can replace $\gamma_z$ by a homotopic path by following the left and right lanes at $w_i$ as shown in Figure~\ref{fig:better_framingX}. The parallel transport of~$\EE$ along the loop~$\gamma_z$ can then be computed via~\eqref{eq:PLLvee_converseX} as
\ba \label{eq:extend}
\calP_\EE(\gamma_z) \= \calP_{\pi_* \LL }({\gamma_{m+2}}) \circ s_{[\gamma_z]_{w_{m+2}}} \circ \cdots \circ \calP_{\pi_*\LL }(\gamma_1) \circ s_{[\gamma_z]_{w_1}}\,,
\ea
where $\gamma_i$ is the path from $w_{i}$ to $w_{i+1}$ along the right lane with respect to the local orientation induced by the germ $[\gamma_z]_{w_i}$. 
\par
To explicitly compute extendable local systems we introduce an adapted framing defined as follows. Choose a frame $b_1=b_{s,w_1} \in \pi_*\LL_{w_1}$ as defined in Definition~\ref{def:framedLS} at the trajectory $r_1$. If $z$ is a branch point, we assume in addition that $\langle b_1, \calP_\LL(\gamma_z)b_1\rangle=1$, which fixes $b_1$ up to sign.  This choice uniquely determines a frame $b_1=b_{s,w_1},b_2$, such that $\langle b_2\rangle=F_{u,w_1}$ as explained after Definition~\ref{def:framedLS}. We chose to orient all trajectories away from the zero. Hence, $\calP_{\pi_*\LL}(\gamma_1)b_2$ is a generator of $F_{s,w_{2}}$ and defines a framing along $r_2$. Now, we can iterate the procedure until we defined framings along all critical rays $r_1,\dots,r_{m+2}$. The advantage of such adapted framing is that for $i<m+2$ the parallel transports along $\gamma_i$ are given by
\[ \calP_{\pi_* \LL }(\gamma_{i})= \begin{pmatrix} 0 & 1 \\ -1 & 0 \end{pmatrix}. 
\]
The parallel transport along $\gamma_{m+2}$ is the change of basis from $b_1^{m+2},b_2^{m+2}$ to $b_1^1,b_2^1$. If $m=\ord_z(q)$ is odd, in other words $z$ is a ramification point, then the parallel transport of $\pi_* \LL$ along $\gamma_z$ was computed in~\eqref{eq:monod_at_branch_pt}. We chose the frame $b_1,b_2=\calP_\LL(\gamma_z)b_1$ to match the choice of frame used there. Therefore, the parallel transport along $\gamma_{m+2}$ is determined by the equation $\calP_{\pi_* \LL }(\gamma_{z})=\prod_{i}\calP_{\pi_* \LL }(\gamma_{i})$ as
\bes 
\calP_{\pi_* \LL }(\gamma_{m+2})=
\begin{pmatrix} 0 & (-1)^{\frac{m-1}{2}} \\ (- 1)^{\frac{m-1}{2}+1} & 0 \end{pmatrix} \,.
\ees
We conclude the following proposition.
\par
\begin{proposition}\label{prop:extend_in_coord}
  Let $(\LL,s)$ be a sliced local system on $X$ and $\bfb$ a choice of adapted framing at each zero $z \in Z(q)$.  Let $\bfbeta$ be the corresponding gluing parameters and $P_{z,m+2}$ the matrices representing $\calP_{\pi_* \LL }(\gamma_{z,m+2})$ with respect to the basis $b_{z,1}^{m+2},b_{z,2}^{m+2}$ and $b_{z,1}^1,b_{z,2}^1$. Then the corresponding UHL $\EE$ extends to a local system on $X$ if and only if for all zeros $z \in Z(q)$
  \[
     P_{z,m+2} \begin{pmatrix} 1 & \beta_{r_{m+2}} \\ 0  &1 \end{pmatrix}  \prod_{i=1}^{m+1} \begin{pmatrix} 0 & 1 \\ -1 & 0 \end{pmatrix}  \begin{pmatrix} 1 & \beta_{r_i} \\ 0  &1 \end{pmatrix}
    \= \begin{pmatrix} 1 & 0 \\0 &1 \end{pmatrix}\,.
  \]
\end{proposition}
\par
\medskip
\paragraph{\textbf{The case of simple zeros}}
Due to the relation to path lifting rules and spectral networks we are especially interested in the case of half-translation surfaces $(X,q)$ with simple zeros. An easy computation proves the following corollary.
\par
\begin{corollary}\label{coro:exten_simple_zeros}
  Let $(X,q)$ be a half-translation surface with simple zeros only and no vertical saddle connections. Then the UHL $\EE$ associated to the sliced local system $(\LL,s)$ extends to $X$ if and only if with respect to an adapted framing at each zero $z \in Z(q)$ the gluing parameters satisfy
\[ \beta_r \=1 \text{ for all rays } r \,.
\]
\end{corollary}
\par
\begin{theorem}[Abelianization in the simple zero case]\label{thm:abelX_simple_zeros}
  Let $(X,q)$ be a half-translation surface of signature $\mu=(1^{4g-4})$ such that there are no vertical saddle connections. Then there exists a biholomorphic correspondence between
  \begin{itemize}
  \item[i)] uniformly hyperbolic $\SL(2,\CC)$-local systems $\EE$ on $X$, and
  \item[ii)] ramified Prym local systems $\LL$ on $\Sigma^\circ$ of uniform exponential decay. 
  \end{itemize}
  We call the map $\Micro$ with $\Micro(\EE)=\LL$ the microtome abelianization.
\end{theorem}


\section{Non-abelianization via path lifting}
\label{sec:non-abel}

This section defines a second instance of non-abelianization in the spirit of what Gaiotto--Moore--Neitzke did in the meromorphic case, i.e.\ via path lifting in Theorem~\ref{thm:Nonabviadetours}. Throughout this section we suppose that $(X,q)$ has simple zeros to match the setup for spectral networks and path lifting rules. We start with a brief review of path lifting rules. The main point here is to show the convergence of the parallel transport using  path lifting rules. We achieve this technical step in Proposition~\ref{prop:convcrit} by analyzing how detours approximate the asymptotic cycle in the preferred direction. The main result, Theorem~\ref{thm:Nonabviadetours}, states that this non-abelianization agrees with the one previously defined via Theorem~\ref{thm:abelX_simple_zeros}.
\par

\subsection{The homotopy-invariant path lifting rule}
\label{sec:path_lift}

We recall the definition of the path lifting rule associated to the spectral network~$W$. Here we use a slight variant of the original path lifting rule defined in \cite{GMN_spectral} and also used in the previous work of the authors~\cite{HornMoeller_GMN}. The alternative rule presented here can be found in the survey~\cite{KKRTT_survey}. We provide a comparison result in Appendix~\ref{sec:app}.
\par

Let $Y$ be a topological space. Consider the path groupoid~$\calP(Y)$, whose objects are points~$y \in Y$ and whose morphisms~$\Mor(y_1,y_2)$ are continuous paths starting at $y_1$ and ending at $y_2$. We obtain the fundamental groupoid~$\pi_{\leq 1}Y$ by quotienting the morphisms by homotopy of paths relative to their endpoints. The first homology groupoid $h_{\leq 1}(Y)$ has as objects the points of $Y$ and the morphisms $\Mor_{h_{\leq1}}(y_1,y_2)$ are 1-chains with boundary $y_2-y_1$ modulo 1-boundaries. We associate a $\CC$-module by
\be
H_{\leq 1}(Y) \=  \bigoplus\limits_{\alpha \in \Mor_{{h_{\leq 1}}(Y)}} \CC [\alpha]\,.
\ee
There are forgetful source and target maps $s: H_{\leq 1}(Y) \to Y$ and $t: H_{\leq 1}(Y) \to Y$. The concatenation of paths extends to a rng structure on $H_{\leq 1}(Y)$ defined by 
\ba \label{eq:pathmult}
    [\alpha_1] \cdot [\alpha_2] \=
    \left\{ \begin{matrix}
    [\alpha_2 \circ \alpha_1] & & \text{if $t(\alpha_1)=s(\alpha_2)$,} \\
      0 & & \text{otherwise.}
    \end{matrix} \right. 
\ea
\par
Now we specialize to a quadratic differential~$(X,q)$ with simple zeros and denote by $\pi: (\Sigma,\lambda) \to (X,q)$ the canonical cover. 
As usual $\Sigma^\circ=\Sigma\setminus Z(\lambda)$ and let $\Delta$ be a sector contained in a half-plane. In analogy with \cite[Section~3.3]{HornMoeller_GMN}, we define a pro-finite completion $\wh{H}_\Delta(\Sigma^\circ)$ of $H_{\leq 1}(\Sigma^\circ)$, such that the elements appearing in an infinite sum $\sum a(\alpha) [\alpha] \in \wh{H}_\Delta(\Sigma^\circ)$ have central charge supported in a finite translate of $\Delta$. The multiplication~\eqref{eq:pathmult} extends to a rng structure on $\wh{H}_\Delta(\Sigma^\circ)$ by \cite[Proposition~3.2]{HornMoeller_GMN}. We define the \emph{twisted homotopy path algebra}~$\wh{H}_\Delta^{\tw}$ as the quotient
\[ \wh{H}_\Delta^{\tw} \= \wh{H}_\Delta(\Sigma^\circ)/ \calI^{\tw}, \quad \text{where } \quad \calI^{\tw} \= \langle [\epsilon_z] +[\mathbf{1}_{x_0}]  \mid z \in Z(\lambda) \rangle\,.
\]

Here $\epsilon_z$ is a path turning once around a zero $z \in Z(\lambda)$ and $\mathbf{1}_{x_0}$ is the trivial path at some base point~$x_0$.
\par
We will now define elementary detours with respect to the path lifting rule of \cite{KKRTT_survey}. Here we consider the spectral network~$W_\theta$ given by the union of critical trajectories in direction $\theta$ \footnote{Hence, $W=W_{\pi/2}$ in the notation of the previous sections.}.
\par Let $\gamma$ be a path on $X$ disjoint from the zeros of~$q$ that intersects the spectral network~$W_\theta$ transversally. Let $\gamma_{1},\gamma_2$ be the two lifts of the path~$\gamma$ to~$\Sigma$. Let $W_\theta^-(\gamma)=W^-_\theta \cap  (\gamma_{1} \cup \gamma_2)$ be the (countable, dense) subset of points where $W_\theta^-$ intersects the lifts of $\gamma$. Let $y \in W_\theta^-(\gamma)$ and assume that the tangent vector of the lift of~$\gamma$ at~$y$ has positive (negative) real part with respect to flat coordinates. An \emph{elementary detour} of $\gamma$ starts near a point~$y \in W_\theta^-(\gamma)$, travels with infinitesimally negative (positive) real part along $W_\theta^-$ to a zero of $\lambda$, turns by the angle of $2\pi$ clockwise (counterclockwise) around the zero and returns (still with infinitesimally negative/positive real part) along $W_\theta^+$  to $\sigma(y)$, see Figure~\ref{fig:comp_path_lift_rule}. A general detour path associated to $\gamma$ is labeled by a tuple $\bfy=(y_1,\dots,y_N)$ of $y_i \in  W_\theta^-(\gamma)$, ordered as they are passed by $\gamma$ and alternating between $\gamma_1$ and $\gamma_2$. The associated \emph{detour} $D_{\bfy}$ follows the lift of $\gamma$ until $y_1$, then takes the elementary detour at $y_1$, follows a lift of $\gamma$ from $\sigma(y_1)$ to $y_2$, takes the elementary detour at $y_2$, and so on, until it ends by traveling along the lift of $\gamma$ from $y_N$ to a lift of the end point of $\gamma$.
\par
The following is the convergence theorem from \cite{HornMoeller_GMN}, using the above detour conventions.
\par
\begin{theorem} \label{theo:path_lift} Let $(X,q)$ be a quadratic differential with simple zeros only and no vertical saddle connections. Let $\gamma$ be a path in $X^{\circ}=X\setminus \calZ(q)$. Then the path lifting 
   \be \label{eq:path_lift} 
   \bfF_\theta(\gamma) \= \sum_{N \in \NN_0}\,\, \sum_{\bfy = (y_1,\ldots,y_N)} [D_{\bfy}]
   \ee
is well-defined as an element of $\wh H_\Delta^{\tw}$.    The path lifting function $\bfF_\theta$ is invariant under homotopy of paths on $X$ and descends to a rng homomorphism
\be \label{eq:FasRNGhomo}
\bfF_\theta: \Pi_{\leq 1}(X) \to \wh{H}_\Delta^{\tw}\,.
\ee  
\end{theorem}
\par
\begin{proof}
  The convergence follows from the same arguments as in \cite[Proposition~4.1]{HornMoeller_GMN}. It is only relevant here that the detours wind longer and longer along the spectral network. Whether they do this with small positive or negative real part is irrelevant for convergence. The homotopy invariance follows from \cite[Theorem~13.29]{KKRTT_survey} together with the approximation arguments of \cite[Theorem~4.4]{HornMoeller_GMN}. The compatibility with concatenation is obvious from the definition. 
\end{proof}
\par
Given a $\CC^\times$-local system on $\Sigma$, we can define a parallel transport along a path on $X$ by lifting the path to $\Sigma$ using $\bfF_\theta$ and adding up the monodromies of $\LL$ along the paths in $\bfF_\theta$. The homotopy invariance of Theorem~\ref{theo:path_lift} will ensure that the  parallel transport defined in this way corresponds to an $\SL(2,\CC)$-local system by Theorem~\ref{theo:loc_sys_vs_trans}.
\par
\begin{definition}\label{def:GMN_nonabel}
  Let $\LL$ be a ramified Prym local system on $\Sigma$. We define the \emph{GMN-non-abelianization $\NAb(\LL,\theta)$ along the spectral network in direction $\theta$} as the $\SL(2,\CC)$-local system $\NAb(\LL,\theta):=\EE$ with parallel transport operator along a path $\gamma$ from $x$ to $y$ given by
  \be \label{eq:par_trans_path_lift}
   \calP_\EE(\gamma)= \sum_{N \in \NN_0} \sum_{\bfy=(y_1,\dots,y_N)} \pi_*\calP_{\LL}(\calD_\bfy)  \in \Hom(\pi_*\LL_x,\pi_*\LL_y)\,,
   \ee 
   where the sum runs over all detours $D_{\bfy}$ appearing in the path lift $\bfF_\theta(\gamma)$ in equation~\eqref{eq:path_lift}. Furthermore, for each $L>0$ we define the \emph{parallel transport operator truncated at $L$} as the finite sum
   \[ \calP_\EE^{<L}(\gamma)= \sum_{N \in \NN} \sum_{\substack{\bfy=(y_1,\dots,y_N), \\ \vert Z(\calD_\bfy)\vert <L }} \pi_*\calP_{\LL}(\calD_\bfy)  \in \Hom(\pi_*\LL_x,\pi_*\LL_y)\,.
   \] 
\end{definition}

The terminology emphasizes the distinction from the non-abelianization considered in Section~\ref{sec:micro}. Indeed, this definition is closest  to the original proposal in \cite{GMN_spectral}.  As we did in the previous sections, in the following we will fix $\theta=\frac{\pi}{2}$, i.e.\ consider the vertical flow. Varying the angle will become relevant in Section~\ref{sec:wall-cross}. 
\par
The aim of this section is to prove the following theorem.
\par
\begin{theorem} \label{thm:Nonabviadetours}
  Let $(X,q)$ be a quadratic differential with simple zeros and no vertical saddle connections. Let $\LL$ be a ramified Prym local system on $\Sigma$ of UED, then for each path $\gamma$ on $X$ the sequence $\calP_\EE^{<L}(\gamma)$ converges absolutely for $L \to \infty$. The collection of limits $\calP_{\EE}$ defines a homotopy-invariant parallel transport operator and hence an $\SL(2,\CC)$-local system $\EE=\NAb(\LL,\tfrac{\pi}{2})$ on $X$. Moreover, $\EE$ agrees with the non-abelianization obtained in Theorem~\ref{thm:abelX_simple_zeros}. In particular, $\EE$ is uniformly hyperbolic.  
\end{theorem}

\subsection{Convergence}
\label{ssec:asymp_cycle}

We start with a criterion for UED by bounding the monodromy along the asymptotic cycles $c_{\asy} =  \Re e^{-i\theta} \lambda^\vee / {\area(\Sigma)^2}$ in the direction~$\theta$. Recall the setup and notation from Section~\ref{sec:zipper}, in particular for the cycles $c_x([n])$ and $c_x(t)$ and also in Lemma~\ref{le:IETest}. Note that for a $\CC^\times$-local system $\LL$ on $\Sigma^\circ$, the absolute value of monodromy
\[ \vert \calP_\LL \vert: H_1(\Sigma^\circ,\ZZ) \to \RR_+
\]
uniquely extends to homology with real coefficients $H_1(\Sigma^\circ,\RR)$.
\par
\begin{proposition}\label{prop:UEDcrit}
  Let $\LL$ be a $\CC^\times$-local system on~$\Sigma^\circ$.
  Then~$\LL$ has UED if the absolute value of monodromy~$M_\asy =\vert \calP_\LL(c_{\asy})\vert$ of the local system along the asymptotic cycle is bounded by 
  \bes
  M_\asy < \prod_{\alpha \in \calA} \min(1,|\calP_\LL(\theta_\alpha^\perp)|^{-1/B_1})\,.
  \ees
\end{proposition}
\par
We do not claim that this estimate is sharp, see also Remark~\ref{rem:lambda2} below.
\par
\begin{proof} Using the description in Lemma~\ref{le:IETest} we estimate
\be
|\calP_{\LL}(c_x(t))|  \,\leq\, C M^{t}_\asy \prod_\alpha |\calP_\LL(\theta_\alpha^\perp)|^{c_\alpha(t)}
\ee
for some constant $C$ depending on the $O(1)$-remainder term, i.e.\ on the bound on $a(t)-t$ and on the monodromy of~$\LL$ along $\Re(\lambda^\vee)$. Using the coarse bound $c_\alpha(t) \leq t/B_1$ and the upper  bound on $M_\asy$, we conclude that $\LL$ is of UED.
\end{proof}
\par
\begin{remark} \label{rem:lambda2} {\rm
Using a full Lyapunov flag we can give a refined estimate in this UED-criterion that we will later use to quantify the dependence on the direction~$\theta$. In fact, fixing a stratum of abelian differentials, there are constants
\bes
1 > \lambda_2 \geq \lambda_3 \geq \cdots \geq \lambda_{2g-1} > -1
\ees
such that for \emph{every} $(\Sigma,\lambda)$ but only for \emph{almost every direction}~$\theta$
\be \label{eq:cx0t}
c_{x}(\theta,t) \= t c_{\asy}(\theta) + \sum_{i=2}^{2g-1} a_i(x,t) c_i(\theta) + O(1) \quad \text{where} \quad
c_{\asy} = \frac{1}{\area(\Sigma)^2} \Re e^{-i\theta} \lambda^\vee 
\ee
and such that for every $\epsilon >0$ there exist constants $C_{i,\epsilon}$ such that
\bes
\vert a_i(x,t)\vert  \,\leq \,C_{i,\epsilon} t^{\lambda_i + \epsilon}.
\ees
In this statement the $\lambda_i$ are the suprema of the $i$-th Lyapunov exponent over all linear subvarieties in the given stratum and $\{c_\asy(\theta),c_2(\theta),\ldots,c_j(\theta)\}$ is a basis of the $j$-th Lyapunov flag at $(\Sigma,\lambda,\theta)$. The strengthening to every surface is due to Chaika--Eskin, see \cite[Theorem~1.1~(III)]{ChaikaEskin}. The statement 'up to $O(1)$' requires the use of almost the full flag except for the last term to take into account the presence of (many) zero Lyapunov exponents. The relation from properties of the Kontsevich--Zorich cocycle (as stated in Chaika-Eskin) to properties of the cycles $c_{x}(\theta,t)$ is the key insight of Zorich \cite[Theorem~2]{Zorich_asymp_cycle} (see also \cite[Section~4.3]{ZorichFlatSurfaces}).
\par
If we let $M_\asy(\theta) =\vert \calP_\LL(c_\asy(\theta))\vert $ and $M_i(\theta) =\max(\vert \calP_\LL(c_i(\theta))\vert ,\vert \calP_\LL(c_i(\theta)^{-1})\vert )$ then for any fixed $\epsilon$ with $\lambda_2 + \epsilon < 1$ the condition
\be \label{eq:Masyestimate}
M_\asy(\theta) < \prod_{i=2}^{2g-1} M_i(\theta)^{-C_{i,\epsilon}}
\ee
also implies UED by the same argument. This condition is obviously coarse, but open in the moduli space of (ramified Prym) local systems and the dependence on the direction~$\theta$ is only through the dependence of the Lyapunov flag on~$\theta$.}  
\end{remark}
\par
The second goal is to prove the convergence statement of Theorem~\ref{thm:Nonabviadetours}.
\par
\begin{proposition}\label{prop:convcrit}
  Let $\LL$ be a $\CC^*$-local system on~$\Sigma$ of UED. Then the non-abelian parallel transports $\calP_{\EE}(\gamma)$ converge for every path~$\gamma$.
  More precisely, for each $\LL$ and each $\gamma$ there exist constants $c_\gamma>0,A_1>1$, such that we can estimate the error term by 
  \be \label{eq:truncationerrorest}
  \vert  \calP_{\EE}(\gamma) - \calP^{<L}_{\EE}(\gamma)\vert < c_\gamma A_1^{-L}\,.
  \ee
  Here $c_\gamma$ is uniformly bounded for all $\gamma$ with $\vert Z(\gamma) \vert < \mathrm{const}$.
\end{proposition}
\par
\paragraph{\textbf{Enumerating detours}} We first suppose that the path~$\gamma$ along which we take detours consists of a horizontal interval~$I \subset X$, i.e.\ is perpendicular to the spectral network. (Subsequently we reduce a general path to this case using the flow-and-hop decomposition~\eqref{eq:flowhop}.)
\par
To describe an elementary detour starting on $I \subset X$ consider the backward ray $\frakr \subset W_\theta^-$ starting at any fixed zero on the double cover, say~$z_1 \in \Sigma$. Cut the ray into segments, starting with $\frakr_0$ from the fixed zero $z_1$ to its first hit~$w_1 \in W_\theta^-(I)$ with the union of preimages~$I_1 \cup I_2$, then~$\frakr_1$ from $w_1$ until the ray hits again~$I_{1}\cup I_{2}$ at~$w_2\in W_\theta^-(I)$, then $\frakr_2$ etc. Each ray segment~$\frakr_k$, with its inverse orientation, is a first return for the directional flow (in direction~$\theta$) to~$I_1 \cup I_2$, starting at~$w_{k+1}$ and ending at~$w_{k}$. An elementary detours follows $\frakr_k,\frakr_{k-1},\ldots,\frakr_0$ in the inverse direction, then turns around the zero and follows those segments on the other sheet in the other direction. Choosing a point $y_j \in W_\theta^-(I)$ to start a detour is the same thing as choosing one of the $3r$ rays (since we assume zeros to be simple) and on that ray the $k$-th return to~$I_\pm$ for some~$k \in \NN_0$. Consequently there is an injection of the possible~$\bfy$'s for general detours into maps $S: \NN_0 \to \calP(3r)$ to the power set of a $3r  = 3|\bfz|$-element set with finite support, i.e.\ assigning the empty set to all but finitely many natural numbers. 
\par
To estimate the monodromy along detours we define for any $x_0 \in I_\pm$ the closed cycle $c_{x_0}([n])$ to be the flow starting from~$x_0$ in direction~$\theta$ until we hit $I_\pm$ again for the $n$-th time, then return to $x_0$ or $\sigma(x_0)$ and, in the last case join $\sigma(x_0)$ to~$x_0$ along a path~$\gamma_0$ joining the two preimages~$I_\pm$. This differs slightly from the definition in Section~\ref{sec:zipper} due to the split interval, but the conclusions of Lemma~\ref{le:IETest} still hold. 
\par
\begin{proof}[Proof of Proposition~\ref{prop:convcrit}] Suppose that $\LL$ has UED. We start with the case that the path~$\gamma$ is an interval~$I$ as above. We observe that $c_{x_0}([n]) = c_{x_0}(t)$ for some~$t = t(n)$ that we can estimate using~\eqref{eq:ntbound}. We find that 
\bas
|\calP_{\LL} (c_{x_0}([n]))| \leq C \cdot A^{-t(n)} \leq C \cdot (A^{-B_1})^n  \leq C \cdot A_{x_0}^n \qquad \text{for all $n > 0$}
\eas
for $A_{x_0} = A^{-B_1}$, where $A$ is from~\eqref{eq:UED} and the constant~$C$ is the constant~$c$ from that equation enlarged by the supremum of the absolute values of parallel transports along the fixed interval~$I$.
\par
To prove the convergence of $\calP^{<L}_{\EE}(\gamma)$ we give an upper bound for the sum of absolute values of monodromies over all lifts of~$\gamma$ and all detours, disregarding at which sheet they start or end. Each elementary detour is a path $c_{w_{n+1}}([n])$ for some $(n+1)$-th hitting point~$w_{n+1}$ for a ray and some~$n$, composed with the initial segment~$\frakr_0$. We introduce some symbols to control the remaining pieces: Let $A_\gamma$ be the maximum of the absolute values of the monodromy along the two lifts of~$\gamma$. Let $A_{\mathrm{ini}}$ be the maximum of absolute value of the monodromy along any of the $3r$ initial segments denoted by~$\frakr_0$ above. Finally note that $A_{x_0}$ is constant for $x_0$ on the same critical ray, hence $A_0 := \sup_{x_0} A_{x_0} < 1$.
\par
The claim is that the total sum over all $S: \NN_0 \to \calP(\NN_{\leq 3r})$ valued in the power set of~$\NN_{\leq 3r}$  with finite support 
\be
T \,:=\, \sum_{S} A_\gamma \cdot (CA_{\mathrm{ini}})^{\sum_n |S(n)|} \cdot A_0^{\sum_n n |S(n)|}  \,<\, \infty
\ee
converges. To see this, write the contribution of each~$S$ as the product of its contribution for $n \in \NN_0$ and observe, by expanding the right hand side, that  
\bes
\sum_{M \subset \NN_{\leq 3r}} (CA_{\mathrm{ini}} \cdot A_0^n)^{|M|} \= (1+ CA_{\mathrm{ini}} \cdot A_0^n)^{3r}\,.
\ees
From $\log(1+x) \leq x$ we deduce 
\bes
3r \sum_{n \geq 0} \log (1 + CA_{\mathrm{ini}}  A_0^n) \,\leq\,  3r CA_{\mathrm{ini}} \sum_{n \geq 0} A_0^n  \= 3r \frac{ CA_{\mathrm{ini}} }{1- A_0}
\ees
and after exponentiating we find
\bes
T \= A_\gamma  \cdot \prod\limits_{n}  (1+ CA_{\mathrm{ini}} \cdot A_0^n)^{3r} \,\leq\, \quad A_\gamma \exp\Bigl(\frac{ CA_{\mathrm{ini}}  }{1- A_0}\Bigr)^{3r}\,.
\ees
The case of general~$\gamma$ follows by a finite decomposition into flow and hop paths, since along the flow segments there are no detours possible.
\par
\medskip
For the error estimate, let $L>0$. We want to estimate the parallel transport of all detours of length at least~$L$. Denote by $\tau_{\max}=\max_{\alpha \in \calA} \tau_\alpha$ the maximal length of the first return to the interval. Moreover, denote by $\tau_{\mathsf{ini}}$ the maximal absolute value of central charge of the initial segments. For
\[ \sum_{n \geq 0} n\vert S(n)\vert < N:=\Big\lfloor \frac{L-\vert Z(\gamma)\vert}{2\tau_{\max}+6r \tau_{\mathrm{ini}}}\Big\rfloor
\]
then the length of the detours $D_S$ associated to $S$ can be estimated by
\[ \vert Z(D_S) \vert \leq 2\tau_{\max}\sum_{n}n\vert S(n) \vert + 2 \tau_{\mathrm{ini}}\sum \vert S_n \vert + \vert Z(\gamma) \vert < 2\tau_{\max}N+6 \tau_{\rm{ini}}rN + \vert Z(\gamma)\vert < L
\] Hence the error can be estimated as
\begin{align*}
 &\sum \limits_{S, \sum n\vert S(n)\vert \geq N } A_\gamma \cdot (CA_{\mathrm{ini}})^{\sum_n |S(n)|} \cdot A_0^{\sum_n n |S(n)|} \\
        \leq &A_0^{\frac{N}{2}} \sum \limits_{S } A_\gamma \cdot (CA_{\mathrm{ini}})^{\sum_n |S(n)|} \cdot A_0^{\frac{1}{2}\sum_n n |S(n)|} 
  <A_0^{\frac{N}{2}}A_\gamma \exp\Bigl(\frac{ A_{\mathrm{ini}} C}{1-\sqrt{A_0}}\Bigr)^{3r}
\end{align*}  Setting
\[ c_\gamma=A_\gamma A_0^{- \frac12}A_0^{\frac{-\vert Z(\gamma)\vert}{4\tau_{\max}+12r \tau_{\mathrm{ini}}}}\exp\Bigl(\frac{ A_{\mathrm{ini}} C }{1- \sqrt{A_0}}\Bigr)^{3r} \qquad \text{and} \qquad A_1=A_0^{-\frac{1}{4\tau_{\max}+12r \tau_{\mathrm{ini}}}}
  \] we conclude.
\end{proof}
\par
Observe that the proof only needs that the local system $\LL$ has exponential decay along the finitely many backward critical trajectories. It is not clear whether this can be used for a more flexible criterion of the estimate~\eqref{eq:truncationerrorest}.
\par
\begin{remark} \label{re:uniformtruncest} {\rm We observe that whenever we deal with local systems that satisfy the condition~\eqref{eq:Masyestimate} for UED, then the constants~$A_1$ and~$c_\gamma$ in~\eqref{eq:truncationerrorest} can be taken uniformly on a sufficiently small interval of directions around a given direction~$\theta$ intersected with a set on which the Lyapunov flag varies continuously. Such sets (of Lebesgue measure arbitrarily close to one) exist by \cite[Theorem~F]{ABF}.
\par
To justify this we examine the preceding proof: the estimate~\eqref{eq:truncationerrorest} and the continuity hypothesis of the Lyapunov flag imply a uniform estimate on~$A_0$. The constant~$A_\gamma$ does not depend on the direction. For small enough intervals of directions the initial segments depend continuously on~$\theta$, see e.g.\ the upper half of \cite[Figure~9]{HornMoeller_GMN} for the geometric explanation, and hence so do~$A_{\mathrm{ini}}$ and $\tau_{\mathrm{ini}}$. Finally the time~$t$ for the~$n$-the return tends to $n/|I|\sin(\angle(I,\theta))$ on average. Any quantitative upper bound of that quantity that holds uniformly for all~$x \in I$ and all approximations to~$\theta$ under consideration can be used in place of~$\tau_{\max}$ and conclude the argument. This can be achieved by using the expansion~\eqref{eq:cx0t} for the sequence of times~$t_n$ for the $n$-th return, solving for~$t$. We rely here again on the restriction to a subset of angles, where the Lyapunov flag varies continuously.
}
\end{remark}    
\par
\begin{proposition} \label{prop:PLconverges}
  The parallel transport operators $\calP_{\EE}(\gamma)$ are homotopy-invariant and compatible with concatenation of paths. In particular, $\EE=\NAb(\LL)$ is a well-defined $\SL(2,\CC)$-local system.  
\end{proposition}
\begin{proof}
  The homotopy-invariance follows from the homotopy-invariance of the path lifting function in Theorem~\ref{theo:path_lift}. The parallel transport of a local system $\LL$ on $\Sigma$ defines a map
  \[ \calP_\LL: H_{\leq 1}(\Sigma^\circ) \to \bigtimes\limits_{y_1,y_2\in \Sigma^\circ} \End(\LL_{y_1},\LL_{y_2}), \quad a_\alpha [\alpha] \mapsto a_\alpha \calP_\LL(\alpha)
  \]
  compatible with concatenation of paths upon extending the multiplication rule~\eqref{eq:pathmult} to the right hand side. For a ramified $\CC^\times$-local system this map descends to the quotient by the twisting ideal $\calI^\tw$. Now, the compatibility with concatenation follows from the same property of the path lifting function $\bfF_\theta$. Finally, to see that $\calP_\LL(\gamma)$ is an isomorphism, note that by homotopy-invariance its inverse is given by $\calP_\EE(\overline{\gamma})$, where $\overline{\gamma}$ denotes the same path with opposite orientation.  
\end{proof}

\subsection{Compatibility with non-abelianization via microtome maps}

We can now prove the compatibility of the two non-abelianization constructions.

First we show that we can use the detour rule to define an infinitesimal gluing datum. Let $w \in W\setminus Z(q)$ be a point on the spectral network and $\gamma$ be a small path intersecting the spectral network at~$w$ transversally. Choose a splitting according to the sheets $\pi_*\LL_{w}=\LL_{w^+}\oplus \LL_{w^-}$, where $\pi^{-1}(w)=\{w^+,w^-\}$ such that $w^+\in W^+$ lies on the backward critical leaf and $w^-\in W^-$ on the forward critical leaf. We define an endomorphism of $\pi_*\LL_w$ with respect to the splitting by
\be \label{eq:infGD_from_detour}
  s_{[\gamma]_w} \= \begin{pmatrix} \Id_{\LL_{w^+}} & \calP_\LL(D_{\gamma}^{el}) \\ 0 & \Id_{\LL_{w^-}}  \end{pmatrix} \in \End(\pi_*\LL_w),  
\ee  where $D_{\gamma}^{el} \in \Hom(\LL_{w^-},\LL_{w^+})$ is the elementary detour departing from the lift of $\gamma$ at $w^-$ (cf. Figure~\ref{fig:better_framingX}). 
\par
\begin{lemma}
  Let $\LL$ be a ramified Prym local system of UED. Then the collection of $s_{[\gamma]_w}$ defined by formula~\eqref{eq:infGD_from_detour} defines an infinitesimal gluing datum (Definition~\ref{def:infGD_quad}) for $\pi_*\LL$ that satisfies the extendability condition of Corollary~\ref{coro:exten_simple_zeros}. 
\end{lemma}
\begin{proof}
  Note that $s_{[\gamma]_w} \in \U(\pi_*\LL)$ if and only if $\LL_{w^+}$ is the contracting line, which holds by the UED condition for~$\LL$. Next, we show the flow-invariance of $s_{[\gamma]_w}$. Let $\nu_{t,w}$ denote the flow line starting at $w$ oriented away from the zero and denote by $\nu_{t,w}^{\pm}$ the lifts of the flow line to the two sheets. Then
  \begin{align*}
    &\calP_{\pi_*\LL}(\nu_{t,w})s_{[\gamma]_w}\calP_{\pi_*\LL}(\nu_{t,w})^{-1} \\
    \= &\begin{pmatrix} \calP_\LL(\nu_{t,w}^+) & 0 \\ 0 & \calP_\LL(\nu_{t,w}^-)  \end{pmatrix}\begin{pmatrix} \Id_{\LL_{w^+}} & \calP_\LL(D_{\gamma}^{el}) \\ 0 & \Id_{\LL_{w^-}}  \end{pmatrix}\begin{pmatrix} \calP_\LL(\nu_{t,w}^+) & 0 \\ 0 & \calP_\LL(\nu_{t,w}^-)  \end{pmatrix}^{-1} \\
    \= &\begin{pmatrix} \Id_{\LL_{w^+}} &  \calP_\LL(\nu_{t,w}^+ \circ D_{\gamma}^{el} \circ (\nu_{t,w}^-)^{-1}) \\ 0 & \Id_{\LL_{w^-}}  \end{pmatrix}
    \= \begin{pmatrix} \Id_{\LL_{w^+}} &  \calP_\LL(D_{V_t \circ \gamma}^{el}) \\ 0 & \Id_{\LL_{w^-}}  \end{pmatrix} \= s_{[V_{t} \circ \gamma]_{V(t)w}},
  \end{align*}
where we used the homotopy-invariance of the parallel transport $\calP_\LL$ in the second to last equality. This shows flow-invariance.
\par
  Recall that $\gamma \circ \iota$ is the same path with reversed orientation. Note that by the detour rule recalled in Section~\ref{sec:path_lift}, the elementary detour $D_{\gamma \circ \iota}^{el}$ turns around the zero in the opposite direction. Equivalently, $\epsilon:=(D_{\gamma \circ \iota}^{el})^{-1} \circ D_{\gamma}$ is a loop around the zero based at $w^-$. As $\LL$ is ramified, the monodromy of a loop around the zero is $\calP_\LL(\epsilon)=-1$. From this observation it is easy to conclude that the definition of $s_{[\gamma]}$ is compatible with changing the orientation of the path, explicitly $s_{[\gamma]_w}=s_{[\gamma \circ \iota]_w}^{-1}$. In conclusion, equation~\eqref{eq:infGD_from_detour} defines an infinitesimal gluing datum.
  \par
  Finally, extendability can be checked with respect to the adapted frame of Proposition~\ref{prop:extend_in_coord}. The monodromy $\calP_\LL(D_{\gamma}^{el})$ (cf. Figure~\ref{fig:better_framingX}) singles out the upper right entry of the inverse of the monodromy around the zero computed in Equation~\eqref{eq:monod_at_branch_pt}. Hence, $\calP_\LL(D_{\gamma}^{el})=1$. Therefore, the infinitesimal gluing datum defined by Equation~\eqref{eq:infGD_from_detour} is extendable by Corollary~\ref{coro:exten_simple_zeros}.
\end{proof}
\par
\begin{proposition}\label{prop:nabel_agree}
  Let $\LL$ be a ramified Prym local system of UED on $\Sigma$. Then $\EE=\NAb(\LL)$ agrees with the $\SL(2,\CC)$-local system $\GG=\Micro^{-1}(\LL)$ obtained by the microtome non-abelianization from Theorem~\ref{thm:abelX_simple_zeros}. 
\end{proposition}
\par
\begin{proof}
  We will define truncated parallel transport operators $\calP_\GG^{<L}(\gamma)$ for the microtome non-abelianization and show that we recover the sum of monodromies of detours in Equation~\eqref{eq:par_trans_path_lift}. It is enough to check this for flow-and-hop paths
  \be
     \gamma \= \gamma_{J_n} \circ \gamma_{V_n} \circ \cdots \circ \gamma_{J_1} \circ \gamma_{V_1}\,.
  \ee
  First consider the microtome maps $\sigma_{J_k}$ associated to each $J_k=[x_k,y_k]$. By Theorem~\ref{thm:microtome_map_quad} it can be approximated by finite products
  \be \label{equ:microtome_rep}
  \sigma_{J_k}^L \= \calP_{\pi_*\LL}(\delta^{b_{N(L)},x_k
}) \circ \prod_{i=1}^{N(L)}  s_{[\gamma_J]_{b_i}}\circ \calP_{\pi_*\LL}(\delta^{b_{i-1},b_{i}}) \,.
\ee
We can rewrite $\sigma_{J_k}^L$ as a parallel transport along detours using equation~\eqref{eq:infGD_from_detour}. To do so, choose midpoints $m_i \in (b_i,b_{i+1})$ for $0 \leq i \leq N(L)$, where we set $b_0=x_k,b_{N(L)+1}=y_k$. Using the compatibility of $\calP_{\pi_*\LL}$ with concatenation of paths we obtain
  \begin{align*}
    &\calP_{\pi_*\LL}(\delta^{b_i,m_{i}}) \circ s_{[\gamma_J]_{b_i}} \circ \calP_{\pi_*\LL}(\delta^{m_{i-1}, b_i}) \\
    \= &\pi_*\calP_{\LL}(\delta_1^{m_{i-1},m_i})+\pi_*\calP_{\LL}(\delta_2^{m_{i-1},m_i}) + \pi_*\calP_{\LL}(D_{\delta^{m_{i-1},m_i}})\,, 
  \end{align*}
  where $\delta_1,\delta_2$ denote the trivial lifts of a path $\delta$. Rearranging equation~\eqref{equ:microtome_rep} and using the construction of detours by concatenating trivial lifts and elementary detours we obtain
  \begin{align*}
     &\calP_{\pi_*\LL}(\gamma_{J_k}) \circ \sigma^L_{J_k}
    \= \calP_{\pi_*\LL}(\delta^{m_{N(L)},y_k}) \ \circ \\
    & \circ   \Big(\prod_{i=1}^{N(L)} \pi_*\calP_{\LL}(\delta_1^{m_{i-1},m_i})+\pi_*\calP_{\LL}(\delta_2^{m_{i-1},m_i}) + \pi_*\calP_{\LL}(D_{\delta^{m_{i-1},m_i}})\Big)\circ \calP_{\pi_*\LL}(\delta^{x_k,m_0}) \\
    \= &\sum\limits_{\substack{D_{J_k}\text{ detour} \\ \text{along } W_{<L}}} \pi_*\calP_{\LL}(D_{J_k}), 
  \end{align*} 
  We obtain an approximation of the parallel transport for the local system $\GG$ obtained from Theorem~\ref{thm:abelX_simple_zeros} by
  \[ \calP_\GG^{<L}(\gamma):=\calP_{\pi_*\LL}(\gamma_{J_n}) \circ \sigma_{J_n}^L  \circ \calP_{\pi_*\LL}(\gamma_{V_n}) \circ \cdots \circ  \calP_{\pi_*\LL}(\gamma_{J_1}) \circ \sigma_{J_1}^L \circ \calP_{\pi_*\LL}(\gamma_{V_1})\,. 
  \]
  The finite product $\calP_\GG^{<L}$ converges to the parallel transport $\calP_\GG$ by the approximation statement in Theorem~\ref{thm:microtome_map_quad}.   Concatenating over flow and hop we rewrite $\calP_\GG^{<L}$ as a sum of monodromies of detours
  \[ \calP_\GG^{<L}(\gamma) \= \sum\limits_{\substack{D_{\gamma} \text{ detour} \\ \text{along } W_{<L}}} \calP_{\pi_*\LL}(D_{\gamma})\,.
  \]
  Since all detours $D_\gamma$ appear in this sum for $L$ big enough, we conclude  that
  \[ \calP_{\GG}(\gamma) \=\lim_{L\to \infty} \calP_{\GG}^{<L}(\gamma) \= \calP_{\EE}(\gamma)
\]
using the absolute convergence of $\calP_\EE(\gamma)$ proved in Proposition \ref{prop:convcrit}.
  \end{proof}

\section{Relation to wall-crossing}
\label{sec:wall-cross}

In this section we examine the transformation of the non-abelianization map when varying the quadratic differential. Following \cite{GMN_spectral}, we showed in \cite{HornMoeller_GMN} that the path lifting rule jumps by wall-crossing formulas at rank one walls. Here we show that the non-abelianizations are also related by wall-crossing automorphisms when varying the angle. However, for holomorphic quadratic differentials the saddle connection directions are dense in the circle. Furthermore, it is hard to control the variation of the set of UED local systems when varying the direction of the flow. 
\par
To overcome these difficulties, we make the assumption that we can approximate a saddle connection direction by saddle-free directions, such that there exists a non-empty set of Prym local systems of UED for all these approximating directions with uniform constants. Then we can show that non-abelianizations are approximately related by a single wall-crossing automorphism at the given saddle connection. The extra assumption is motivated by a result of Ara{\'u}jo, Bufetov and Filip that guarantees the Hölder-continuity of the Lyapunov flags on a set of directions of measure arbitrarily close to $1$. 
\par
\medskip
Fix a quadratic differential with simple zeros $(X,q)$. Let $\theta$ be a saddle connection direction. To each saddle connection $\gamma$ one associates a \emph{hat-homology class} $\wh{\gamma} \in H_1(\Sigma,\ZZ)^-$, the cycle following the preimage of the saddle connection on one sheet and returning on the other sheet. A saddle connection direction is called \emph{rank one direction}, if the sublattice $\Gamma$ generated by the hat-homology classes of saddle connections in this direction is of rank one. A  generator is then called a \emph{generating BPS state}.
\par
For all $\gamma \in \Gamma$ one associates a \emph{BPS-cycle $L(\gamma)$}, a closed cycle in~$\Sigma$ with each summand a preimage of a saddle connection. We listed all relevant BPS cycles for rank one directions in \cite[Section~6.2]{HornMoeller_GMN}. Following \cite{KontsevichSoibelman}, we associated in \cite[Lemma~3.10]{HornMoeller_GMN} a wall-crossing automorphism to each rank one direction~$\theta$. In the convention of twisted path groupoids, the \emph{wall-crossing automorphism} is given according to Lemma~\ref{lem:comp_wallcross} by the map
\be \label{equ:wc_auto}
\calK_\theta^{\tw}: \wh{H}^\tw_\Delta \to \wh{H}^\tw_\Delta, \quad [\alpha] \to \calQ(\alpha) [\alpha], \quad \text{where} \quad \calQ(\alpha) = \prod_{\gamma \in \Gamma}  (1-[\gamma])^{\langle L(\gamma), \alpha \rangle}.
\ee
\par
\medskip
We start with the basic wall-crossing behavior of our local systems. Let $\LL$ be a ramified Prym local system.  Define a new local system $\calK_\theta^{\tw} \LL$ by
\be \label{eq:LL_wc}
\calP_{\calK_\theta^{\tw}\LL}(\gamma)\,:=\, \calP_{\LL}(\calK_\theta^{\tw} \gamma)
\ee
for $\gamma \in H_1(\Sigma,\ZZ)$. 
\begin{lemma}\label{lem:wc_L_welldef}
  Let $\LL$ be a ramified Prym local system and $\gamma_\theta$ be the generating BPS state at a rank one direction $\theta$. If $\vert \calP_{\LL}(\gamma_\theta)\vert <1$, then $\calK_\theta^{\tw}\LL$ is a well-defined ramified Prym local system. 
\end{lemma}
\begin{proof}
  Looking at the wall-crossing automorphism $\calK_\theta^{\tw}$ the multipliers are either finite sums of multiples of $[k\gamma]$ or series of the form
  \[ (1-[\gamma])^{-n} \=\sum\limits_{k=0}^\infty \binom{n+k-1}{k}[\gamma]^k\,,
  \] where $[\gamma]=[m \gamma_\theta]$\,. After applying monodromy these series converge if $\vert \calP_\LL(\gamma_\theta) \vert <1$. Hence, the parallel transport operator $\calP_{\calK_\theta^{\tw}\LL}$ is well-defined.
  \par
  We are left with checking that $\calK_\theta^{\tw} \LL$ is ramified Prym. This boils down to statements about the intersection products $\langle L(\gamma), \alpha  \rangle$, where $L(\gamma)$ is a BPS cycle. First, if $\alpha=\epsilon_z$ is a small loop contractible to a zero $z \in Z(q)$, then the cycle property ensures that the same number of subpaths in $L(\gamma)$ start and end at a given zero. Furthermore, $\epsilon_z$ intersects the subpaths beginning and ending at $z$ with opposite orientations. Therefore, $\langle L(\gamma), \epsilon_z  \rangle=0$ and $Q(\epsilon_z)=1$. Secondly, we have to check the Prym condition
  \[ \calP_{\calK_\theta^{\tw}\LL}(\alpha) \cdot \calP_{\calK_\theta^{\tw}\LL}(\sigma(\alpha)) \=1
  \]
  for all paths $\alpha$ on $\Sigma$. The intersection numbers with the BPS cycle $L(\gamma)$  are related by
  \[ \langle L(\gamma), \sigma(\alpha) \rangle \= \langle \sigma(L(\gamma)),\alpha \rangle \= - \langle L(\gamma),\alpha \rangle\,.
  \] By the description of $\calK_\theta^{\tw}$ in \eqref{equ:wc_auto}, the multipliers $Q(\alpha)$ and $Q(\sigma(\alpha))$ cancel out. 
\end{proof}
\par

The following notion requires local systems in approximating directions to have UED with uniform constants.
\par
\begin{definition}\label{def:well-approx} A rank one direction $\theta$ with generating BPS state $\gamma_\theta$ is called \emph{well-approximable}, if there exist two sequences of directions~$\eta_n^l,\eta_n^r$ converging to~$\theta$, such that
  \begin{itemize}
    \item[i)] $\eta_n^l$ is ordered clockwise and $\eta_n^r$ is ordered counterclockwise. 
    \item[ii)] there exists a non-empty open subset $U_\theta \subset \chi_{\CC^\times}^{\Prym}(\Sigma)$ and constants $c>0$, $A>1$ and $B<1$, such that for all $\LL \in U_\theta$ the monodromy of the generating BPS state satisfies $\vert \calP_{\LL}(\gamma_\theta)\vert < B$ and for all $n \in \NN$, $t>0$ and $y \in \Sigma$
  \[ \vert \calP_\LL(\nu_{\eta_n^l,t,y})\vert <cA^{-t}, \qquad  \vert \calP_{\LL}(\nu_{\eta_n^r,t,y})\vert <cA^{-t}\,, 
  \]
  where $\nu_{\eta,t,y}$ denotes the path along the flow-line at $y$ in direction $\eta$ stopping at time $t$.
\item[iii)] there exist no saddle connections in directions~$\eta_n^l,\eta_n^r$ for all $n \in \NN$.
  \end{itemize}
\end{definition}
\par
One reasoning to satisfy this condition is to use Proposition~\ref{prop:UEDcrit} together with \cite[Theorem~F]{ABF}. The result of Ara{\'u}jo, Bufetov and Filip guarantees the existence of a compact subset $K^\delta \subset S^1$ of measure $1-\delta$, such that the flags in the Chaika--Eskin theorem are Hölder-continuous on $K^\delta$. In particular, together with Proposition~\ref{prop:UEDcrit} this allows for uniform conditions for $\LL$ being UED for any $\theta \in K^\delta$. Hence, if a critical direction $\theta$ can be approximated from both sides by elements of some set~$K^\delta$, then $\theta$ is well-approximable.
Note that an open set obtained in this way has non-empty intersection with the set of ramified Prym local systems with small monodromy along all $\gamma \in H_1(\Sigma,\ZZ)^-$ such that $Z(\gamma)$ is contained in a small cone around $\theta$. Hence, the extra condition on the monodromy of the BPS cycle can always be satisfied. 
\par
\medskip
Before we state the wall-crossing theorem for well-approximable directions, we have to prove the following technical lemma that guarantees uniform exponential decay for $\calK_\theta^\tw\LL$. 
\begin{lemma}\label{lem:calKLL_UED}
  Let $\theta$ be well-approximable by sequences $\eta^l_n,\eta^r_n$ and denote by $U_\theta \subset  \chi_{\CC^\times}^{\Prym}(\Sigma)$ the associated open set of ramified Prym local systems. Then there exists $N \in \NN$, such that for all $n>N$ and $\LL \in U_\theta$ the local system  $\calK_\theta^\tw\LL$ obtained by applying the wall-crossing automorphism is of uniform exponential decay for the flow in direction $\eta_n^r$ with constants $c_\theta>0$ and $A_\theta>1$ independent of $n$.
  \par
  Moreover, for each $\epsilon>0$, there exist an $N \in \NN$ and $L_\epsilon >0$, such that for all $\LL \in U_\theta$ and the spectral network $W_{\eta_n^r}$ with $n>N$ 
  \begin{equation}
    \sum_{\vert Z(D_{\gamma}^r) \vert <L} \vert \calP_\LL((\calK_\theta^\tw D_\gamma^r)^{\geq L}) \vert <\varepsilon c_{2,\gamma}
  \end{equation}
  for all $L>L_{\epsilon}$ and some constants $c_{2,\gamma}>0$ depending only on $\gamma$. Here for $a = \sum_{\alpha} a_\alpha [\alpha] \in \wh{H}_\Delta^{\tw}$ we denote by $a^{\geq L}$ the sum of $a_\alpha [\alpha]$ with $\vert Z(\alpha)\vert \geq L$.
\end{lemma}
\begin{proof}
  To prove the first part, let $\nu_{\eta_n^r,t,y}$ denote a flow-line in direction $\eta_n^r$ of length~$t$ starting at $y \in \Sigma$. As $\eta_n^r$ approaches $\theta$ the intersection numbers $\langle L(\gamma), \nu_{\eta_n^r,t,y} \rangle$ decay for $\gamma \in \Gamma$. More precisely, we claim that there exists an eventually monotonically decreasing sequence $i_n$ of intersection rates such that
  \be \label{eq:inter_pair}
  \vert\langle L(\gamma), \nu_{\eta_n^r,t,y} \rangle\vert \leq i_nt +1
  \quad \text{and $i_n \to 0$ as $n \to \infty$.}
  \ee
  To prove the claim we show that the minimal first return time from $L(\gamma)$ to itself in the direction $\eta_n^r$ can be bounded below by a monotonically increasing and unbounded sequence~$T_n$. With the exception of possibly one initial hit, we obtain the claimed estimate \eqref{eq:inter_pair} by setting $i_n = T_n^{-1}$. In fact we show this statement for any saddle connection~$\beta$  between two zeros $z_1,z_2$ (which might agree) in direction~$\theta$. For each $\beta$, we will construct rectangles $R_{n,T_n}$ that stretch in direction $\theta$ and contain the flow lines $\nu_{\eta_n^r,t,z}$ for all $z \in \beta$ and $0 \leq t< T_n$. If the length in direction $\theta$ of the rectangles $R_{n,T_n}$ tends to infinity with $n$, they cannot intersect another saddle connection in direction $\theta$ for $n$ big enough, as the length of these saddle connections is bounded. In particular, the flow lines $\nu_{\eta_n^r,t,z}$ for all $z \in \beta$ and $t<T_n$ do not intersect $L(\gamma_\theta)$.
  \par
  To construct $R_{n,T_n}$, we first consider for fixed~$n$ and~$t$ the parallelogram~$P_{n,t}$ bounded on one side by~$\beta$ and swept out by the flow lines $\nu_{\eta_n^r,t,z}$ for $z \in \beta$, i.e.\ bounded by those flow lines starting at~$z_1$ and~$z_2$. Now we associate to the parallelogram $P_{n,t}$ the rectangle $R_{n,t}$ containing $P_{n,t}$, where one side extends $\beta$ by a ray of the spectral network in direction $\theta$ and the other side is the height of the parallelogram $P_{n,t}$ over $\beta$. For fixed $n$, let~$T_n$ be the maximal~$t$, such that $R_{n,t}$ does not contain any zero of~$\lambda$ in its interior. This defines the desired sequence of rectangles $R_{n,T_n}$. The sequence $T_n$ is obviously monotonically increasing. If that sequence were bounded the 'blocking' zeros would have to accumulate towards a point on the spectral network in direction~$\theta$ at a finite distance from~$\beta$. This is impossible as there is a lower bound on the lengths of saddle connections. This completes the proof of the claim.  
  \par
  We listed all the BPS invariants appearing at rank one walls in \cite[Section~6.2]{HornMoeller_GMN}. In particular, $\Omega(j\gamma_\theta)=0$ for $j>2$ and $\vert \Omega(j\gamma_\theta)\vert \leq 2$ for $j=1,2$. Denote the sign of the BPS invariant by $\delta(j\gamma_\theta)=\sgn(\Omega(j\gamma_\theta))$. Furthermore, as $\eta_n^r$ approaches $\theta$ counterclockwise, all the intersection numbers are negative. Therefore, the wall-crossing automorphism $\calK_{\theta}^{\tw}$ is explicitly given by
  \be \label{eq:calK_general_formula}
  \calK_{\theta}^{\tw}[\alpha] \=  \prod_{\gamma \in \langle \gamma_\theta \rangle} (1-[\gamma])^{\langle L(\gamma),\alpha\rangle}[\alpha] =(1-[\gamma_\theta])^{\langle L(\gamma_\theta),\alpha\rangle} (1-[2\gamma_\theta])^{\langle L(2\gamma_\theta),\alpha\rangle}[\alpha]\,.
  \ee
  Using this description we can bound the norm of the parallel transport along $\nu_{\eta_n^r,t,y}$ by
  \begin{align*}
    \vert \calP_\LL(\calK_\theta^\tw \nu_{\eta_n^r,t,y}) \vert \leq \prod\limits_{j=1,2} (1-\delta(j\gamma_\theta)\vert \calP_\LL(j\gamma_\theta)\vert)^{-\delta(j\gamma_\theta)(i_n t+1)}  \vert \calP_\LL(\nu_{\eta_n^r,t,y}) \vert
  \end{align*}
  Recall from Definition~\ref{def:well-approx}, that there exists $B<1$, such that $\vert \calP_\LL(\gamma_\theta) \vert <B$ and choose $K_1,K_2\geq 0$, such that $e^{K_j}=\bigl(1-\delta(j\gamma_\theta)B\bigr)^{- \delta(j\gamma_\theta)}$. Using that $\LL$ is of uniform exponential decay, we conclude
  \be \label{eq:decayPL}
  \vert \calP_\LL(\calK_\theta^\tw \nu_{\eta_n^r,t,y}) \vert \leq C_1(e^{i_n(K_1+K_2)}A^{-1})^t\,
  \ee
  for some constant $c_\theta$. Now, we can choose $N \in \NN$, such that $e^{i_N(K_1+K_2)}A^{-1}<1$. Then $\calK_\theta^{\tw}\LL$ is of uniform exponential decay in direction $\eta_n^r$ for all $n>N$ with fixed constants $c_\theta>0, A_\theta=e^{-i_N(K_1+K_2)}A >1$.
  \par
  The second part of the proof will follow with an argument similar to the error estimate in Proposition~\ref{prop:convcrit}. By \cite[§6.2]{HornMoeller_GMN}, the wall-crossing automorphism $\calK_\theta^\tw$ applied to the detour $D_\gamma^r$ defines an element of the twisted homotopy path algebra $\calK_\theta^\tw D_\gamma^r = \sum a_{\alpha}[\alpha] \in \wh{H}^\tw_{\Delta}$. The cycles $[\alpha]$ with non-zero coefficient $a_\alpha$ are products of the detour $D_\gamma$  along the spectral network in direction $\eta_n^r$ and BPS cycles in direction $\theta$. More precisely, there exist $M \in \NN_0$ such that $[\alpha]=[M\gamma_\theta][D_{\gamma}^r]$. Both factors contribute to the absolute value of central charge $\vert Z(\alpha)\vert$. For a fixed detour $D_\gamma^r$, we denote by $\ell$ the sum of the lengths of all elementary detours that are part of $D_{\gamma}^r$. Furthermore, denote the absolute value of central charge of $\gamma_\theta$ by $Z_\theta= \vert Z(\gamma_\theta) \vert$. Then for $\vert Z(\alpha) \vert\geq L$, we conclude that up to a constant $R_\gamma>0$
  \be \label{eq:counts}
  M Z_\theta + \ell \geq  L - R_\gamma \,. 
  \ee
  \par
  To prove the exponential decay of the absolute value of monodromy of $(\calK_\theta^\tw D_\gamma^r)^{\geq L}$ for $L \to \infty$, we first show exponential decay in $M$ and $\ell$ separately. In the following, we will only treat the case of one non-zero BPS invariant $\Omega(\gamma_\theta)>0$. The general case follows with the same arguments using the general formula~\eqref{eq:calK_general_formula}. We use $C_{i,\gamma}$ to denote a constant strictly greater than $0$ that only depends on $\gamma$. Set $m=-\langle L(\gamma_\theta), D^r_\gamma\rangle>0$.
  \par We first show exponential decay in $M$. Under the above assumptions, we obtain the following formula for the parallel transport
  \[
     \calP_\LL((\calK_\theta^\tw D_\gamma^r)^{\geq L})  \= \calP_\LL\Bigl(\Bigl(\sum_{k\geq 0}\binom{m+k-1}{k} \gamma_\theta^k  D_\gamma^r\Bigr)^{\geq L}\Bigr) \,.
  \]
  Using Equation~\eqref{eq:counts}, we conclude that only those summands contribute, for which $k \geq \wt{M}:= \max(0,\lfloor \frac{L-R_\gamma-\ell}{Z_\theta}  \rfloor)$ contribute. In particular, we have $k \geq \frac{k+\wt{M}}{2}$. This allows us to factor the sum through $ \vert \calP_\LL(\gamma_\theta) \vert^{\wt{M}/2}$ as follows
  \begin{align*}
    \vert \calP_\LL((\calK_\theta^\tw D_\gamma^r)^{\geq L}) \vert
    &\leq \sum_{k\geq \wt{M}}\binom{m+k-1}{k} \vert\calP_\LL(\gamma_\theta) \vert^k \vert \calP_\LL( D_\gamma^r)\vert \\
    &\leq \vert \calP_\LL(\gamma_\theta) \vert ^{\wt{M}/2} \sum_{k\geq \wt{M}}\binom{m+k-1}{k} \vert\calP_\LL(\gamma_\theta) \vert^{k/2} \vert \calP_\LL( D_\gamma^r)\vert \\
    &\leq \vert \calP_\LL(\gamma_\theta) \vert ^{\wt{M}/2} (1-\vert \calP_\LL(\gamma_\theta)\vert^{1/2})^{-m}  \vert \calP_\LL( D_\gamma^r)\vert \,.
  \end{align*}
  Recall, from Definition~\ref{def:well-approx}, that there exists $B<1$, such that $\vert \calP_\LL(\gamma_\theta) \vert <B$. Therefore, $\vert \calP_\LL(\gamma_\theta) \vert ^{\wt{M}/2} < B^{\wt{M}/2}$.
  \par To show exponential decay in $\ell$, we use the argument of Proposition~\ref{prop:convcrit}. We associate to $D_\gamma^r$ a map $S: \NN_0 \to \calP(3r)$. Then we can bound the parallel transport along the detour $D_{\gamma}^r$ by
  \[ \vert \calP_\LL(D^r_\gamma)\vert \leq A^{-\frac{\ell}{2}} A_\gamma  (c A_{\mathrm{ini}})^{\sum \vert S(n) \vert}A_0^{\frac12\sum n \vert S(n) \vert}
  \]
  using the conventions of Proposition~\ref{prop:convcrit}. By the definition of $\wt{M}$, we can substitute the exponential decay in $\wt{M}$ and $\ell$ for exponential decay in $L$ as desired. Let $A_1:=\max(B^{\frac{1}{2Z_\theta}},A^{-\frac{1}{2}})<1$, then
  \begin{align*}
  \vert \calP_\LL((\calK_\theta^\tw D_\gamma^r)^{\geq L}) \vert
  \leq C_{1,\gamma} A_1^{L} (c A_{\mathrm{ini}})^{\sum \vert S(n) \vert} A_0^{\frac12\sum n \vert S(n) \vert}(1-\vert \calP_\LL(\gamma_\theta)\vert^{1/2})^{-m}\,. 
  \end{align*}
  Now, we use the argument from the first part of the proof the bounded the last factor. The estimate for the intersection pairing~\eqref{eq:inter_pair} still holds for a detour~$D_{\gamma}^r$ instead of a $\nu_t$-flow segment upon replacing $t$ by $\vert Z(D_{\gamma}^r) \vert$ and the additive constant~$1$ by a constant depending on $\gamma$. Choosing $K_1'$, such that $e^{K_1'}=(1-\sqrt{B})^{-1}$ and estimating similar to~\eqref{eq:decayPL}, we obtain 
  \[ \vert \calP_\LL((\calK_\theta^\tw D_\gamma^r)^{\geq L}) \vert \leq C_{2,\gamma}A_1^L A_\gamma (c A_{\mathrm{ini}})^{\sum \vert S(n) \vert}A_0^{\frac12\sum n \vert S(n) \vert} e^{i_n K_1'L} \,.
  \]
   Fix an $A_2<1$ and $N \in \NN$, such that $A_1e^{i_nK_1'}<A_2$ for all $n>N$. Then, summing over the detours $D_{\gamma}^r$, the convergence result of Proposition~\ref{prop:convcrit} bounds the leftover terms by a constant and we conclude  
  \[ \sum_{\vert Z(D_{\gamma}^r) \vert <L} \vert \calP_\LL((\calK_\theta^\tw D_\gamma^r)^{\geq L}) \vert \leq C_{3,\gamma} A_2^{L}\,.
  \] This proves the second statement.
\end{proof}

\begin{theorem}\label{thm:wc_well-approx} Let $x_0 \in X$ be fixed.  Let $\theta$ be well-approximable by sequences $\eta^l_n,\eta^r_n$ and denote by $U_\theta \subset  \chi_{\CC^\times}^{\Prym}(\Sigma)$ the associated open set of ramified Prym local systems.
  For each $\varepsilon>0$ there exists an $N \in \NN$ such that for all $n>N$ and $\LL \in U_\theta$ the non-abelianizations $\EE^l_n=\NAb(\LL,\eta^l_n)$ and $\EE^r_n=\NAb(\calK_{\theta}^{\tw}\LL,\eta^r_n)$ are $\varepsilon$-close, in the sense that for all closed paths $\gamma$ based at $x_0$
  \[ \vert \calP_{\EE^l_n}(\gamma) - \calP_{\EE^r_n}(\gamma)  \vert < \varepsilon C_\gamma 
  \]
for some constants $C_\gamma$ depending only on $\gamma$.
\end{theorem}
\par
\begin{proof}
  By the assumption of being well-approximable, we can find uniform constants $c_\gamma>0,A_1>1$ that bound the error term $\vert \calP_{\EE^l_n}^{<L}(\gamma)- \calP_{\EE^l_n}(\gamma)\vert$ in Proposition~\ref{prop:convcrit} for all $\eta^l_n$. Furthermore, combining Lemma~\ref{lem:calKLL_UED} and Proposition~\ref{prop:convcrit}  we can find an $N \in \NN$, such that we can bound the error term $\vert \calP_{\EE^r_n}^{<L}(\gamma)- \calP_{\EE^r_n}(\gamma)\vert$ for all $\eta^r_n$ with $n>N$. In particular, we can choose $L$ big enough so that for all $n>N$
  \be
    \label{eq:trunc_error}
    \vert \calP_{\EE^l_n}^{<L}(\gamma)- \calP_{\EE^l_n}(\gamma)\vert < \frac{\varepsilon c_{\gamma}}{3} \quad \text{and} \quad \vert \calP_{\EE^r_n}^{<L}(\gamma)- \calP_{\EE^r_n}(\gamma)\vert < \frac{\varepsilon c_{\gamma}}{3}\,.
  \ee
  Moreover, by the second part of Lemma~\ref{lem:calKLL_UED} and choosing $N$ and $L$ possibly even bigger, we can bound 
  \begin{equation} \label{eq:trunc_dev_bounded}
    \sum_{\vert Z(D_{\gamma}^r) \vert <L} \vert \calP_\LL((\calK_\theta^{\tw} D_\gamma^r)^{\geq L}) \vert < \frac{\varepsilon c_{2,\gamma}}{3}\,.
  \end{equation}
  for all $\eta_n^r$ with $n>N$. Here for $a = \sum_{\alpha} a_\alpha [\alpha] \in \wh{H}_\Delta^{\tw}$, we denote by $a^{\geq L}$ the sum of those $a_\alpha[\alpha]$ with $\vert Z(\alpha)\vert \geq L$.  Let $C_\gamma=\max(c_\gamma,c_{2,\gamma})$.
  \par
  As there are only finitely many saddle connections of length $<L$, we can choose $N$ big enough so that for $n>N$ the angle $\theta$ is the unique direction in $[\eta_n^r, \eta_n^l]$ with a saddle connection of length $<L$.
  By definition the truncated parallel transports are given by
  \[ \calP_{\EE^l_n}^{<L}(\gamma)=\sum_{\vert Z(D_{\gamma})\vert <L} \pi_*\calP_\LL(D_{\gamma})\,,
  \]
  where the sum is over all detours appearing in the truncated path lifting rule $F(\gamma,\eta^l_n)^{<L}$. The truncations $F(\gamma,\eta)^{<L}$ are constant for $\eta \in (\theta, \eta_n^l]$ or $\eta \in [\eta_n^r,\theta)$ as long as no critical ray of short length passes through the base point $x_0 \in X$. This can always be assumed by choosing $N$ even bigger. 
  \par
  Furthermore, by \cite[Proposition~6.1]{HornMoeller_GMN} in the $Z$-adic topology, the path lifting rules converge for $\eta \searrow \theta$ to the limiting path lifting rule $F^l(\gamma,\theta^l)$ and for $\eta \nearrow \theta$ to $F^r(\gamma,\theta^r)$. In particular, the limiting path lifting rules truncated at $L$ agree in the homotopy path algebra for $n>N$ 
  \begin{align*}
    F(\gamma,\eta)^{<L} &\=F^l(\gamma,\theta^l)^{<L} \quad \text{for} \quad \eta \in (\theta, \eta_n^l]\,, \\
    F(\gamma,\eta)^{<L} &\=F^r(\gamma,\theta^r)^{<L} \quad \text{for} \quad \eta \in [\eta_n^r,\theta)\,.
  \end{align*}
  We showed in \cite[Theorem~6.3]{HornMoeller_GMN} that the limiting path lifting rules are related by the wall-crossing automorphism
  \[ F^l(\gamma,\theta^l)\=\calK_{\theta}^{\tw}F^r(\gamma,\theta^r)
  \]
  and hence the equality holds after truncating the two sides at $L$. Therefore, we conclude for $n>N$
  \[ \calP_{\EE^l_n}^{<L}(\gamma)=  \sum_{ \vert Z(D_{\gamma}^l) \vert<L} \pi_*\calP_\LL(D_{\gamma}^l)=\sum_{D_{\gamma}^r} \pi_*\calP_\LL((\calK_{\theta}^{\tw} D_{\gamma}^r)^{<L})\,.
  \]
  where for $a = \sum_{\alpha} a_\alpha [\alpha] \in \wh{H}_\Delta^{\tw}$ the truncation $a^{<L}$ is the sum of those $a_\alpha[\alpha]$ with $\vert Z(\alpha)\vert <L$. The difference of the right hand side and $\calP_{\EE^r_n}^{<L}(\gamma)$ is bounded by the term in equation~\eqref{eq:trunc_dev_bounded}. For $L$ big enough the contributions to  $(\calK_{\theta}^{\tw} D_{\gamma}^r)^{<L}$ of long detours $D_{\gamma}^r$ with $\vert Z(D_\gamma^r)\vert\geq L$ are negligible. We conclude using~\eqref{eq:trunc_error} and~\eqref{eq:trunc_dev_bounded}.
\end{proof}

\begin{appendix}
  \section{Comparison of path lifting rules}
\label{sec:app}

\begin{center}
  \noindent \textsc{joint with Eugen Rogozinnikov}
  \end{center}
\par
\bigskip

In this appendix, we compare the original path lifting rule presented in \cite{GMN_spectral} and extended to spectral networks for general quadratic differentials by the authors in \cite{HornMoeller_GMN} to the alternative path lifting rule presented in \cite{KKRTT_survey}. We will refer to the first one as GMN-path lifting rule and the second one as KKRTT-path lifting rule.
\par
\begin{figure}[h]
    \begin{tikzpicture}[scale = 0.9, thick,x=0.0065cm,y=-0.0065cm,>=stealth,
  base/.style={black,thick}, first/.style={red,thick},
  second/.style={violet,thick}]

\foreach \dx/\dy in {0/0,0/680} {
  \begin{scope}[shift={(\dx,\dy)}]
    \draw[base] (465,400) -- (275,200);
    \draw[base] (465,400) -- (275,600);
    \draw[base] (465,400) -- (900,400);
    \draw[base] (465,400) circle (7);
    \draw[base] (454,390) -- (469,400);

    \draw[base] (1690,400) -- (1430,180);
    \draw[base] (1690,400) -- (1920,170);
    \draw[base] (1690,400) -- (1440,630);
    \draw[base] (1690,400) -- (1960,630);
    \draw[base] (1690,400) -- (1300,400);
    \draw[base] (1690,400) -- (2100,400);

    \draw[first,->] (750,350) -- (750,445);
    \draw[second,->] (825,445) -- (825,350);
    \node[first,below] at (750,452) {$\gamma_1$};
    \node[second,below] at (825,452) {$\gamma_2$};

    \draw[first,->] (1970,350) -- (1970,445);
    \draw[second,->] (2045,445) -- (2045,350);
    \node[first,below] at (1970,452) {$\gamma_1$};
    \node[second,below] at (2045,452) {$\gamma_2$};

    \draw[first,->] (1410,450) -- (1410,355);
    \draw[second,->] (1335,355) -- (1335,450);
    \node[first,above] at (1410,348) {$\gamma_1$};
    \node[second,above] at (1335,348) {$\gamma_2$};
  \end{scope}
}

\draw[second,<-] (1470,350) -- (1470,310);
\draw[second] (1470,350) -- (1605,350)
  arc[start angle=180,end angle=360,radius=90] -- (1915,350);
\draw[second,->] (1915,350) -- (1915,310);
\draw[first,<-] (1470,430) -- (1470,465);
\draw[first] (1470,430) -- (1605,430)
  arc[start angle=180,end angle=360,radius=90] -- (1915,430);
\draw[first,->] (1915,430) -- (1915,465);
\node[second] at (1705,200) {};
\node[first] at (1695,505) {};

\begin{scope}[shift={(0,680)}]
  \draw[second,<-] (1470,350) -- (1470,310);
  \draw[second] (1470,350) -- (1605,350)
    arc[start angle=180,end angle=360,radius=90] -- (1915,350);
  \draw[second,->] (1915,350) -- (1915,310);
  \draw[first,<-] (1470,430) -- (1470,465);
  \draw[first] (1470,430) -- (1605,430)
    arc[start angle=180,end angle=0,radius=90] -- (1915,430);
  \draw[first,->] (1915,430) -- (1915,465);
  \node[second] at (1705,200) {};
  \node[first] at (1695,570) {};
\end{scope}

\end{tikzpicture}
  \caption{Elementary detours in the GMN-path lifting rule (top row) and the KKRTT-path lifting rule (bottom row).}
  \label{fig:comp_path_lift_rule}
\end{figure}
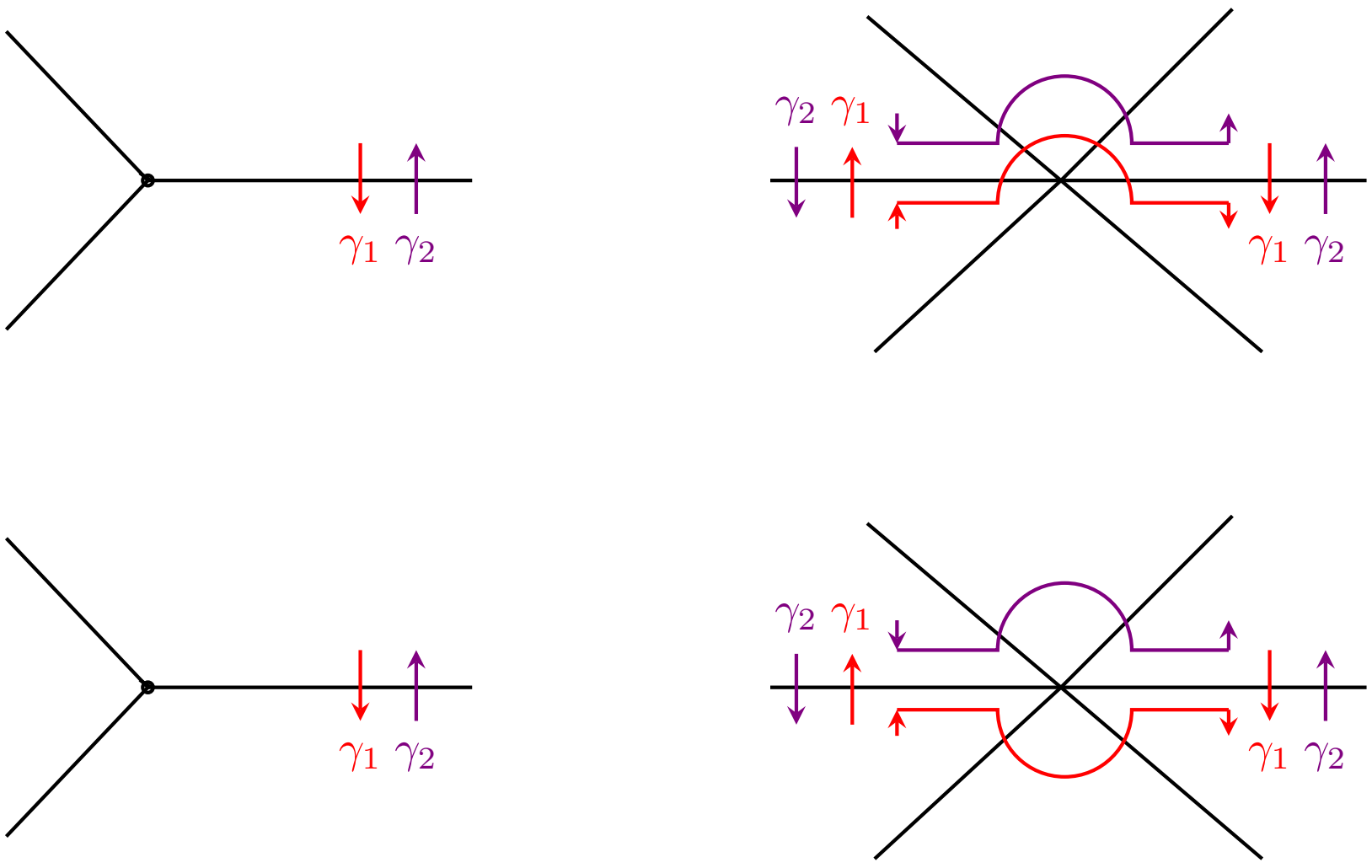

\medskip
\paragraph{\textbf{Elementary detours}}
The difference is visible in the definition of an elementary detour. Let $\gamma$ be a smooth path on $X$ crossing the spectral network. Let $\gamma_1,\gamma_2$ be the trivial lifts and $y \in W^-(\gamma) \subset \Sigma$ the corresponding intersection of the trivial lifts with $W^-$. Then the elementary detour $D^\GMN_{y}$ for the GMN-path lifting rule starts at $y$, travels in parallel with the spectral network to the zero, turns clockwise around the zero by $3\pi$ and travels back along the spectral network until $\sigma(y)$ (see Figure~\ref{fig:comp_path_lift_rule}). In particular, it does not depend on the orientation of the path $\gamma$ with respect to the spectral network. Proceeding as in  Section~\ref{sec:path_lift} we arrived in \cite[Proposition~4.1]{HornMoeller_GMN} at a path lifting rule
\be \label{eq:PLmorphism}
\bfF^{\GMN}_\theta: \Pi_{\leq 1}(X) \to \wh{H}_\Delta\,, 
\ee
where the definition of the target groupoid is recalled in \eqref{eq:defHDelta} below. Recall that the path lifting rule is a priori defined for paths in~$X^\circ$ but invariant under homotoping over the zeros, which is the fundamental observation of Gaiotto--Moore--Neitzke, see also \cite[Theorem~4.4]{HornMoeller_GMN}.
\par
 On the other hand, the detour $D_{y}$ of \cite{KKRTT_survey} does depend on the orientation of $\gamma$ at $y$. Let $[\gamma]_y$ be the germ as in Definition~\ref{def:germ_hori_path}. Then if the orientation of the germ together with the orientation of the trajectory forms a right-handed system, the detour is the same as for the GMN-rule. If instead the local orientation is left-handed, we turn around the zero counter-clockwise by $3 \pi$. 
This is the detour rule introduced in Section~\ref{sec:path_lift}. In particular, we arrive at the path lifting rule $\bfF_\theta: \Pi_{\leq 1}(X^\circ) \to \wh{H}_\Delta^{\tw}$ of Equation~\eqref{eq:FasRNGhomo}. 
\par
\medskip
\paragraph{\textbf{The auxiliary spin structure}} Choose a spin structure~$\calL$ on the surface~$X$, i.e.\ a line bundle~$\calL$ with $\calL^2 = K_X$. We may equivalently view the spin structure as an unramified double cover $S_\calL \to T^1X$ of the unit tangent bundle. Restricting to $X^\circ$ and pulling back via~$\pi$ gives a spin structure $S_{\pi^*\calL} \to T^1 \Sigma ^\circ$ corresponding to $\pi^* \calL$. It does not extend over the zeros of~$\lambda$ as $(\pi^* \calL)^2 = \pi^* K_X = K_\Sigma(-Z(\lambda))$. Such a spin structure assigns with each smooth path $\alpha$ in~$X$ or~$\Sigma^\circ$ a turning number  $\epsilon_\calL(\alpha) \in S^1$ by lifting the path to the tangent bundle and then to the double cover. In particular for a closed path this turning number is a sign $\epsilon_\calL(\alpha) \in \{ \pm 1 \}$. Define $w_\calL \in \{0,1\}$ to be the logarithm, i.e., so that $(-1)^{w_\calL} = \epsilon_\calL$.
\par
\medskip
\paragraph{\textbf{Path groupoids comparison}} We let $c: T^1X \to X$ be the unit tangent ('circle') bundle projection and abuse the same notation over~$\Sigma$. In \cite{HornMoeller_GMN}, we worked with the completed (homotopy) groupoid of signed paths
\be \label{eq:defHDelta}
\wh{H}_\Delta \= \wh{H}_\Delta(\Sigma)/ \calI
\ee
a completion of the path groupoid (defined as in Section~\ref{sec:path_lift}) of the unit tangent bundle $\wt{\Sigma}$ modulo the winding ideal
\be
\calI \= \langle [\wp_1] - (-1)^{w(\wp_1 \circ \wp_2^{-1})}[\wp_2] , \quad [\wp_i] \in \Mor(x_1,x_2), \,\,\wp_1 \circ \wp_2^{-1} \in \ker(\pi_1(c))\rangle
\ee
where $w: \ker(\pi_1(c)) \to \ZZ/2$ is the winding number mod two, i.e.\ sending the loop~$S$ around any fiber to the non-trivial element $1 \in \ZZ/2$.
\par
\begin{proposition} There is a morphism
  \bes
J_\Sigma : \wh{H}_\Delta \to \wh{H}_\Delta^\tw
  \ees
between the completed groupoid of signed paths and the completed twisted groupoid given by
\bes
J_\Sigma([\alpha]) \= \epsilon_\calL(\alpha) \, [c(\alpha)].
\ees
The restriction on both sides to the subring of closed paths is an isomorphism with inverse given on generators by
\be
J^{-1}_\Sigma([\alpha]) \= [\widetilde{\alpha} + S^{w_\calL(\widetilde{\alpha})}]
\ee
where $\widetilde{\alpha}$ is any lift of $\alpha$ to $T^1\Sigma$. Both morphism $J_\Sigma$ and $J_\Sigma^{-1}$ are continuous in the $Z$-adic topology.
\end{proposition}
\par
\begin{proof} Well-definedness of $J_\Sigma$ follows since the definition of the twisted groupoid ensures homotopy invariance across the zeros of~$\lambda$. 
  Well-definedness of $J_\Sigma^{-1}$ follows since~$[S^2] = 1$ by definition of the winding ideal. The two maps are obviously inverses to each other. Passage to the projective limit follows since the topology depends only on the central charges of the paths, which by definition factors through the projection~$c$. 
\end{proof}
\par
\medskip
\paragraph{\textbf{Lifting rule comparison}} Under the comparison map the two lifts correspond to each other up to a sign, i.e.\ the sign is common to all detours of a lift. In particular the submodules generated by lifts correspond to each other under the comparison. 
\par
\begin{theorem} The comparison map $J_\Sigma$ carries the GMN-path lifting rule into the KKRTT-path lifting rule. More precisely,
\be \label{eq:compLift}
J_\Sigma(\bfF^{\GMN}_\theta(\wp))  \= \epsilon_\calL(\wp) \bfF_\theta(\wp), \qquad \wp \in \Pi_{\leq 1}(X^\circ) 
\ee
\end{theorem}
\par
We observe that while the comparison map~$J_\Sigma$ depends on the choice of spin structure, the sign relating the lifts~$\bfF^{\GMN}_\theta(\wp)$ and $\bfF_\theta(\wp)$ does not depend on this choice, since any change of spin structure multiplies both sides of~\eqref{eq:compLift} by the same sign.
\par
\begin{proof} To compare in the projective limits $\wh{H}_\Delta,\wh{H}_\Delta^\tw$,  it suffices to compare the cut-off~$W_{<L}$ at some length~$L$ of the spectral network. As~$\wp$ crosses $W_{<L}$ only at finitely many places we may by multiplicativity of the goal~\eqref{eq:compLift} assume that~$\wp$ crosses~$W_{<L}$ only once at~$y$. Moreover, for $\wp = S$ we get a factor $\epsilon_\calL(\wp_i)$ for each lift to~$\Sigma$ on the left and $\epsilon_\calS(\wp)$ measured on~$X$ on the right, which agree. It suffices to consider for $\wp$ a short straight segment crossing once $W_{<L}$, i.e., one of the $\gamma_i$ in Figure~\ref{fig:comp_path_lift_rule}.
\par
Consider the projection $c(D_y^\GMN)$ to~$\Sigma$ in the two cases in the top row of the figure. To compute the prefactor $\epsilon_\calL(D_y^\GMN)$ we can consider the image in~$X$ since we work with a pullback spin structure. There we can homotope over the zero. We conclude that the detour for~$\gamma_2$ is a straight line, so $\epsilon_\calL(D_y^\GMN) = 1$ and indeed the KKRTT-path is the same path. On the other hand, for $\gamma_1$ we see that the projection is a straight line with a full turn. Consequently, $\epsilon_\calL(D_y^\GMN) = -1$ and since homotoping across the zero in~$\Sigma$ (to arrive at the detour drawn in the bottom row)  changes sign by definition of $\wh{H}_\Delta^{\tw}$ the formula~\eqref{eq:compLift} checks out in this case, too.
\end{proof}
\par
\medskip
\paragraph{\textbf{Comparison of wall-crossing formulae}}
As a last step of comparison, recall the wall-crossing automorphism from \cite[§6.2]{HornMoeller_GMN} defined as the $\CC$-linear extension of 
\be \label{equ:wc_auto_sign}
\calK_\theta: \alpha \mapsto \calQ(\alpha) [\alpha], \quad \text{where} \quad \calQ(\alpha) \= \prod_{\gamma \in \Gamma}  (1-[\wt{\gamma}])^{\langle L(\gamma), c(\alpha) \rangle}.
\ee
Here $\Gamma$ is the BPS lattice as introduced in Section~\ref{sec:wall-cross} and $\wt{\gamma}$ denotes the canonical lift of $\gamma \in \Gamma$. The BPS cycles $L(\gamma)$ for rank one walls were listed in loc. cit. We also define the corresponding wall-crossing automorphism for the completed twisted groupoids as the $\CC$-linear extension of 
\be \label{equ:wc_auto_tw}
\calK_\theta^\tw: \alpha \mapsto \calQ(\alpha) [\alpha], \quad \text{where} \quad \calQ(\alpha) \= \prod_{\gamma \in \Gamma}  (1-[\gamma])^{\langle L(\gamma), \alpha \rangle}.
\ee
\begin{lemma}\label{lem:comp_wallcross}
  The wall-crossing automorphisms $\calK_\theta$ and $\calK_\theta^{tw}$ are related by $J_\Sigma$, explicitly
  \[ J_\Sigma \circ \calK_\theta  \=\calK_\theta^{tw} \circ J_\Sigma \,.
  \]
\end{lemma}
\begin{proof}
  By $\CC$-linearity for $a=a_\alpha[\alpha] \in \wh{H}_\Delta$ the exponent in the wall-crossing automorphism applied to $a$ depends only on the homology class $c(\alpha) \in H_1(\Sigma)$. In particular, the exponent does not depend on the sign $\epsilon(\alpha)$. Further, consider the canonical lift $\wt{\gamma}= \dnl{\gamma} +S$, where $\dnl{\gamma}$ denotes the natural lift. Note that the projection of $\dnl{\gamma}$ to $X$ follows the saddle connection from one zero to the other, turns around the zero, follows the saddle connection back to the initial zero and turns back to its starting point.  Hence, it is contractible to a small loop on $X$ and has spin $\epsilon(\dnl{\gamma})=-1$. We conclude $J_\Sigma\wt{\gamma}=\gamma$. Together these observations show the lemma.
\end{proof}

\end{appendix}

\printbibliography

\end{document}